\documentclass[10pt,a4paper,twoside,onecolumn]{article}
\usepackage[hmargin=20mm,top=19mm,bottom=15mm,headheight=13pt,headsep=11pt,footskip=10mm]{geometry}
\usepackage{amsmath,amssymb,amsthm,mathtools}
\usepackage[T1]{fontenc}
\usepackage{lmodern,microtype}

\usepackage{fancyhdr}
\usepackage{xcolor}
\definecolor{linkblue}{RGB}{0,93,136}
\usepackage[colorlinks,linkcolor=linkblue,citecolor=linkblue,urlcolor=linkblue,
            hyperfootnotes=false]{hyperref}
\newcommand{\R}{\mathbb R}
\newcommand{\T}{\mathbb T}
\newcommand{\dd}{\mathrm d}
\newtheorem{theorem}{Theorem}[section]
\newtheorem{lemma}[theorem]{Lemma}
\newtheorem{proposition}[theorem]{Proposition}
\newtheorem{corollary}[theorem]{Corollary}
\newtheorem{reduction}{Proposition}

\theoremstyle{remark}
\newtheorem{remark}[theorem]{Remark}
\allowdisplaybreaks[2]
\numberwithin{equation}{section}
\makeatletter
\renewcommand{\paragraph}{\@startsection{paragraph}{4}{\z@}%
  {1.5ex plus .4ex minus .2ex}{-1em}{\normalfont\normalsize\bfseries}}
\makeatother
\AtBeginDocument{%
  \setlength{\abovedisplayskip}{5.25pt plus 2pt minus 2.5pt}%
  \setlength{\belowdisplayskip}{5.25pt plus 2pt minus 2.5pt}%
  \setlength{\abovedisplayshortskip}{1pt plus 2pt}%
  \setlength{\belowdisplayshortskip}{5pt plus 1pt minus 2pt}%
}
\hypersetup{
  pdftitle={Asymptotic stability threshold of plane Poiseuille flow in a finite channel},
  pdfauthor={Yatao Li, Dan Luo and Minghua Yang},
  bookmarksnumbered=true
}
\newcommand{\arxivref}[1]{\href{https://arxiv.org/abs/#1}{\mbox{arXiv:#1}}}
\title{\bfseries\fontsize{15}{18}\selectfont Asymptotic stability threshold of plane Poiseuille flow in a finite channel}
\author{\hyperlink{author-li}{\textcolor{black}{Yatao Li\textsuperscript{*}}},
        \hyperlink{author-luo}{\textcolor{black}{Dan Luo}} and
        \hyperlink{author-yang}{\textcolor{black}{Minghua Yang}}}
\date{}
\renewenvironment{abstract}
  {\par\begingroup\small\noindent\textbf{\abstractname.}\enspace\ignorespaces}
  {\par\endgroup}
\makeatletter
\renewcommand{\@seccntformat}[1]{\csname the#1\endcsname.\enspace}
\renewcommand{\section}{\@startsection{section}{1}{0pt}%
  {-2.4ex plus -.5ex minus -.3ex}{1.25ex plus .3ex}{\normalfont\large\bfseries}}
\renewcommand{\subsection}{\@startsection{subsection}{2}{0pt}%
  {-2.1ex plus -.5ex minus -.2ex}{1ex plus .2ex}{\normalfont\normalsize\bfseries}}
\makeatother
\begin{document}
\maketitle
\thispagestyle{empty}
\urlstyle{same}
\vspace{-1.1em}
\begin{abstract}
We study the asymptotic stability threshold of plane Poiseuille flow
\((1-y^2,0)\) for the two-dimensional Navier--Stokes equations in the
finite channel \(\T\times(-1,1)\) with Navier slip.
Suppose that the real-valued initial vorticity perturbation vanishes at \(y=\pm1\)
and that its streamwise mean \(\omega_0^{(0)}\) and fluctuation
\(\omega_{\ne}^{(0)}\) satisfy
\(\|\omega_{\ne}^{(0)}\|_{H^3}+\|\omega_0^{(0)}\|_{H^2}\le\epsilon_1\nu^{1/3}\),
where \(\epsilon_1>0\) is a small constant independent of the viscosity \(\nu\).
We prove that for all sufficiently small \(\nu>0\) the unique global
energy solution approaches its time-dependent streamwise mean on the
enhanced dissipation time scale \(\nu^{-1/2}\). For every \(t\ge0\),
the \(L^2\) norm of the vorticity fluctuation is bounded by
\(Ce^{-c\sqrt{\nu}\,t}\|\omega_{\ne}^{(0)}\|_{H^3}\).
The corresponding velocity estimate gains a factor of
\((1+t)^{-1}+\nu^{4/15}\).
To control nonlinear transport, we combine vorticity depletion at the
centreline for the linearized Euler flow with an oscillatory integral
estimate on the two monotone branches of the Poiseuille profile.
\end{abstract}
\begingroup
\makeatletter
\renewcommand{\thefootnote}{}
\renewcommand{\@makefntext}[1]{\noindent#1}
\makeatother
\endgroup

\section{Introduction}

In the channel \(\Omega=\T\times I\), with \(\T=\R/(2\pi\mathbb Z)\) and
\(I=(-1,1)\), we consider the two-dimensional incompressible
Navier--Stokes equations with viscosity \(\nu>0\) and Navier slip,
\[
 \begin{cases}
 \partial_t v-\nu\Delta v+v\cdot\nabla v+\nabla p=0
      &\text{in }\Omega,\\
 \nabla\cdot v=0 &\text{in }\Omega,\\
 v^2=0,\qquad \partial_y v^1=\mp2 &\text{at }y=\pm1,\\
 v|_{t=0}=v^{(0)} &\text{in }\Omega.
 \end{cases}
\]
Here \(v=(v^1,v^2)\) is the velocity and \(p\) the pressure.
Following Ding and Lin \cite{DL2022,DingLin2025}, we prescribe the
mean streamwise pressure gradient by writing
\(p(t,x,y)=-2\nu x+P(t,x,y)\) on \(\R\times I\), with \(v\) and \(P\)
periodic in \(x\). The profile \(b(y)=1-y^2\) satisfies
\(\nu b''=-2\nu\), so \((b,0)\) is a steady solution.
The perturbation \(u=v-(b,0)\), with \(u^{(0)}=v^{(0)}-(b,0)\), satisfies
\begin{equation}\label{eq:momentum}
 \begin{cases}
 \partial_t u-\nu\Delta u+(1-y^2)\partial_x u-2y(u^2,0)
       +u\cdot\nabla u+\nabla P=0 &\text{in }\Omega,\\
 \nabla\cdot u=0 &\text{in }\Omega,\\
 u^2=\partial_yu^1=0 &\text{at }y=\pm1,\\
 u|_{t=0}=u^{(0)} &\text{in }\Omega.
 \end{cases}
\end{equation}
The perturbation flux is conserved, as shown after Lemma~\ref{en:solution}.
We work in the Galilean frame in which \(\int_I u^1\,\dd y=0\).
With the convention \(\omega=\partial_yu^1-\partial_xu^2\), the slip
conditions give \(\omega=0\) at \(y=\pm1\). We write
\(\omega^{(0)}=\omega(0)\) and recover the velocity from
\(u=(\partial_y,-\partial_x)\Delta^{-1}\omega\), where
\(\Delta^{-1}\) is the Dirichlet inverse. Following Wei and Zhang
\cite{WZ2026}, we write
\[
 f_k(y)=\frac1{2\pi}\int_\T f(x,y)e^{-ikx}\,\dd x,\qquad
 P_0f=f_0,\qquad P_{\ne}f=f_{\ne}=f-f_0 .
\]
We identify the streamwise mean \(f_0\) on \(I\) with its
\(x\)-independent extension to \(\Omega\) and call \(f_{\ne}\) the
fluctuation. The projections act componentwise on vector fields.
With this normalization,
\(\|f\|_{L^2(\Omega)}^2=2\pi\sum_{k\in\mathbb Z}\|f_k\|_{L^2(I)}^2\).

\paragraph{The stability threshold.}
The enstrophy identity \eqref{en:enstrophy} and the Dirichlet
spectral gap give
\[
 \|\omega(t)\|_{L^2(\Omega)}
 \le e^{-\pi^2\nu t/4}\|\omega^{(0)}\|_{L^2(\Omega)} .
\]
Equality holds for all \(t\) when \(\omega^{(0)}(y)=\cos(\pi y/2)\).
Thus \(\nu^{-1}\) is the sharp decay time scale for the full vorticity.
The nonzero modes of the linearized equation decay on the shorter
time scale \(\nu^{-1/2}\) \cite{DL2022}. The question is how large
a Sobolev perturbation can be while retaining this faster decay
under the nonlinear evolution.

Ding and Lin \cite{DL2022} proved nonlinear enhanced dissipation for
plane Poiseuille flow when \(\|\omega^{(0)}\|_{L^2}\le c\nu^{3/4}\).
They later established the same decay rate, together with a space--time
estimate for the velocity, under the assumption
\(\|u^{(0)}\|_{H^{7/2+\varepsilon}}\le c\nu^{2/3}\),
\(\varepsilon>0\) \cite{DingLin2025}.

For Couette flow in the same channel, Wei and Zhang \cite{WZ2026}
obtained enhanced dissipation on the time scale \(\nu^{-1/3}\)
for \(H^3\) vorticity perturbations of size \(O(\nu^{1/3})\).
In Poiseuille flow the shear rate \(b'(y)=-2y\) vanishes at the
centreline. Nonlinear interactions can therefore persist over a
longer time interval. We show that the exponent \(1/3\) still
suffices. The key estimate exploits the depletion of vorticity
near \(y=0\), where mixing is weakest.
\paragraph{Main result.}
We call the initial vorticity compatible if it is real and has zero boundary trace.
An energy solution of \eqref{eq:vort} is a distributional solution
\(\omega\in C([0,\infty);L^2(\Omega))\cap L^2_{\mathrm{loc}}([0,\infty);H_0^1(\Omega))\)
with \(\omega(0)=\omega^{(0)}\) and \(u=(\partial_y,-\partial_x)\Delta^{-1}\omega\).

\begin{theorem}\label{thm:main}
There exist absolute constants \(c,C,\epsilon_1,\nu_0>0\) such that
if \(0<\nu\le\nu_0\) and the real initial vorticity perturbation
\(\omega^{(0)}\) satisfies \(\omega^{(0)}(x,\pm1)=0\) and
\begin{equation}\label{main:data}
 \|\omega_{\ne}^{(0)}\|_{H^3(\Omega)}
     +\|\omega_0^{(0)}\|_{H^2(I)}\le\epsilon_1\nu^{1/3},
\end{equation}
then \eqref{eq:vort} has a unique global energy solution \(\omega\)
with initial value \(\omega^{(0)}\). For every \(t\ge0\),
\begin{align}
 \|\omega_{\ne}(t)\|_{L^2(\Omega)}
 &\le Ce^{-c\sqrt{\nu}\,t}\|\omega_{\ne}^{(0)}\|_{H^3(\Omega)},\label{main:vorticity}\\
 \|u_{\ne}(t)\|_{L^2(\Omega)}
 &\le C\big((1+t)^{-1}+\nu^{4/15}\big)e^{-c\sqrt{\nu}\,t}
       \|\omega_{\ne}^{(0)}\|_{H^3(\Omega)}.\label{main:velocity}
\end{align}
\end{theorem}

\begin{remark}
By analogy with Couette flow \cite{MZ2022,WZ2026} and Kolmogorov flow
\cite{CJWZ2025}, we expect the common exponent \(1/3\) in \eqref{main:data}
to be optimal for the uniform estimates \eqref{main:vorticity}--\eqref{main:velocity}.
Even for \(\omega_0^{(0)}=0\), the mixed terms in \eqref{close:mixed}
carry the factor \(\nu^{-1/3}\|\omega_{\ne}^{(0)}\|_{H^3}\).
Under the weaker bound \(\|\omega_{\ne}^{(0)}\|_{H^3}\le\epsilon_1\nu^\beta\)
with \(\beta<1/3\), the resulting coefficient \(C\epsilon_1\nu^{\beta-1/3}\)
would no longer allow uniform absorption in \eqref{close:bilinear}.
This explains the exponent in our proof but does not establish its optimality.
\end{remark}

\begin{remark}
For Couette flow, Wei and Zhang \cite{WZ2026} obtained the decay factor
\((1+t)^{-1}\) for all \(t\ge0\). Here the approximate velocity decays
at this rate up to \(T=\nu^{-11/25}\), while the error contributes
\(\nu^{4/15}\) in \eqref{main:velocity}. In particular, for all \(t\ge0\),
\[
 \|u_{\ne}(t)\|_{L^2(\Omega)}\le C(1+t)^{-8/15}e^{-c\sqrt\nu\,t/2}\|\omega_{\ne}^{(0)}\|_{H^3(\Omega)},
\]
since \(\nu^{4/15}(1+t)^{8/15}e^{-c\sqrt\nu\,t/2}\le C\).
\end{remark}

\begin{remark}
For Poiseuille--Couette flow with an off-centre critical point in \(I\)
\cite{ChenLi2025}, the two monotone branches have unequal lengths.
After translation and rescaling, the phase on each branch has the same
quadratic form as in Section~\ref{sec:reaction}. The spatial localization
used there may thus apply to this flow. One would still need to recover
\eqref{app:Euler1} without the reflection symmetry assumed in \cite{WZZ2019}.
The damping estimates for more general profiles in \cite{IIJ2024} require
\(H^4\) data, whereas \eqref{app:Euler1} uses only one or two derivatives in \(y\).

In the infinite channel \(\R\times I\), two steps of the proof are
sensitive to low streamwise frequencies. The passage from
\eqref{mix:pair} to \eqref{mix:reaction-result} uses
\(\sum_{j\ne0}|j|^{-13/12}<\infty\). The corresponding integral
\(\int_0^1 k^{-13/12}\,\dd k\) diverges.
Also, the choice of a common exponential weight in
Section~\ref{sec:closure} uses \(|k|\ge1\) for every nonzero mode.
We plan to study the stability threshold in the infinite channel in a subsequent paper.
\end{remark}

\paragraph{Regularity and size of the perturbation.}
The mean and the fluctuation may have arbitrary relative sizes in
\eqref{main:data}. Only \(\|\omega_{\ne}^{(0)}\|_{H^3}\) appears on the
right of \eqref{main:vorticity} and \eqref{main:velocity}.
The difference between the mean vorticity and its Dirichlet heat
evolution is quadratic in this norm (Remark~\ref{rem:mean}).
For divergence-free velocities satisfying the slip and zero-flux
conditions, elliptic regularity makes \eqref{main:data} equivalent,
up to the choice of the small constant, to
\[
 \|u_{\ne}(0)\|_{H^4(\Omega)}
 +\|u_0^1(0)\|_{H^3(I)}\le\epsilon_1\nu^{1/3}.
\]
Compared with the velocity hypothesis in \cite{DingLin2025}, this
requires \(1/2-\varepsilon\) more derivatives on the fluctuations
and \(1/2+\varepsilon\) fewer on the mean when \(0<\varepsilon<1/2\).

For the Euler equations, reflection in \(x\) followed by a Galilean
transformation reduces the profile \(1-y^2\) to \(y^2\). A travelling
wave near this profile is itself a shear if its vorticity is sufficiently
close in \(H^s\), \(s>5\) \cite{CEW2023}, or its velocity is sufficiently
close in \(C^2\) \cite{CLZ2026}.
For \(0\le s<3/2\), Castro and Lear \cite{CastroLear2024} constructed
non-shear travelling waves whose vorticities are arbitrarily close
to that of the shear in \(H^s\).
\paragraph{Mixing and dissipation.}
For Couette flow on \(\T\times\R\), the same frequency shift accounts
for both velocity decay and enhanced dissipation. A Kelvin wave
\cite{BVW2018,Thomson1887} with initial frequency \((k,\xi)\), \(k\ne0\),
has frequency \((k,\xi-kt)\) at time \(t\). For fixed \(k,\xi\), the
velocity multiplier \((k^2+(\xi-kt)^2)^{-1/2}\) decays like \(t^{-1}\),
while the viscous exponent involves
\(\int_0^t(k^2+(\xi-ks)^2)\,\dd s\ge k^2t^3/12\).
In the nonlinear problem the size of the perturbation for which one
can control transient growth depends on the norm used to measure it
\cite{BGM2019,TTRD1993}.
Bedrossian and Masmoudi \cite{BM2015} proved nonlinear inviscid damping
near Couette flow for small Gevrey perturbations. Bedrossian, Masmoudi
and Vicol \cite{BMV2016} obtained estimates uniform in the inviscid limit.
For Sobolev perturbations of near-Couette shears, Bedrossian,
Vicol and Wang \cite{BVW2018} proved stability at size \(O(\nu^{1/2})\).
For Couette flow itself, Masmoudi and Zhao \cite{MZ2022} proved stability,
inviscid damping and weak enhanced dissipation for vorticity perturbations
of size \(O(\nu^{1/3})\) in \(H^\sigma\), \(\sigma\ge40\).
Wei and Zhang \cite{WZ2023} obtained the same threshold exponent
at lower regularity.

In a finite channel the boundary affects both velocity decay and
vorticity regularity.
Zillinger \cite{Zillinger2016} identified logarithmic growth of boundary
derivatives of the sheared vorticity for the linearized Euler equation.
For a class of monotone shears without embedded eigenvalues,
Wei, Zhang and Zhao \cite{WZZ2018} established velocity decay and
\(L^2\) convergence of the sheared vorticity on the continuous spectral
subspace for smooth data of zero streamwise mean.
Ionescu and Jia \cite{IJ2020} proved nonlinear inviscid damping near
Couette flow for small Gevrey perturbations supported away from the
boundary and having zero total vorticity. Under suitable spectral
and regularity assumptions, the result extends to monotone shears
that are affine near the boundary \cite{IJ2023,MZ2024}.

For the no-slip problem, Romanov \cite{Romanov1973} proved spectral
stability of Couette flow at every Reynolds number. Chen, Wei and Zhang
\cite{CWZ2023} obtained linear inviscid damping and enhanced dissipation
for monotone shears with derivative bounded away from zero and no
discrete or embedded Rayleigh eigenvalues. Chen, Li, Wei and Zhang
\cite{CLWZ2020} proved nonlinear stability of Couette flow for \(H^2\)
velocity perturbations of size \(O(\nu^{1/2})\).
With Navier slip, Bedrossian, He, Iyer and Wang \cite{BHIW2025} obtained
the same exponent near Couette flow in a viscosity-dependent vorticity
norm, allowing a small change of shear independent of \(\nu\).
In their analysis of Couette flow in a finite channel, Wei and Zhang
\cite{WZ2026} incorporated the heat evolution of the initial mean
velocity into the transport phase. We use this idea below.

\paragraph{Vorticity depletion at the stationary streamline.}
For the Poiseuille profile, the phase difference between \(y\) and the
centreline is \(|k|t|b(y)-b(0)|=|k|ty^2\). When \(|k|t\ge1\),
this difference is at most one on \(|y|\le(|k|t)^{-1/2}\).
The half-width of this region matches the diffusion length
\((\nu t)^{1/2}\) at \(t=(\nu|k|)^{-1/2}\). In this region of weak
mixing, the curvature term \(b''u^2=-2u^2\) in the linearized
vorticity equation leads to vorticity depletion. Bouchet and
Morita \cite{BM2010} predicted this effect at stationary streamlines.
Wei, Zhang and Zhao \cite{WZZ2019} proved depletion for a class of
shears, and Ionescu, Iyer and Jia \cite{IIJ2024} obtained quantitative
rates for shears with a single critical point in a bounded channel.
For periodic shears see Beekie, Chen and Jia \cite{BCJ2026,BCJOptimal}.
For Kolmogorov flow on a rectangular torus with shorter streamwise
period, Lin and Xu \cite{LX2019} proved enhanced dissipation of the
non-shear modes. The linear dissipation time is of order \(\nu^{-1/2}\) \cite{IMM2019,WZZ2020,WZ2019}.
Chen, Jia, Wei and Zhang \cite{CJWZ2025} exploited depletion near the
critical points to prove nonlinear stability for \(H^3\) vorticity
perturbations of size \(O(\nu^{1/3})\).

\paragraph{Boundary conditions.}
In an infinite channel with no slip, Grenier, Guo and Nguyen
\cite{GGN2016} constructed unstable modes for a class of analytic
symmetric shears including Poiseuille flow. Their streamwise wave
numbers tend to zero with \(\nu\). In our periodic channel every nonzero
streamwise frequency satisfies \(|k|\ge1\), and Navier slip imposes a
homogeneous Dirichlet condition on the perturbation vorticity. This condition also arises in an auxiliary
Orr--Sommerfeld problem for three-dimensional Poiseuille flow with no
slip. We use the corresponding resolvent and Rayleigh estimates of
Chen, Ding, Lin and Zhang \cite{CDLLZ2026} in Section~\ref{sec:linear}.

For related results on symmetric shears with no slip, see \cite{CLSZ2025}.
Chen and Li \cite{ChenLi2024} studied the transition threshold for
Poiseuille--Couette flow.
On \(\T\times\R\), Coti Zelati, Elgindi and Widmayer \cite{CEW2020}
and Del Zotto \cite{DZ2023} studied enhanced dissipation near Poiseuille flow. Liang, Zhai and Zhai \cite{LZZ2026} proved
stability at size \(O(\nu^{2/3})\) in a viscosity-dependent weighted
Sobolev space.

\paragraph{Nonlinear transport.}
Over a time interval of length \(\nu^{-1/3}\), a mean velocity
perturbation of size \(O(\nu^{1/3})\) can produce a streamwise
displacement of order one. It can also shift the maximum of the shear
away from the centreline. We incorporate the heat evolution of the
initial mean velocity into the phase and use the Euler equation
linearized about \(b\) to construct the amplitude. Multiplication by
a Gaussian damping factor preserves the depletion estimate at \(y=0\).

The most delicate term is the transport of the approximate vorticity by
the cross-stream component of the velocity error. Differentiating
\(e^{-ijtb(y)}\) in \(y\) produces the factor \(-ijtb'(y)\).
A direct estimate of the flux costs \(\nu^{-1/2}\), which is too large
for perturbations of size \(O(\nu^{1/3})\). For each pair of low
frequencies we solve a transport equation on short time intervals.
We use a common time partition on both monotone branches of \(b\)
and at every distance from the centreline. This permits square
summation over spatial scales before absolute summation of the
endpoint norms in time. Vorticity depletion makes the spatial sum
convergent. The resulting oscillatory integral estimate
\eqref{mix:reaction-result} costs only \(\nu^{-1/3}\).
We write \(f\lesssim g\) for \(f\le Cg\), where \(C\) may change
from line to line and is independent of viscosity, time and frequency
unless otherwise indicated. In norms of the initial data we often omit
the domains \(\Omega\) for \(\omega_{\ne}^{(0)}\) and \(I\) for
\(\omega_0^{(0)}\).

\section{Sketch of the proof and linear estimates}\label{sec:form}

Following Wei and Zhang \cite{WZ2026}, we separate the heat evolution
of the initial mean from the mean generated by the fluctuations.
Primes denote \(y\)-derivatives and dots denote time derivatives.
For \(h\in L^2(\Omega)\), set
\[
 \phi_h=\Delta^{-1}h,\qquad u_h=(\partial_y\phi_h,-\partial_x\phi_h),
 \qquad u_{h,k}=(u_h)_k .
\]
By incompressibility and impermeability,
\(\int_{-1}^y u^1(t,x,z)\,\dd z\) has gradient \((-u^2,u^1)\).
It vanishes at both boundaries by the zero-flux condition and hence
equals \(\phi_\omega\). Taking the curl of \eqref{eq:momentum} gives
\begin{equation}\label{eq:vort}
 \partial_t\omega-\nu\Delta\omega+b\partial_x\omega+2\partial_x\phi_\omega
   =-\nabla\cdot(u\omega),\qquad \omega|_{y=\pm1}=0 .
\end{equation}
Indeed, \(b''u^2=2\partial_x\phi_\omega\) and
\(\omega=\partial_yu^1\) on the boundary. Conversely, if
\(\omega\in H_0^1\), then \(\phi_\omega\in H^3\) and the traces of
\(\partial_y^2\phi_\omega=\omega-\partial_x^2\phi_\omega\) vanish,
so \(u_\omega\) satisfies the slip conditions.

Let \(W(t)=e^{\nu t\partial_{yy,\mathrm{D}}}\omega_0^{(0)}\) be the
Dirichlet heat evolution of the initial mean vorticity on \(I\).
It induces the velocity \((A,0)\), where
\[
 A(t)=e^{\nu t\partial_{yy,\mathrm{N}}}u_0^1(0)
     =-\partial_y(-\partial_{yy,\mathrm{D}})^{-1}W(t),\qquad U=b+A .
\]
The subscripts \(\mathrm{D}\) and \(\mathrm{N}\) denote the Dirichlet
and Neumann realizations of \(\partial_y^2\), respectively. The identities
\(A'=W\) and \(\int_I A\,\dd y=0\) determine \(A\).
For small \(\|\omega_0^{(0)}\|_{H^2}\), Lemma~\ref{lin:reference}
gives \(\|W'\|_{L^\infty}<1\). Hence \(U'=-2y+W\) decreases strictly
from \(2\) to \(-2\) and has a unique zero \(y_c(t)\), given by \(2y_c(t)=W(t,y_c(t))\).
For the perturbation relative to \(U\), write
\[
 \omega_{\mathrm{ob}}=\omega-W,\qquad
 u_{\mathrm{ob}}=u-(A,0)=(\partial_y\phi,-\partial_x\phi),\qquad
 \phi=\Delta^{-1}\omega_{\mathrm{ob}}.
\]
Subtracting the heat equation for \(W\) from \eqref{eq:vort} and
using \(u_{\mathrm{ob}}^2W'=-A''\partial_x\phi\), we obtain
\begin{equation}\label{eq:z}
 \partial_t \omega_{\mathrm{ob}}-\nu\Delta \omega_{\mathrm{ob}}+U\partial_x \omega_{\mathrm{ob}}-U''\partial_x\phi
   =-\nabla\cdot(u_{\mathrm{ob}} \omega_{\mathrm{ob}}),\qquad \omega_{\mathrm{ob}}(0)=\omega_{\ne}^{(0)}.
\end{equation}
We write \(L_Uh=-\nu\Delta h+U\partial_x h-U''\partial_x\phi_h\).

For Kolmogorov flow, Chen, Jia, Wei and Zhang \cite{CJWZ2025}
used a change of variables to express the initial shear as an affine
function of the cosine. In a channel, a change of the transverse
variable need not reduce the initial shear to a quadratic profile
with equal endpoint values. For example,
\(1-y^2+\varepsilon\sin(\pi y/2)\) has the same flux and boundary
derivatives as \(b\), yet its endpoint values differ for
\(\varepsilon\ne0\).

We retain the Euler evolution linearized about \(b\) and correct
its phase by the displacement induced by \(A\). Set
\[
 T_0=\nu^{-1/6},\qquad S=\nu^{-1/3},\qquad T=\nu^{-11/25},
 \qquad N=\lceil\nu^{-1/9}\rceil .
\]
For \(1\le|k|\le N\), let \(w_k^E\) solve the linearized Euler
equation about \(b\) with datum \(\omega_k^{(0)}\). Set \(w_k^E=0\) otherwise.
For \(0\le t\le T\) define
\[
 w_k^L(t,y)=w_k^E(t,y)\exp\!\left(-ik\int_0^t A(s,y)\,\dd s
                 -\nu k^2t-\tfrac43\nu k^2t^3y^2\right).
\]
The cubic term \(-\nu k^2\int_0^t s^2b'(y)^2\,\dd s\) provides no
damping at the centreline. There we use the depletion estimate
\eqref{app:h3-point} for \(H^3\) data. In Section~\ref{phase:section}
we derive this estimate from \cite{IIJ2024,WZZ2019} by controlling
the boundary traces and splitting the data into low and high frequencies.

Let \(\omega_L=\sum_k w_k^Le^{ikx}\) and \(u_L=u_{\omega_L}\).
The error \(\omega_e=\omega_{\mathrm{ob}}-\omega_L\), with velocity
\(u_e=u_{\mathrm{ob}}-u_L\), satisfies
\[
 (\partial_t+L_U)\omega_e+u_{\mathrm{ob}}\cdot\nabla\omega_e
             +u_e\cdot\nabla\omega_L=-\mathcal R,\qquad
 \mathcal R=(\partial_t+L_U)\omega_L+u_L\cdot\nabla\omega_L .
\]
Transport by \(u_{\mathrm{ob}}\) makes no contribution to the
\(L^2\) energy identity. In \(u_e^2\partial_y\omega_L\),
differentiating \(e^{-ijtb}\) in the \(j\)th mode produces a factor
of \(t\). Lemma~\ref{mix:reaction} exploits oscillation in \(y\) to
control the response to \((P_{\ne}u_e)\cdot\nabla\omega_L\).
We treat the mean velocity separately in Section~\ref{sec:proof}.

\subsection{Proof of Theorem~\texorpdfstring{\ref{thm:main}}{1.1}}

In Propositions~\ref{prop:approximation} and~\ref{prop:difference}
we assume compatible data satisfying \eqref{main:data} and
\(0<\nu\le\nu_0\). We choose the absolute constants
\(0<\epsilon_1,\nu_0<1\) in the proofs. In particular,
\(\|\omega_0^{(0)}\|_{H^2}\le\nu^{1/3}\).
For the velocities \(u_L,u_e,u_{\mathrm{ob}}\), an additional
subscript denotes the Fourier mode. Thus \(u_{L,k}=(u_L)_k\) and
\(u_{L,k}^j=(u_L^j)_k\) for \(j=1,2\).
\begin{reduction}\label{prop:approximation}
For \(0\le t\le T\) we have
\[
 \sum_{k\ne0}\|w_k^L(t)\|_{L^2(I)}
 +(1+t)\|u_L(t)\|_{L^2(\Omega)}
 +\sum_{k\ne0}|k|^{1/2}\|u_{L,k}\|_{L^2(0,T;L^2(I))}\le C\|\omega_{\ne}^{(0)}\|_{H^3} .
\]
\end{reduction}

Let \(P_{\le K}\) and \(P_{>K}\) denote the streamwise Fourier
projections onto \(|k|\le K\) and \(|k|>K\), respectively.
For \(K\ge2N\), let \(\omega^K\) be the projected solution of
Lemma~\ref{en:solution}. With \(u^K=u_{\omega^K}\), it satisfies
\[
 \partial_t\omega^K-\nu\Delta\omega^K+b\partial_x\omega^K+2\partial_x\phi_{\omega^K}
 =-P_{\le K}\nabla\cdot(u^K\omega^K),\qquad
 \omega^K(0)=P_{\le K}\omega^{(0)},\qquad \omega^K|_{y=\pm1}=0 .
\]
The projection fixes \(W\) and \(\omega_L\). Suppressing the
dependence of the components on \(K\), we write
\[
 \omega_{\mathrm{ob}}=\omega^K-W,\qquad u_{\mathrm{ob}}=u^K-(A,0),\qquad
 \omega_e=\omega_{\mathrm{ob}}-\omega_L,\qquad u_e=u_{\mathrm{ob}}-u_L .
\]
Here \(\phi=\Delta^{-1}\omega_{\mathrm{ob}}\). We write
\(w_k^{\mathrm{ob}}=(\omega_{\mathrm{ob}})_k\)
and \(w_k^e=(\omega_e)_k\).
All initial norms in Proposition~\ref{prop:difference} refer to the
data in \eqref{main:data} before projection.

\begin{reduction}\label{prop:difference}
Let \(t_1>T\). For either choice
\[
 (J,q,\sigma)=([0,T],\omega_e,0)
 \quad\text{or}\quad
 ([T,t_1],\omega_{\mathrm{ob}},c_1\sqrt\nu),
\]
where \(c_1>0\) is sufficiently small and fixed, set
\(\eta(t)=e^{\sigma(t-\inf J)}\). For \(t\in J\),
\[
 \nu^{-4/15}\eta(t)\|P_{\ne}q(t)\|_{L^2(\Omega)}
 +\eta(t)\sum_{k\ne0}\|q_k(t)\|_{L^2(I)}
 +\sum_{k\ne0}|k|^{1/2}\|\eta u_{q,k}\|_{L^2(J;L^2(I))}\le C\|\omega_{\ne}^{(0)}\|_{H^3} .
\]
Moreover, \(\|P_0\omega_{\mathrm{ob}}(t)\|_{L^2(I)}
 \le C\nu^{-1/12}e^{-c\nu t}\|\omega_{\ne}^{(0)}\|_{H^3}^2\) for \(0\le t\le t_1\).
The constants are independent of \(K\) and \(t_1\).
\end{reduction}

\paragraph{Outline of the proof.}
Propositions~\ref{prop:approximation} and~\ref{prop:difference} yield
the two decay estimates uniformly in \(K\). Lemma~\ref{en:solution}
then gives convergence at each time in the weak topology of \(L^2\).
Section~\ref{phase:section} proves Proposition~\ref{prop:approximation}
and estimates the linear part of \(\mathcal R\).
Lemma~\ref{prod:p-self-all} treats \(u_L\cdot\nabla\omega_L\).

The quadratic estimate \eqref{quad:mix} costs \(\nu^{-7/12}\).
At initial size \(O(\nu^{1/3})\), an additional factor of at least
\(\nu^{1/4}\) is needed to close the estimate in
Proposition~\ref{prop:difference}. On each dyadic interval starting
at \(R\in[T_0,S)\), we subtract the response to the transport of
\(\omega_L\) by the modes \(0<|\ell|\le R\) of \(u_e\).
The factor \((R/S)^{1/16}\) in \eqref{mix:reaction-result} makes
the endpoint contributions summable. At \(S\), \eqref{early:goal}
and \eqref{close:trace} give a gain of
\(\nu^{5/18}(1+|\log\nu|)^{3/2}\) in weighted \(\ell^{6/5}\).
Estimates \eqref{close:mixed}--\eqref{close:bilinear} propagate this
bound up to \(T\). Adding \(\omega_L(T)\) to the error leaves a gain
of \(\nu^{4/15}\) by Corollary~\ref{app:h3-terminal}.
Since \(4/15>1/4\), the quadratic estimate now closes with an
exponential weight on the nonzero modes. The heat equation for the
mean then gives the quadratic bound in Remark~\ref{rem:mean}.
\begin{proof}[Proof of Theorem~\ref{thm:main}]
Lemma~\ref{en:solution} gives a unique global energy solution.
If \(\omega_{\ne}^{(0)}=0\), then \(W\) solves \eqref{eq:vort} with
velocity \((A,0)\), so both fluctuations vanish by uniqueness.
For \(\omega_{\ne}^{(0)}\ne0\), choose \(\epsilon_1,\nu_0\) small enough
for both Propositions~\ref{prop:approximation} and~\ref{prop:difference}.

We first prove \eqref{main:vorticity}--\eqref{main:velocity} for
\(\omega^K,u^K\), uniformly in \(K\ge2N\).
For \(q\in L^2(\Omega)\), the function \(P_{\ne}\phi_q\) has zero
boundary trace and satisfies \(\Delta P_{\ne}\phi_q=P_{\ne}q\).
Integration by parts gives
\[
 \|P_{\ne}u_q\|_{L^2}^2
 =\|\nabla P_{\ne}\phi_q\|_{L^2}^2
 =-\operatorname{Re}\langle P_{\ne}q,P_{\ne}\phi_q\rangle
 \le \|P_{\ne}q\|_{L^2}\|\nabla P_{\ne}\phi_q\|_{L^2},
\]
where \(\|P_{\ne}\phi_q\|_{L^2}\le\|\partial_x P_{\ne}\phi_q\|_{L^2}\)
since \(|k|\ge1\) on the nonzero modes. Thus
\(\|P_{\ne}u_q\|_{L^2}\le\|P_{\ne}q\|_{L^2}\).

\emph{The interval \(0\le t\le T\).}
The functions \(W,A\) are independent of \(x\), while both \(\omega_L\)
and \(u_L\) have zero streamwise mean. Hence
\[
 P_{\ne}\omega^K=\omega_L+P_{\ne}\omega_e,\qquad
 P_{\ne}u^K=u_L+P_{\ne}u_e .
\]
The velocity bound above and the first term in
Proposition~\ref{prop:difference} with \(q=\omega_e\) and \(\sigma=0\) give
\[
 \|P_{\ne}u_e(t)\|_{L^2}\le\|P_{\ne}\omega_e(t)\|_{L^2}
 \le C\nu^{4/15}\|\omega_{\ne}^{(0)}\|_{H^3}.
\]
For the approximation, Parseval's identity and Proposition~\ref{prop:approximation} give
\[
 \|\omega_L(t)\|_{L^2}
 =\sqrt{2\pi}\Big(\sum_{k\ne0}\|w_k^L(t)\|_{L^2(I)}^2\Big)^{1/2}
 \le\sqrt{2\pi}\sum_{k\ne0}\|w_k^L(t)\|_{L^2(I)}
 \le C\|\omega_{\ne}^{(0)}\|_{H^3}.
\]
For \(u_L\) we use the decay estimate
\((1+t)\|u_L(t)\|_{L^2}\le C\|\omega_{\ne}^{(0)}\|_{H^3}\)
from Proposition~\ref{prop:approximation}. The triangle inequality now gives
\begin{align*}
 \|P_{\ne}\omega^K(t)\|_{L^2}
 &\le C\|\omega_{\ne}^{(0)}\|_{H^3},\\
 \|P_{\ne}u^K(t)\|_{L^2}
 &\le C\big((1+t)^{-1}+\nu^{4/15}\big)\|\omega_{\ne}^{(0)}\|_{H^3}.
\end{align*}

\emph{The interval \(T\le t\le t_1\).}
At \(T\) we recover the full fluctuation
\(P_{\ne}\omega_{\mathrm{ob}}(T)=\omega_L(T)+P_{\ne}\omega_e(T)\).
For any \(t_1>T\), Proposition~\ref{prop:difference} with
\(q=\omega_{\mathrm{ob}}\) and \(\sigma=c_1\sqrt\nu\) gives
\[
 \|P_{\ne}u^K(t)\|_{L^2}\le\|P_{\ne}\omega^K(t)\|_{L^2}
 =\|P_{\ne}\omega_{\mathrm{ob}}(t)\|_{L^2}
 \le C\nu^{4/15}e^{-c_1\sqrt\nu(t-T)}\|\omega_{\ne}^{(0)}\|_{H^3}.
\]
We can use the same exponential weight on both intervals.
Indeed, for \(0<c\le c_1\) and \(\sqrt\nu\,T=\nu^{3/50}\le1\),
\[
 \begin{aligned}
 e^{c\sqrt\nu\,t}&\le e^{c\sqrt\nu\,T} &&(0\le t\le T),\\
 e^{c\sqrt\nu\,t}e^{-c_1\sqrt\nu(t-T)}
 &=e^{c\sqrt\nu\,T}e^{-(c_1-c)\sqrt\nu(t-T)}
 \le e^{c\sqrt\nu\,T} &&(T\le t\le t_1).
 \end{aligned}
\]
As \(e^{c\sqrt\nu\,T}\le e^{c_1}\) and \(\nu^{4/15}\le1\), we obtain
\eqref{main:vorticity} and \eqref{main:velocity} uniformly in \(K,\nu,t_1\)
for the projected solutions.

\emph{Passage to the limit.}
Fix \(0<\nu\le\nu_0\) and \(t\ge0\), and take \(t_1>\max\{t,T\}\).
By Lemma~\ref{en:solution}, \(\omega^K(t)\rightharpoonup\omega(t)\)
in \(L^2(\Omega)\) as \(K\to\infty\). Applying the bounded linear maps
\(P_{\ne}\) and \(q\mapsto P_{\ne}u_q\) gives
\[
 P_{\ne}\omega^K(t)\rightharpoonup\omega_{\ne}(t),\qquad
 P_{\ne}u^K(t)\rightharpoonup u_{\ne}(t)
 \quad\text{in }L^2(\Omega).
\]
The bounds for the projected solutions involve only the unprojected
norm \(\|\omega_{\ne}^{(0)}\|_{H^3}\). Weak lower semicontinuity
therefore gives \eqref{main:vorticity} and \eqref{main:velocity}
for every \(t\ge0\), with the same constants.
Since \(P_0u^2=0\), the mean flow is \(P_0v=(b+u_0^1,0)\).
Thus \(v-P_0v=u_{\ne}\) and its vorticity is \(\omega_{\ne}\).
\end{proof}

On \(I\) and \(\Omega\), \(H_0^1\) denotes the subspace of \(H^1\)
with zero traces at \(y=\pm1\), and \(H^{-1}\) its anti-dual with
pivot \(L^2\). Pairings are linear in the first argument.

\begin{lemma}[Energy solutions]\label{en:solution}
For every \(\nu>0\) and real \(\omega^{(0)}\in L^2(\Omega)\),
\eqref{eq:vort} has a unique distributional solution in
\(C([0,\infty);L^2)\cap L^2_{\mathrm{loc}}([0,\infty);H_0^1)\) with this
initial value. It satisfies
\begin{equation}\label{en:enstrophy}
 \tfrac12\|\omega(t)\|_{L^2}^2+\nu\int_0^t\|\nabla\omega(s)\|_{L^2}^2\,\dd s
    =\tfrac12\|\omega^{(0)}\|_{L^2}^2 .
\end{equation}
Projecting the datum and the nonlinearity onto \(|k|\le K\) gives a
unique solution \(\omega^K=P_{\le K}\omega^K\) in the same class.
For fixed \(\nu>0\) and every \(t\ge0\),
\(\omega^K(t)\rightharpoonup\omega(t)\) in \(L^2(\Omega)\) as \(K\to\infty\).
\end{lemma}
\begin{proof}
Fix \(\nu,t_1>0\). Use Fourier modes \(|k|\le K\) in \(x\) and the first \(n\)
Dirichlet eigenfunctions in \(y\). Testing the Galerkin equation against
its real solution \(q\) gives \eqref{en:enstrophy} for the projected
datum, by incompressibility and the skew-adjointness of
\(\partial_x\Delta^{-1}\).
Elliptic regularity and \(H^1\hookrightarrow L^4\) give
\(\|u_q q\|_{L^2_tL^2}\lesssim\|q\|_{L^\infty_tL^2}\|q\|_{L^2_tH^1}\).
Since the projections contract \(H_0^1\), the equation bounds
\(\partial_tq\) in \(L^2_tH^{-1}\) on \([0,t_1]\), uniformly in \(n,K\).

Let \(n\to\infty\) at fixed \(K\), then \(K\to\infty\). At each stage take
a subsequence \(q^{(i)}\rightharpoonup q\) in \(L^2_tH_0^1\cap H^1_tH^{-1}\).
By the continuous embedding into \(C([0,t_1];L^2)\) \cite{LionsMagenes},
evaluation at each time is bounded and linear. The same subsequence thus
converges weakly in \(L^2\) at every time. The initial traces in the
two limits are \(P_{\le K}\omega^{(0)}\) and \(\omega^{(0)}\), respectively.
Dirichlet inversion maps \(H^{-1}\) to \(H_0^1\), so \(u_{q^{(i)}}\)
is bounded in \(L^2_tH^1\cap H^1_tL^2\). By compactness
\cite[Corollary~4]{Simon}, \(u_{q^{(i)}}\to u_q\) in \(L^2_tL^2\)
along a further subsequence. For any bounded vector field \(F\),
\(u_{q^{(i)}}\cdot F\to u_q\cdot F\) strongly in \(L^2_tL^2\).
Pairing with \(q^{(i)}\rightharpoonup q\) identifies the flux against \(F\).
The uniform \(L^2_tL^2\) bound and density then give
\(u_{q^{(i)}}q^{(i)}\rightharpoonup u_q q\) in \(L^2_tL^2\).
The projected tests for \(\varphi\in L^2_tH_0^1\) converge strongly in
that space, first to \(P_{\le K}\varphi\), then to \(\varphi\). The linear
terms preserve streamwise Fourier support. In each limit, testing by \(q\)
gives \eqref{en:enstrophy} by the Lions--Magenes identity and cancellation
of the transport term by density in \(H_0^1\).

For either problem let \(h=q-\widetilde q\), where \(q\) is the real
solution just constructed and \(\widetilde q\) any energy solution with
the same datum. The flux bound gives \(\partial_t h\in L^2_tH^{-1}\).
In the projected problem, \(P_{>K}h\) solves the homogeneous linear
equation with zero datum, so \(P_{>K}h=0\). Testing by \(h\) removes the projection and cancels
transport by \(u_q\). Since \(\|u_h\|_{L^4}\lesssim\|h\|_{L^2}\),
\[
 \tfrac12\partial_t\|h\|_{L^2}^2+\nu\|\nabla h\|_{L^2}^2
 =\operatorname{Re}\langle u_h\widetilde q,\nabla h\rangle
 \le \tfrac\nu2\|\nabla h\|_{L^2}^2+
 C\nu^{-1}\|\widetilde q\|_{L^4}^2\|h\|_{L^2}^2 .
\]
As \(\widetilde q\in L^2_tL^4\), Gr\"onwall's inequality gives uniqueness.
Every subsequence has a further subsequence with this limit, proving
the asserted weak convergence.
\end{proof}

\paragraph{Flux and pressure.}
For \(u\in H^1_t L^2\cap L^2_t H^2\cap L^\infty_t H^1\)
satisfying incompressibility and the slip conditions, set
\(r=\partial_tu-\nu\Delta u+b\partial_xu+(b'u^2,0)+u\cdot\nabla u\).
Incompressibility and impermeability give \(u_0^2=0\) and make
\(\int_I u^1\,\dd y\) independent of \(x\). Integrating the first
component and using the slip conditions gives
\(\int_I r_0^1\,\dd y=\partial_t\int_I u^1\,\dd y\).
For a solution of \eqref{eq:momentum}, \(r_0^1=-P_0\partial_xP=0\)
by periodicity, so the flux is conserved. Conversely, for the solution of Lemma~\ref{en:solution},
\(u=u_\omega\in C_tH^1\cap L^2_tH^2\) and
\(\partial_tu\in L^2_tL^2\) by Dirichlet inversion, so \(r\in L^2_tL^2\)
on finite intervals. By \eqref{eq:vort}, \((r_k^1)'=ik r_k^2\).
Thus \(r_0^1\) is constant in \(y\) and vanishes by zero flux. The periodic pressure
\[
 P=-\int_{-1}^y r_0^2(t,z)\,\dd z-\sum_{k\ne0}\frac{r_k^1(t,y)}{ik}e^{ikx}
\]
belongs to \(L^2_tH^1\) by Parseval and satisfies \(\nabla P=-r\).
For initial flux \(2V\), the inverse Galilean transformation gives
\(u(t,x-Vt,y)+(V,0)\) and \(P(t,x-Vt,y)\). It preserves the two
fluctuation norms in Theorem~\ref{thm:main}.

\paragraph{The linearized equation.}
To prove the linear estimate for the evolving shear
(Corollary~\ref{loc:evolving}), we first treat the quadratic shear
and then freeze \(A\) in time. Near the critical value \(b(0)=1\), the imaginary
part of the resolvent identity controls the factor \(|y|\) in the
bound for \(A(t,y)-A(t,0)\). Farther away we localize on intervals
of length comparable to \(|k|^{-1}\).
Henceforth \(0<\nu\le1\) and \(\langle s\rangle=(1+s^2)^{1/2}\).
For \(k\ne0\), let \(\Delta_k=\partial_y^2-k^2\) denote the differential
expression and \(B_k\) the positive Dirichlet realization of \(-\Delta_k\).
We take \(\Delta_k^{-1}=-B_k^{-1}\) and set
\[
 \|(\partial_y,k)^j f\|_{L^2}^2=\sum_{\ell=0}^j|k|^{2(j-\ell)}\|f^{(\ell)}\|_{L^2}^2,\qquad
 d_k=(\sqrt{\nu |k|}+\nu k^2)^{1/2},\qquad
 s_k=\nu^{1/6}|k|^{1/3}.
\]
Unless indicated otherwise, spatial norms are taken over \(I\) for
individual modes and shears and over \(\Omega\) for fields.
On \(\R\) we use the unitary Fourier transform
\(\widehat f(\xi)=(2\pi)^{-1/2}\int_\R e^{-iy\xi}f(y)\,\dd y\).
For integers \(j\ge0\), Parseval and \(|k|\ge1\) give
\(\|P_{\ne}h\|_{H^j(\Omega)}^2\lesssim_j
\sum_{k\ne0}\|(\partial_y,k)^j h_k\|_{L^2}^2\lesssim_j\|P_{\ne}h\|_{H^j(\Omega)}^2\).
The self-adjoint operator \(B_k\) has domain \(H^2(I)\cap H_0^1(I)\)
and form domain \(D(B_k^{1/2})=H_0^1(I)\), with
\(\|B_k^{1/2}v\|_{L^2}=\|(\partial_y,k)v\|_{L^2}\).
We also write \(B_k:H_0^1\to H^{-1}\) for the associated form operator.
By duality \(B_k^{-1/2}\) extends from \(L^2\) to a map
\(H^{-1}\to L^2\) satisfying
\(\langle B_k^{-1/2}h,g\rangle=\langle h,B_k^{-1/2}g\rangle\)
for \(g\in L^2\). Thus \(B_k^{-1/2}h=B_k^{1/2}B_k^{-1}h\) and
\[
 \|h\|_-:=\sup_{0\ne v\in H_0^1(I)}
 \frac{|\langle h,v\rangle|}{\|(\partial_y,k)v\|_{L^2}}
 =\|B_k^{-1/2}h\|_{L^2}
 =\|(-\partial_y B_k^{-1}h,ik B_k^{-1}h)\|_{L^2} .
\]
For \(J=[s,s']\) we write \(L^p_J X=L^p(J;X)\), or \(L^p_t X\)
when the time interval is clear. In mixed norms the sequence index
refers to streamwise Fourier modes. For instance,
\(\|f\|_{\ell^1 L^p_J L^q}=\sum_k\|f_k\|_{L^p(J;L^q(I))}\).
For \(k\ne0\) and \(k=0\), respectively, set
\begin{align*}
 E_k(w;J)&=\|w\|_{L^\infty_J L^2}
   +\sqrt\nu\|B_k^{1/2}w\|_{L^2_J L^2}
   +d_k\|w\|_{L^2_J L^2}
   +|k|^{1/2}\|B_k^{-1/2}w\|_{L^2_J L^2}
   +s_k\big\||y|^{1/3}w\big\|_{L^2_J L^2},\\
 E_0(w;J)&=\|w\|_{L^\infty_J L^2}+\sqrt\nu\|w'\|_{L^2_J L^2}.
\end{align*}
We write \(E_k^\sigma(w;J)=E_k(e^{\sigma(t-s)}w;J)\) for \(k\ne0\)
and \(E_0^\sigma=E_0\).
For \(k\ne0\), the last two terms of \(E_k\) measure the velocity
and the additional dissipation away from the centreline, respectively.
The two terms in \(d_k^2\) balance at
\(|k|=\nu^{-1/3}\), whence
\begin{equation}\label{eq:freq}
 \frac{|k|}{d_k}\le\nu^{-1/2},\qquad
 \frac{|k|}{d_k^2}\le\min\{\nu^{-1/2}|k|^{1/2},\nu^{-1}|k|^{-1}\}
          \le\nu^{-2/3}.
\end{equation}

\subsection{Resolvent estimates for the quadratic shear}\label{sec:linear}

Resolvent bounds imply semigroup decay \cite{Wei2021}. For Poiseuille
flow we also need the faster mixing away from the centreline.
For a passive scalar with Neumann boundary conditions and no streamwise
diffusion, Coti Zelati and Gallay \cite[Theorem~1.1]{CG2023} obtained,
for \(\nu\le|k|\), the rate \(s_k^2\) when the shear rate is bounded
away from zero and the rate \(\sqrt{\nu |k|}\) for \(b(y)=1-y^2\).
To distinguish the two regimes, we use the weight
\begin{equation}\label{loc:weight}
 \mathcal W_k(y)=(d_k^2+s_k^2|y|^{2/3})^{1/2}.
\end{equation}
Fix \(k\ne0\) and write \(B=B_k\). To estimate advection by the
mean flow generated by the fluctuations, we use
\begin{equation}\label{loc:weight-mean}
 \mathcal W_k(y)^2\ge d_k^{1/2}s_k^{3/2}|y|^{1/2}
 \ge \sqrt\nu\,|k|\,|y|^{1/2}.
\end{equation}
This follows by interpolation, since \(d_k\ge\sqrt\nu\,|k|\).

\begin{lemma}[Heat evolution of the mean]\label{lin:reference}
Suppose \(\omega_0^{(0)}\in H^2(I)\cap H_0^1(I)\).
Then the heat evolution \(A\) of the initial mean velocity with zero flux satisfies
\begin{equation}\label{lin:reference-bound}
 \begin{aligned}
 \sup_{t\ge0}\big(\|A(t)\|_{W^{2,\infty}}+\|A'''(t)\|_{L^2}\big)
 &\le C\|\omega_0^{(0)}\|_{H^2(I)},\\
 \|A(t)-A(s)\|_{L^\infty}&\le C\nu|t-s|\|\omega_0^{(0)}\|_{H^2(I)} .
 \end{aligned}
\end{equation}
\end{lemma}
\begin{proof}
The Dirichlet heat semigroup is contractive and strongly continuous
in the graph norm on \(H^2\cap H_0^1\). Since \(A'=W\) and \(\int_I A=0\),
we have \(A\in C([0,\infty);H^3)\) with
\(\sup_t\|A(t)\|_{H^3}\le C\|\omega_0^{(0)}\|_{H^2}\).
The bounds follow from \(H^3(I)\hookrightarrow W^{2,\infty}(I)\) and \(\partial_t A=\nu A''\).
\end{proof}

\paragraph{The unperturbed resolvent.}
For \(\lambda\in\R\) define
\[
 \theta=(\nu/|k|)^{1/4},\qquad
 \rho=\min\{1,|1-\lambda|^{1/2}\},\qquad
 \tau=\nu k^2+s_k^2(\rho+\theta)^{2/3}.
\]
Since \(s_k^2\theta^{2/3}=\sqrt{\nu |k|}\), we have \(\tau\ge d_k^2\).
For \(0<\lambda<1\) the roots \(\pm\rho\) of \(b(y)=\lambda\) coalesce
as \(\lambda\uparrow1\). For \(\lambda\in[0,1]\), \(\tau-\nu k^2\) is comparable to
\(\sqrt{\nu |k|}\) if \(\rho\le\theta\) and to
\((\nu k^2(1-\lambda))^{1/3}\) otherwise.
The projected resolvent for Kolmogorov flow exhibits a similar dependence
on the distance to the critical values \cite[Theorem~1.3]{IMM2019}.
We shall use
\begin{equation}\label{loc:interpolation}
 \frac{s_k^3}{\tau}\left(\frac{\rho}{\sqrt\tau}
              +\frac1{|k|^{1/2}}\right)
 =\frac{s_k^3\rho}{\tau^{3/2}}+\frac{\sqrt{\nu |k|}}{\tau}\le 2,
 \qquad
 \big\||y|^{1/3}w\big\|_{L^2}^3\le \|yw\|_{L^2}\|w\|_{L^2}^2 .
\end{equation}
For the first inequality use \(\tau^{3/2}\ge s_k^3(\rho+\theta)\)
and \(\tau\ge\sqrt{\nu |k|}\). The second follows from H\"older's inequality. Set
\[
 \mathcal M_\lambda(w)=\sqrt\tau\|w\|_{L^2}+\sqrt\nu\|(\partial_y,k)w\|_{L^2}
       +|k|^{1/2}\|B^{-1/2}w\|_{L^2}+s_k\big\||y|^{1/3}w\big\|_{L^2}.
\]

\begin{lemma}[Poiseuille resolvent]\label{lin:resolvent}
Let \(R=(\nu B+ik(b-2B^{-1}-\lambda))^{-1}\). Write the forcing as
\(F=F_2+F_-+F_++\mathcal W_k\zeta\), with \(F_2,\zeta\in L^2\),
\(F_-\in H^{-1}\), and \(F_+\in H_0^1\).
For \(w=RF\) or \(w=R^*F\),
\begin{equation}\label{lin:frozen-all}
  \mathcal M_\lambda(w)
 +\frac{\|yw\|_{L^2}}{\rho/\sqrt\tau+|k|^{-1/2}}
 \le C\left(\tau^{-1/2}\|F_2\|_{L^2}+\nu^{-1/2}\|F_-\|_-
 +|k|^{-1/2}\|(\partial_y,k)F_+\|_{L^2}+\|\zeta\|_{L^2}\right).
\end{equation}
\end{lemma}
\begin{proof}
The real part of the form is \(\nu\|B^{1/2}w\|_{L^2}^2\).
The Lax--Milgram theorem gives \(R:H^{-1}\to H_0^1\) and the adjoint
resolvent \(R^*\) with \(k\) replaced by \(-k\).
For \(F\in H^{-1}\) and \(h\in L^2\), testing the two equations against
\(R^*h\) and \(RF\), respectively, gives
\(\langle RF,h\rangle=\langle F,R^*h\rangle\).
As \(b\) and \(B^{-1}\) preserve real functions, \(R^*F=\overline{R\overline F}\).

\emph{Step 1. The scalar bound on the real axis.}
By conjugation it suffices to take \(k>0\) and \(w=RF\).
For \(F\in L^2\), \(w\in D(B)\) and \(\phi=-B^{-1}w\in H^4\).
Since \(\phi''=w+k^2\phi\), we have \(w=\phi=\phi''=0\) at \(y=\pm1\).
These are precisely the boundary conditions in the auxiliary Navier-slip
problem of Chen, Ding, Lin and Zhang \cite{CDLLZ2026} with
\((k_1,k_3)=(k,0)\). We retain streamwise diffusion and take \(\lambda\) real.
Testing against \(w\) gives
\[
 \nu\|(\partial_y,k)w\|_{L^2}^2=\operatorname{Re}\langle F,w\rangle,\qquad
 k\big[(1-\lambda)\|w\|_{L^2}^2-\|yw\|_{L^2}^2-2\|B^{-1/2}w\|_{L^2}^2\big]
 =\operatorname{Im}\langle F,w\rangle .
\]
We claim that
\[
 \tau\|w\|_{L^2}+\sqrt{\nu\tau}\|(\partial_y,k)w\|_{L^2}\le C\|F\|_{L^2} .
\]
The real part bounds \(\nu k^2\|w\|_{L^2}\) by \(\|F\|_{L^2}\)
and the derivative term by \((\tau\|w\|_{L^2}\|F\|_{L^2})^{1/2}\).
It remains to bound \(s_k^2(\rho+\theta)^{2/3}\|w\|_{L^2}\) for small
\(\nu\), since otherwise \(\tau\le C\nu k^2\).

Near the boundary we use a lower bound for \(b-2B^{-1}\).
We first show that
\(\|\sqrt b\,z\|_{L^2}^2\ge\tfrac52\|B^{-1/2}z\|_{L^2}^2\) for all \(z\in L^2\).
Indeed, \(d=b(16-b)>0\) in \(I\) and
\(Bd\ge d-d''=40+4b-b^2\ge5d/(2b)\). For \(v\in C_c^\infty(I)\),
\[
 \|B^{1/2}v\|_{L^2}^2
 =\int_I\left(d^2|(v/d)'|^2+\frac{Bd}{d}|v|^2\right)\,\dd y
 \ge\tfrac52\|v/\sqrt b\|_{L^2}^2 .
\]
The inequality extends to \(H_0^1\) by density and Fatou's lemma.
Take \(v=B^{-1}z\) and use
\(\|B^{1/2}v\|_{L^2}^2=\langle z,v\rangle\le\|\sqrt b\,z\|_{L^2}\|v/\sqrt b\|_{L^2}\).
Thus
\(\langle(b-2B^{-1})z,z\rangle\ge\tfrac15\|\sqrt b\,z\|_{L^2}^2\).
Put \(h_0=(\nu/|k|)^{1/3}\). For \(\lambda\le4h_0\) the imaginary part gives
\[
 |k|\,\|\sqrt b\,w\|_{L^2}^2
 \le5\|F\|_{L^2}\|w\|_{L^2}+20|k|h_0\|w\|_{L^2}^2 .
\]
On \(1-|y|\le40h_0\), integrate \(w'\) from the nearer endpoint.
On the complement, if nonempty, \(b\ge40h_0\). Since
\(h_0^2/\nu=(|k|h_0)^{-1}=s_k^{-2}\), we obtain
\[
 \|w\|_{L^2}^2\le(40h_0)^2\|w'\|_{L^2}^2+(40h_0)^{-1}\|\sqrt b\,w\|_{L^2}^2
 \le Cs_k^{-2}\|F\|_{L^2}\|w\|_{L^2}+\tfrac12\|w\|_{L^2}^2 .
\]
This covers critical layers meeting the boundary as well as \(\lambda\le0\).

Suppose now that \(\lambda>4h_0\). First let \(1-\lambda\le16\theta^2\).
The imaginary part gives
\(|k|\,\|yw\|_{L^2}^2\le16\sqrt{\nu |k|}\|w\|_{L^2}^2+\|F\|_{L^2}\|w\|_{L^2}\).
By integration by parts, \(\|w\|_{L^2}^2\le2\|yw\|_{L^2}\|w'\|_{L^2}\).
Combining this with \(\nu\|w'\|_{L^2}^2\le\|F\|_{L^2}\|w\|_{L^2}\) gives
\(\nu |k|\,\|w\|_{L^2}^2\le64\sqrt{\nu |k|}\|w\|_{L^2}\|F\|_{L^2}
+4\|F\|_{L^2}^2\). Hence \(\sqrt{\nu |k|}\|w\|_{L^2}\le C\|F\|_{L^2}\),
which suffices for \(\rho\le4\theta\).
For \(\lambda\ge1\) the imaginary part also gives
\(|k|\rho^2\|w\|_{L^2}\le\|F\|_{L^2}\), and
\(s_k^2\rho^{2/3}=(|k|\rho^2)^{1/3}(\sqrt{\nu |k|})^{2/3}\).

In the remaining case \(y_1=-\rho,\ y_2=\rho\) and \(\rho>4\theta\).
Balancing diffusion and transport fixes the layer width \(h\) by
\[
 h=\left(\frac{\nu}{2|k|\rho}\right)^{1/3},\qquad
 \frac{\nu}{h^2}=2|k|\rho h=s_k^2(2\rho)^{2/3}.
\]
If \(|k|h\ge1\), the real part suffices since \(\nu/h^2\le\nu k^2\).
Otherwise \(h/\rho=2^{-1/3}(\theta/\rho)^{4/3}<1/8\).
For \(\rho<1/2\) this gives \(1-\rho>2h\), and for \(\rho\ge1/2\)
we have \(1-\rho=\lambda/(1+\rho)>2h_0\ge2h\).
Thus the two \(2h\)-neighbourhoods are disjoint and contained in \(I\).

We use the estimate for separated critical layers from the proof of
the Navier-slip resolvent bound in \cite{CDLLZ2026}, keeping the full
separation \(y_2-y_1=2\rho\). The layer width \(\delta=h\) in that
estimate satisfies
\[
 |k_1|h^3(y_2-y_1)=\nu,\qquad
 h/\theta=(\theta/(2\rho))^{1/3}<1,\qquad \theta<(y_2-y_1)/4 .
\]
In the notation of \cite{CDLLZ2026}, \(\|w\|_{L^2}^2\lesssim E_2(w)\).
The estimate for this auxiliary energy gives, for an absolute \(C_0\ge1\),
\[
 \|w\|_{L^2}^2\le C_0\left(
 \frac{\|F\|_{L^2}\|w\|_{L^2}}{2|k|\rho h}
 +\frac{\|F\|_{L^2}^2}{(2|k|\rho h)^2}
 +h\|w\|_{L^\infty}^2+h^2\|w'\|_{L^2}^2\right).
\]
The zero trace of \(w\) and the real part of the equation give
\[
 C_0h\|w\|_{L^\infty}^2\le\tfrac14\|w\|_{L^2}^2+4C_0^2h^2\|w'\|_{L^2}^2,
 \qquad h^2\|w'\|_{L^2}^2\le\frac{\|F\|_{L^2}\|w\|_{L^2}}{2|k|\rho h}.
\]
Young's inequality bounds the remaining mixed term by another
\(\tfrac14\|w\|_{L^2}^2+C(2|k|\rho h)^{-2}\|F\|_{L^2}^2\).
Absorption gives \(2|k|\rho h\|w\|_{L^2}\le C\|F\|_{L^2}\),
as required since \(\rho+\theta\le2\rho\).

\emph{Step 2. Velocity estimates via the Rayleigh equation.}
On the real axis we prove the following velocity bounds
(cf.\ \cite{CDLLZ2026,DingLin2025})
\begin{equation}\label{lin:base2}
 \tau\|RF_2\|_{L^2}+\sqrt{|k|\tau}\|B^{-1/2}RF_2\|_{L^2}
 \le C\|F_2\|_{L^2} ,
\end{equation}
\begin{equation}\label{lin:baseplus}
 \|B^{-1/2}RF_+\|_{L^2}\le C|k|^{-1}\|(\partial_y,k) F_+\|_{L^2} .
\end{equation}
Following \cite{CDLLZ2026}, we introduce a complex spectral parameter
only in the auxiliary Rayleigh equation. For \(\|g\|_{L^2}=1\) and
\(\eta>0\), let \(z\) solve
\[
 (b-2B^{-1}-\lambda+i\eta)z=B^{-1/2}g .
\]
Self-adjointness of \(b-2B^{-1}\) gives a unique \(L^2\) solution.
Since \((b-\lambda+i\eta)z=B^{-1/2}g+2B^{-1}z\in H_0^1\), division
by the smooth nonvanishing factor \(b-\lambda+i\eta\) gives \(z\in H_0^1\).

We claim that \(\|B^{-1/2}z\|_{L^2}\) is bounded uniformly in
\(\lambda,\eta,k\). For \(\lambda\le0\) use the bound on
\(\|\sqrt b\,z\|_{L^2}^2\) from Step~1, and for \(\lambda\ge1\) use
\(b\le1\). In either case, taking real parts gives
\[
 \tfrac12\|B^{-1/2}z\|_{L^2}^2
 \le |\operatorname{Re}\langle B^{-1/2}g,z\rangle|\le\|B^{-1/2}z\|_{L^2} .
\]
For \(0<\lambda<1\), put \(\Phi=-B^{-1}z\). Then
\[
 (y^2-(1-\lambda+i\eta))\Delta_k\Phi-2\Phi=-B^{-1/2}g,\qquad \Phi(\pm1)=0 .
\]
Here \(1-\lambda\in(0,1)\) lies in the range of \(y^2\), which has one
nondegenerate critical point and nonzero derivative at both endpoints.
The forcing \(-B^{-1/2}g\) has unit form norm and zero trace.
The high-frequency limiting absorption estimate of Chen, Ding, Lin
and Zhang \cite{CDLLZ2026} applies to this Dirichlet problem.
Choose \(\epsilon_2>0\) small, then an integer \(k_0\ge3\) large, both
independent of the Galerkin cutoff. For \(k\ge k_0\) and \(0<\eta\le\epsilon_2\),
\[
 \|B^{-1/2}z\|_{L^2}=\|(\partial_y,k)\Phi\|_{L^2}
 \le C\|(\partial_y,k)B^{-1/2}g\|_{L^2}=C .
\]
For \(1\le k<k_0\) we use the fixed-frequency limiting absorption
estimate of Wei, Zhang and Zhao \cite{WZZ2019}. Their inflection point
criterion applies since \((y^2)''=2\). Lemma~\ref{lin:inviscid-spectrum}
and the discussion following it verify the weak spectral condition
independently of the viscous estimates.
Applying their estimate with frequency \(k\), spectral parameter
\(1-\lambda+i\eta\) and datum \(-B^{-1/2}g\) gives
\(\|\Phi\|_{H^1}\le C_k\|B^{-1/2}g\|_{H^1}\le C_k\)
for \(0<\eta<\epsilon_0(k)\), uniformly in \(1-\lambda\in(0,1)\).
Since \(k>0\), we have \(\|(\partial_y,k)\Phi\|_{L^2}\le k\|\Phi\|_{H^1}\).
Taking the maximum of \(k C_k\) over \(1\le k<k_0\) gives a uniform
bound on the common strip
\[
 0<\eta\le\tfrac12\min\{\epsilon_2,\epsilon_0(1),\ldots,\epsilon_0(k_0-1)\}.
\]
The strip width is independent of \(k,\nu\). For larger \(\eta\), self-adjointness gives
\(\|B^{-1/2}z\|_{L^2}\le|k|^{-1}\|z\|_{L^2}\le k^{-2}\eta^{-1}\le C\).
Thus for all real \(\lambda\) and \(\eta>0\),
\(\eta\|z\|_{L^2}^2=\operatorname{Im}\langle B^{-1/2}g,z\rangle
 \le\|B^{-1/2}z\|_{L^2}\le C\).

To control the viscous term we take \(\eta=\tau/|k|\) in the
Rayleigh equation, keeping \(\lambda\) real in \(R\).
Since \(y^2\le\rho^2+|b-\lambda|\),
\(2|y|/|b-\lambda+i\eta|\le C(\rho/\eta+\eta^{-1/2})\).
Differentiating the Rayleigh equation and using \(\|(B^{-1}z)'\|_{L^2}\le\|B^{-1/2}z\|_{L^2}\) gives
\[
 \|z'\|_{L^2}\le C\eta^{-1}
  +\left\|\frac{2y}{b-\lambda+i\eta}\right\|_{L^\infty}\|z\|_{L^2}
 \le C(\eta^{-1}+\rho\eta^{-3/2})\le C\sqrt{|k|/\nu}.
\]
Indeed, \(\eta\ge\theta^2=\sqrt{\nu/|k|}\) and
\(\eta^{3/2}\ge\sqrt{\nu/|k|}(\rho+\theta)\).
Also \(|k|\,\|z\|_{L^2}\le C\sqrt{|k|/\nu}\) since \(\eta\ge\nu |k|\).
Testing the viscous equation against \(z\) and using
\(\langle w,i\eta z\rangle=-i\eta\langle w,z\rangle\) yields
\[
 ik\langle w,B^{-1/2}g\rangle
 =\langle F,z\rangle-\nu\langle(\partial_y,k)w,(\partial_y,k)z\rangle
    +k\eta\langle w,z\rangle .
\]
For \(F=F_2\) the scalar estimate bounds the right-hand side by
\[
 C\big(\eta^{-1/2}\|F_2\|_{L^2}+\sqrt{\nu |k|}\|(\partial_y,k)w\|_{L^2}
           +\sqrt{|k|\tau}\|w\|_{L^2}\big)
 \le C\sqrt{|k|/\tau}\|F_2\|_{L^2} .
\]
Taking the supremum over \(g\) proves \eqref{lin:base2}, also for \(R^*\)
by conjugation.

For \(w=RF_+\), duality in \eqref{lin:base2} and the real part
of the equation for \(w\) give
\begin{align*}
 \sqrt{|k|\tau}\|w\|_{L^2}
 &=\sqrt{|k|\tau}\sup_{\|g\|_{L^2}=1}|\langle B^{1/2}F_+,B^{-1/2}R^*g\rangle|
 \le C\|(\partial_y,k)F_+\|_{L^2} ,\\
 \nu\|(\partial_y,k)w\|_{L^2}^2
 &\le\|(\partial_y,k)F_+\|_{L^2}\|B^{-1/2}w\|_{L^2} .
\end{align*}
Thus the two terms without derivatives in the test against \(z\) satisfy
\[
 |\langle F_+,z\rangle|+|k|\eta|\langle w,z\rangle|
 \le C\big(\|(\partial_y,k)F_+\|_{L^2}+\sqrt{|k|\tau}\|w\|_{L^2}\big)
 \le C\|(\partial_y,k)F_+\|_{L^2} .
\]
Using the energy bound for the viscous term and taking the supremum over \(g\), we obtain
\begin{align*}
 |k|\,\|B^{-1/2}w\|_{L^2}
 &\le C\|(\partial_y,k)F_+\|_{L^2}+
   C\big(|k|\,\|(\partial_y,k)F_+\|_{L^2}\|B^{-1/2}w\|_{L^2}\big)^{1/2}\\
 &\le C'\|(\partial_y,k)F_+\|_{L^2}+\tfrac{|k|}{2}\|B^{-1/2}w\|_{L^2} .
\end{align*}
Absorbing the last term proves \eqref{lin:baseplus}. The energy inequality then yields
\(\sqrt{\nu |k|}\|(\partial_y,k)RF_+\|_{L^2}\le C\|(\partial_y,k)F_+\|_{L^2}\).
Conjugation gives the same estimates for either sign of \(k\) and for \(R^*\).

\emph{Step 3. Negative-order sources.}
The real part of the adjoint equation and
\eqref{lin:base2}--\eqref{lin:baseplus} give
\[
 \nu\|B^{1/2}R^*h\|_{L^2}^2=\operatorname{Re}\langle h,R^*h\rangle\le
 \begin{cases}
 C\tau^{-1}\|h\|_{L^2}^2,& h\in L^2,\\
 C|k|^{-1}\|B^{1/2}h\|_{L^2}^2,& h\in H_0^1 .
 \end{cases}
\]
For \(F_-\in H^{-1}\) and \(h\in L^2\), the duality identity gives
\[
 |\langle RF_-,h\rangle|=|\langle F_-,R^*h\rangle|
 \le\|F_-\|_-\|B^{1/2}R^*h\|_{L^2}.
\]
Take \(h=\sqrt\tau\,g\) in the first estimate and
\(h=|k|^{1/2}B^{-1/2}g\in H_0^1\) in the second, with \(\|g\|_{L^2}=1\).
In both cases \(\sqrt\nu\|B^{1/2}R^*h\|_{L^2}\le C\). Taking suprema
over \(g\) bounds \(\sqrt\tau\|RF_-\|_{L^2}\) and
\(|k|^{1/2}\|B^{-1/2}RF_-\|_{L^2}\) by \(C\nu^{-1/2}\|F_-\|_-\).
Testing the forward equation against \(RF_-\) gives
\(\nu\|B^{1/2}RF_-\|_{L^2}^2\le\|F_-\|_-\,\|B^{1/2}RF_-\|_{L^2}\).
This proves the three unweighted bounds. In particular
\(\|\partial_y F^2\|_-\le\|F^2\|_{L^2}\) for every \(F^2\in L^2\)
since the test functions have zero trace.

\emph{Step 4. The weighted estimate near \(y=0\).}
Let \(D\) denote the sum of the source norms in \eqref{lin:frozen-all}.
For \(\zeta=0\), Steps~1--3 bound
\(\sqrt\tau\|w\|_{L^2}+\sqrt\nu\|B^{1/2}w\|_{L^2}+
|k|^{1/2}\|B^{-1/2}w\|_{L^2}\) by \(CD\).
Pairing \(F_2,F_-,F_+\) with \(w\) in the corresponding dual norms
gives \(|\langle F,w\rangle|\le CD^2\). For \(w=RF\), taking imaginary parts yields
\[
 \|yw\|_{L^2}^2+2\|B^{-1/2}w\|_{L^2}^2
 =(1-\lambda)\|w\|_{L^2}^2-k^{-1}\operatorname{Im}\langle F,w\rangle .
\]
For \(\rho<1\) use \(|1-\lambda|=\rho^2\), and for \(\rho=1\) use \(|y|\le1\).
In either case \(\|yw\|_{L^2}\le C(\rho/\sqrt\tau+|k|^{-1/2})D\), so
\eqref{loc:interpolation} gives
\[
 s_k^3\big\||y|^{1/3}w\big\|_{L^2}^3
 \le C\frac{s_k^3}{\tau}\left(\frac{\rho}{\sqrt\tau}
                    +\frac1{|k|^{1/2}}\right)D^3\le CD^3 .
\]
This proves \eqref{lin:frozen-all} for \(\zeta=0\), including the
adjoint estimate by conjugation.

For \(w=R(\mathcal W_k\zeta)\) we again take
\(h=\sqrt\tau\,g\) and \(h=|k|^{1/2}\,B^{-1/2}g\), \(\|g\|_{L^2}=1\).
Applying the adjoint estimate with \(h\) as \(F_2\) and \(F_+\),
respectively, gives \(\mathcal M_\lambda(R^*h)\le C\). Hence
\[
 |\langle w,h\rangle|
 \le\|\zeta\|_{L^2}\|\mathcal W_k R^*h\|_{L^2}
 \le\|\zeta\|_{L^2}\mathcal M_\lambda(R^*h)\le C\|\zeta\|_{L^2} .
\]
Taking suprema gives \(\sqrt\tau\|w\|_{L^2}+|k|^{1/2}\|B^{-1/2}w\|_{L^2}\le C\|\zeta\|_{L^2}\).
Put \(Y=\|yw\|_{L^2}/(\rho/\sqrt\tau+|k|^{-1/2})\).
By \eqref{loc:interpolation},
\(s_k^3\||y|^{1/3}w\|_{L^2}^3\le2Y(\sqrt\tau\|w\|_{L^2})^2\).
As \(d_k\le\sqrt\tau\), Young's inequality gives
\[
 \|\mathcal W_k w\|_{L^2}\le
 \sqrt\tau\|w\|_{L^2}+2^{1/3}Y^{1/3}(\sqrt\tau\|w\|_{L^2})^{2/3}
 \le C(\|\zeta\|_{L^2}+Y).
\]
For \(\rho<1\), dividing the identity for the imaginary part by
\((\rho/\sqrt\tau+|k|^{-1/2})^2\ge\max\{\rho^2/\tau,|k|^{-1}\}\) gives
\[
 Y^2\le\tau\|w\|_{L^2}^2+\|\zeta\|_{L^2}\|\mathcal W_k w\|_{L^2}
 \le C\|\zeta\|_{L^2}^2+C\|\zeta\|_{L^2}Y
 \le C'\|\zeta\|_{L^2}^2+\tfrac12Y^2 .
\]
Thus \(Y\le C\|\zeta\|_{L^2}\), also for \(\rho=1\) since then
\(Y\le\sqrt\tau\|w\|_{L^2}\). It follows that
\(\|\mathcal W_k w\|_{L^2}\le C\|\zeta\|_{L^2}\) and
\(\nu\|(\partial_y,k)w\|_{L^2}^2=\operatorname{Re}\langle\zeta,\mathcal W_k w\rangle\le C\|\zeta\|_{L^2}^2\).
Linearity and conjugation complete the proof.
\end{proof}

\subsection{Localization for a fixed shear}

\begin{proposition}[Frozen shear]\label{loc:frozen}
Fix \(k\ne0\) and \(\lambda\in\R\), and let \(A=A(y)\) be real.
There exist absolute constants \(\epsilon,\sigma_0>0\) such that if
\(\|A\|_{W^{2,\infty}}\le\epsilon\nu^{1/3}\) and
\(0\le\sigma\le \sigma_0 d_k^2\), then the operator
\[
 \mathcal P=\nu B+ik\big(b+A-A(0)+(-2+A'')B^{-1}-\lambda\big)-\sigma
\]
and its adjoint are isomorphisms from \(H_0^1\) onto \(H^{-1}\).
Here \(A(0)\) denotes the value at the centreline. If
\(\mathcal P w=F\) or \(\mathcal P^* w=F\), with \(F\) as in
Lemma~\ref{lin:resolvent}, then
\begin{equation}\label{loc:est}
 \mathcal M_\lambda(w)
 \le C\left(\tau^{-1/2}\|F_2\|_{L^2}+\nu^{-1/2}\|F_-\|_-
 +|k|^{-1/2}\|(\partial_y,k)F_+\|_{L^2}+\|\zeta\|_{L^2}\right).
\end{equation}
The same assertions hold if the term \(ikA''B^{-1}\) is omitted
from \(\mathcal P\).
\end{proposition}
\begin{proof}
Take \(\epsilon\le1\). We first isolate the transport perturbation
\(ik(A-A(0))\). Since
\((ikA''B^{-1})^*=-ikB^{-1}A''\) and \(B\ge k^2\),
\begin{align*}
 \|ikA''B^{-1}w\|_{L^2}
 &\le \|A''\|_{L^\infty}|k|\,\|B^{-1}w\|_{L^2}\le \epsilon\nu^{1/3}\|B^{-1/2}w\|_{L^2},\\
 \|(\partial_y,k)(ikB^{-1}(A''w))\|_{L^2}
 &=|k|\,\|B^{-1/2}(A''w)\|_{L^2}\le \epsilon\nu^{1/3}\|w\|_{L^2} .
\end{align*}
We treat the curvature perturbation as \(F_2\) in the forward
equation and as \(F_+\) in the adjoint equation, since
\(B^{-1}(A''w)\) has zero trace. As \(\tau\ge d_k^2\ge\sqrt{\nu |k|}\),
the curvature term and the shift in either equation contribute at most
\[
 C\left(\frac{\epsilon\nu^{1/3}}{\sqrt{|k|\tau}}+\frac{\sigma}{\tau}\right)\mathcal M_\lambda(w)
 \le C(\epsilon\nu^{1/12}+\sigma_0)\mathcal M_\lambda(w).
\]
We may therefore omit the shift and curvature terms until after
localization. For the reduced operator the adjoint estimate follows
by complex conjugation.

\emph{Step 1. Near the critical value \(b(0)=1\).}
Fix \(L_0\ge1\) large and suppose
\(\rho\le 8L_0\max\{|k|^{-1},\theta,\|A\|_{W^{2,\infty}}\}\).
We apply Lemma~\ref{lin:resolvent} on the whole interval, treating
\(ik(A-A(0))w\) as an \(L^2\) source. The bound
\(|A(y)-A(0)|\le\epsilon\nu^{1/3}|y|\) gives
\begin{equation}\label{loc:center-cost}
 \frac{|k|}{\sqrt\tau}\|(A-A(0))w\|_{L^2}
 \le \epsilon\nu^{1/3}\left(\frac{|k|\rho}{\tau}+\sqrt{\frac{|k|}{\tau}}\right)
     \frac{\|yw\|_{L^2}}{\rho/\sqrt\tau+|k|^{-1/2}} .
\end{equation}
For \(|k|\le\nu^{-1/3}\) both \(\theta\) and \(\|A\|_{W^{2,\infty}}\)
are at most \(|k|^{-1}\), so \(|k|\rho\le8L_0\).
For the first term use \(\tau\ge\nu^{1/3}(|k|\rho)^{2/3}\) when
\(\rho>0\), observing that the term vanishes when \(\rho=0\).
For the second use \(\tau\ge\sqrt{\nu |k|}\). Thus
\[
 \nu^{1/3}\left(\frac{|k|\rho}{\tau}+\sqrt{\frac{|k|}{\tau}}\right)
 \le (|k|\rho)^{1/3}+(\nu |k|^3)^{1/12}
 \le 2L_0^{1/3}+1.
\]
For \(|k|\ge\nu^{-1/3}\), both \(|k|^{-1}\) and \(\theta\) are at most
\(\nu^{1/3}\). Thus \(\rho\le 8L_0\nu^{1/3}\) and \(\tau\ge\nu k^2\) give
\[
 \nu^{1/3}\left(\frac{|k|\rho}{\tau}+\sqrt{\frac{|k|}{\tau}}\right)
 \le \frac{8L_0}{\nu^{1/3}|k|}+\frac{1}{(\nu^{1/3}|k|)^{1/2}}
 \le 8L_0+1 .
\]
Thus the last term on the left of \eqref{lin:frozen-all} absorbs
\eqref{loc:center-cost} provided \(C(8L_0+1)\epsilon\le1/4\), with
\(C\) as in \eqref{lin:frozen-all}.

\emph{Step 2. Away from the critical value \(b(0)=1\).}
Suppose \(\rho>8L_0\max\{|k|^{-1},\theta,\|A\|_{W^{2,\infty}}\}\).
We now freeze \(A\) on the scale \(r=L_0/|k|\).
Choose smooth real cutoffs of bounded overlap on \(\overline I\) with
\(\sum_j\chi_j^2=1\), \(\operatorname{supp}\chi_j\subset\{|y-y_j|\le2r\}\),
\(y_j\in\overline I\) and \(|\chi_j^{(\ell)}|\le Cr^{-\ell}\) for \(\ell=1,2\).
Set \(\lambda_j=\lambda-(A(y_j)-A(0))\). We use
\([B^{\pm1},\chi]w=B^{\pm1}(\chi w)-\chi B^{\pm1}w\) and, for real cutoffs,
\(\langle\chi F,v\rangle=\langle F,\chi v\rangle\) on \(H^{-1}\times H_0^1\).
Localizing in \(y\) gives
\[
 \big[\nu B+ik(b-2B^{-1}-\lambda_j)\big](\chi_j w)
 =\chi_jF-ik(A-A(y_j))\chi_j w+
          \nu[B,\chi_j]w-2ik[B^{-1},\chi_j]w .
\]
Write \(Q_j\) for the right-hand side and \(\rho_j,\tau_j\)
for the parameters at \(\lambda_j\). To sum the local bounds we need
\eqref{loc:est} for \(\chi_jw\) with source \(Q_j\) and the original \(\tau\).
If \(\rho_j\ge\rho/2\), then \(\tau_j\ge2^{-2/3}\tau\) and
Lemma~\ref{lin:resolvent} applies since \(\mathcal W_k\) is independent
of \(\lambda\). If \(\rho_j<\rho/2\), then \(\chi_j\) is supported
away from the critical layers. Indeed, \(|1-\lambda_j|=\rho_j^2\)
and
\[
 \|A\|_{W^{2,\infty}}|y_j|\ge|\lambda-\lambda_j|
 \ge |1-\lambda|-|1-\lambda_j|\ge3\rho^2/4 .
\]
Since \(\|A\|_{W^{2,\infty}}<\rho/(8L_0)\), we have \(|y_j|\ge6L_0\rho\).
Thus \(2r<\rho/4\le |y_j|/4\), so on \(\operatorname{supp}\chi_j\)
we have \(|y|\le2|y_j|\) and
\(y^2-(1-\lambda_j)\ge (3|y_j|/4)^2-\rho^2/4\ge|y_j|^2/2\).
Testing the localized equation against \(\chi_j w\) gives
\[
 (\operatorname{Re}-\operatorname{sgn}(k)\operatorname{Im})\langle Q_j,\chi_j w\rangle
 =\nu\|(\partial_y,k)(\chi_j w)\|_{L^2}^2+2|k|\,\|B^{-1/2}(\chi_j w)\|_{L^2}^2
 +|k|\int_I(y^2-1+\lambda_j)|\chi_j w|^2\,\dd y .
\]
The right-hand side dominates
\[
 c\big(\nu\|(\partial_y,k)(\chi_j w)\|_{L^2}^2+|k|\,\|B^{-1/2}(\chi_j w)\|_{L^2}^2
                         +|k|\,|y_j|^2\|\chi_j w\|_{L^2}^2\big)\ge c'\mathcal M_\lambda(\chi_j w)^2 .
\]
Indeed, \(\nu k^2\|\chi_j w\|_{L^2}^2\le\nu\|(\partial_y,k)(\chi_j w)\|_{L^2}^2\).
Moreover, \(s_k^2=|k|\theta^{4/3}\) and \(\theta\le\rho\lesssim |y_j|\)
give, on \(\operatorname{supp}\chi_j\),
\[
 s_k^2\big[(\rho+\theta)^{2/3}+|y|^{2/3}\big]
 \le C|k|\theta^{4/3}|y_j|^{2/3}\le C|k|\,|y_j|^2 .
\]
Decompose \(Q_j=Q_{j,2}+Q_{j,-}+Q_{j,+}+\mathcal W_k\zeta_j\) as in
Lemma~\ref{lin:resolvent}. By form duality for \(Q_{j,\pm}\) and
\(\|\mathcal W_k\chi_jw\|_{L^2}\le\mathcal M_\lambda(\chi_jw)\),
\[
 |\langle Q_j,\chi_j w\rangle|
 \le \mathcal M_\lambda(\chi_j w)
 \big(\tau^{-1/2}\|Q_{j,2}\|_{L^2}+\nu^{-1/2}\|Q_{j,-}\|_-
       +|k|^{-1/2}\|(\partial_y,k) Q_{j,+}\|_{L^2}+\|\zeta_j\|_{L^2}\big).
\]
This proves the local bound in the second case as well. In both cases
\(|A-A(y_j)|\le2r\epsilon\nu^{1/3}\) on the support of \(\chi_j\),
so the variation of \(A\) contributes at most
\begin{equation}\label{loc:good-cost}
 C\epsilon\nu^{1/3}|k| r\,\tau^{-1}\mathcal M_\lambda(\chi_j w)
 \le CL_0\epsilon(|k|\rho)^{-2/3}\mathcal M_\lambda(\chi_j w).
\end{equation}

\emph{Step 3. Summation of the localized estimates.}
Since \(\sum_j\chi_j^2=1\), \(\sum_j\chi_j\chi_j'=0\) and
\(r^{-1}=|k|/L_0\), bounded overlap gives
\[
 \sum_j\|(\partial_y,k)(\chi_j v)\|_{L^2}^2
 =\|(\partial_y,k)v\|_{L^2}^2+\sum_j\|\chi_j'v\|_{L^2}^2
 \le (1+CL_0^{-2})\|(\partial_y,k)v\|_{L^2}^2 .
\]
Conversely, for \(v_j\in H_0^1\),
\[
 \Big\|(\partial_y,k)\sum_j\chi_jv_j\Big\|_{L^2}^2
 \le C\sum_j(\|(\partial_y,k)v_j\|_{L^2}^2+r^{-2}\|v_j\|_{L^2}^2)
 \le C(1+L_0^{-2})\sum_j\|(\partial_y,k)v_j\|_{L^2}^2.
\]
Duality in the second estimate gives
\(\sum_j\|\chi_j F_-\|_-^2\le C\|F_-\|_-^2\). The first estimate
and \(\langle F_-,v\rangle=\sum_j\langle\chi_j F_-,\chi_j v\rangle\)
give the converse bound up to a constant. In particular, since
\(\|w\|_-=\|B^{-1/2}w\|_{L^2}\),
\[
 \mathcal M_\lambda(w)^2 \lesssim \sum_j\mathcal M_\lambda(\chi_j w)^2
 \lesssim \mathcal M_\lambda(w)^2 .
\]
The same comparison holds for the localized source norms since
\(\mathcal W_k\) commutes with \(\chi_j\). We place the commutators in
\(H^{-1}\) and \(H_0^1\), respectively, by setting
\[
 Q_{j,-}=\chi_j F_-+\nu[B,\chi_j]w,\qquad
 Q_{j,+}=\chi_j F_+-2ik[B^{-1},\chi_j]w ,
\]
and include the transport error in \(Q_{j,2}\). We claim that
\begin{align*}
 \left(\sum_j\nu\|[B,\chi_j]w\|_-^2\right)^{1/2}
 &\le C\sqrt\nu(r^{-1}+|k|^{-1}r^{-2})\|w\|_{L^2},\\
 \left(\sum_j|k|\,\|(\partial_y,k)[B^{-1},\chi_j]w\|_{L^2}^2\right)^{1/2}
 &\le C|k|^{-1/2}(r^{-1}+|k|^{-1}r^{-2})\|B^{-1/2}w\|_{L^2} .
\end{align*}
The identity \([B,\chi_j]w=-2\partial_y(\chi_j'w)+\chi_j''w\) gives
\(\|[B,\chi_j]w\|_-\le 2\|\chi'_jw\|_{L^2}+|k|^{-1}\|\chi_j''w\|_{L^2}\)
by duality.
For the second commutator put \(q=B^{-1}w\). Both \(B^{-1}(\chi_jw)\)
and \(\chi_jq\) belong to \(H^2\cap H_0^1\) even when \(\operatorname{supp}\chi_j\)
meets the boundary. Their difference satisfies
\[
 B[B^{-1},\chi_j]w=\chi_j w-B(\chi_jq)
 =2\chi'_j q'+\chi_j''q .
\]
Using \(\|(\partial_y,k)B^{-1}f\|_{L^2}=\|B^{-1/2}f\|_{L^2}\le|k|^{-1}\|f\|_{L^2}\),
we obtain
\[
 \|(\partial_y,k)[B^{-1},\chi_j]w\|_{L^2}
 \le|k|^{-1}\|2\chi_j'q'+\chi_j''q\|_{L^2},\qquad
 \|q'\|_{L^2}+|k|\,\|q\|_{L^2}\le\sqrt2\|B^{-1/2}w\|_{L^2}.
\]
Squaring and summing proves both estimates, since
\(\sum_j|\chi_j^{(\ell)}|^2\le C r^{-2\ell}\) for \(\ell=1,2\). As \(r^{-1}+|k|^{-1}r^{-2}\le2|k|/L_0\),
the commutators contribute at most
\[
 \frac{C}{L_0}\big(\sqrt\nu\,|k|\,\|w\|_{L^2}
                +|k|^{1/2}\|B^{-1/2}w\|_{L^2}\big)
 \le\frac{C}{L_0}\mathcal M_\lambda(w).
\]
In the outer region, \(|k|\rho>8L_0\). Summing the local estimates
in \(\ell^2_j\) and using \eqref{loc:good-cost} thus bounds the total error
by \(C(L_0^{-1}+L_0^{1/3}\epsilon)\mathcal M_\lambda(w)\).
Restoring the shift and curvature terms in both regions gives
\eqref{loc:est} with the additional term
\[
 C\big[L_0^{-1}+L_0^{1/3}\epsilon+\epsilon\nu^{1/12}+\sigma_0\big]
 \mathcal M_\lambda(w)
\]
on the right. First choose \(L_0\) so that \(C/L_0\le1/4\). Then take
\(\epsilon,\sigma_0\) small enough for the absorption in Step~1 and for
\(CL_0^{1/3}\epsilon\le1/4\) and \(C(\epsilon+\sigma_0)\le1/4\).
Since \(\nu\le1\), the coefficient is at most \(3/4\). This proves
\eqref{loc:est}. The compact embedding \(H_0^1\Subset L^2\) makes both
operators compact perturbations of \(\nu B:H_0^1\to H^{-1}\).
The estimate implies injectivity, and the Fredholm alternative gives surjectivity.
\end{proof}

\subsection{Space--time estimates}

For passive scalars on the torus, Coble and He
\cite[Theorem~1.2]{CH2024} obtained the rate \(\sqrt{\nu |k|}\)
for small \(\nu\) under geometric and temporal regularity assumptions
on the transport and auxiliary profiles. The vorticity equation
also contains the nonlocal term \(ikU''B_k^{-1}w\). We freeze the
transport coefficient \(A\) on intervals of length comparable to
\(d_k^{-2}\) and control \(ikA''B_k^{-1}w\) by the velocity estimate.

\begin{corollary}[Space--time estimate]\label{loc:evolving}
Let \(A\) be real and satisfy \eqref{lin:reference-bound} with the
constant of Lemma~\ref{lin:reference} and \(\|\omega_0^{(0)}\|_{H^2}\le c_0\nu^{1/3}\)
for sufficiently small \(c_0>0\). For \(U=b+A\), let
\(L_{U,0}=-\nu\partial_y^2\) and \(L_{U,k}(t)=\nu B_k+ik(U+U''B_k^{-1})\)
for \(k\ne0\), both with Dirichlet boundary conditions. Let
\(J=[s,s']\). For \(k\ne0\), the solution
\(w\in C(J;L^2)\cap L^2(J;H_0^1)\) of
\[
 \partial_t w+L_{U,k}(t)w=ikF^1+\partial_y F^2+G+F^0+F^++\mathcal W_k\zeta
\]
satisfies, for \(0\le\sigma\le c d_k^2\) and \(\eta(t)=e^{\sigma(t-s)}\),
\begin{equation}\label{lin:space-time-bound}
 \begin{aligned}
 E_k^\sigma(w;J)
 &\le C\Big(\|w(s)\|_{L^2}+\frac{|k|}{d_k}\|\eta F^1\|_{L^2_J L^2}
       +\nu^{-1/2}\|\eta F^2\|_{L^2_J L^2}+d_k^{-1}\|\eta G\|_{L^2_J L^2}\\
 &\qquad\qquad+\|\eta F^0\|_{L^1_J L^2}
       +|k|^{-1/2}\|(\partial_y,k)(\eta F^+)\|_{L^2_J L^2}
       +\|\eta\zeta\|_{L^2_J L^2}\Big).
 \end{aligned}
\end{equation}
Here \(w(s)\in L^2\), \(F^+\in L^2(J;H_0^1)\), \(F^0\in L^1_J L^2\)
and \(F^1,F^2,G,\zeta\in L^2_J L^2\). Since \(s_k |y|^{1/3}\le\mathcal W_k\),
the same estimate holds with \(s_k |y|^{1/3}\zeta\) in place of \(\mathcal W_k\zeta\).
For \(k=0\), \(\partial_t w-\nu w''=\partial_y F^2+F^0\) gives
\begin{equation}\label{lin:heat0}
 E_0(w;J)\le C\big(\|w(s)\|_{L^2}+\nu^{-1/2}\|F^2\|_{L^2_J L^2}+\|F^0\|_{L^1_J L^2}\big).
\end{equation}
All constants are absolute.
\end{corollary}
\begin{proof}
First take \(J\) finite, \(k\ne0\) and \(F^0\in L^2_JL^2\).
The full right-hand side \(f\) lies in \(L^2_JH^{-1}\). For fixed
\(k,\nu\) the lower-order terms act boundedly on \(L^2\).
Indeed, \eqref{lin:reference-bound} gives continuity of \(A\) in \(H^2\)
by interpolation, and \(B^{-1}:L^2\to L^\infty\).
Since \(ik(U-2B^{-1})\) is skew-adjoint and
\(\|kA''B^{-1}\|_{2\to2}\le Cc_0\nu^{1/3}|k|^{-1}\), the parabolic
form is coercive after a scalar shift. The variational theory
\cite{LionsMagenes} gives a unique solution in
\(L^2_JH_0^1\cap H^1(J;H^{-1})\).

\emph{Step 1. A fixed profile.}
Freeze \(A\) at time \(r_0\) and omit the curvature perturbation.
Then \(L=\nu B+ik(b+A(r_0)-2B^{-1})\) and \(L^*\) are maximally accretive
on \(D(B)\), being bounded skew-adjoint perturbations of \(\nu B\).
Proposition~\ref{loc:frozen} applies if \(Cc_0\le\epsilon\).

Consider \(\partial_t w+Lw=f\) with \(w(s)=0\) and \(F^0=0\).
Extend the sources by zero outside \(J\) and \(w\) by zero before \(s\)
and by the homogeneous evolution after \(s'\). The traces match, and the energy identity gives
\(\nu\|(\partial_y,k)w\|_{L^2(\R;L^2)}\le\|\,\|f\|_-\,\|_{L^2(\R)}\).
Thus \(w\in L^2(\R;H_0^1)\cap H^1(\R;H^{-1})\) and
\((i\xi+L)\widehat w=\widehat f\) in \(H^{-1}\) for a.e.\ \(\xi\).
Take \(\sigma=0\) and \(\lambda=-\xi/k-A(r_0,0)\) in Proposition~\ref{loc:frozen},
so \(b+A(r_0)-A(r_0,0)-\lambda=b+A(r_0)+\xi/k\).
Since \(\partial_y:L^2\to H^{-1}\) is bounded, the transform of
\(\partial_yF^2\) is \(\partial_y\widehat F^2\), with
\(\|\partial_y\widehat F^2\|_-\le\|\widehat F^2\|_{L^2}\).
Apply \eqref{loc:est} without the curvature perturbation, with
\((F_2,F_-,F_+)=(ik\widehat F^1+\widehat G,\partial_y\widehat F^2,\widehat F^+)\)
and weighted source \(\mathcal W_k\widehat\zeta\).
Plancherel's theorem and \(\sqrt\tau\ge d_k\) give the \(L^2_t\) bounds
in \eqref{lin:space-time-bound}. For the supremum the energy identity gives
\(\tfrac12\|w(t)\|_{L^2}^2\le\int_s^t|\langle f,w\rangle|\,\dd r\), where
\begin{align*}
 |\langle f,w\rangle|
 &\le (|k|\|F^1\|_{L^2}+\|G\|_{L^2})\|w\|_{L^2}
 +\|F^2\|_{L^2}\|w'\|_{L^2}\\
 &\quad +\|(\partial_y,k)F^+\|_{L^2}\|B^{-1/2}w\|_{L^2}
 +\|\zeta\|_{L^2}\|\mathcal W_k w\|_{L^2}.
\end{align*}
Since \(\|\mathcal W_k w\|_{L^2}\le d_k\|w\|_{L^2}+s_k\||y|^{1/3}w\|_{L^2}\),
Cauchy--Schwarz in time gives the desired bound at \(\sigma=0\).
Changing \(k\) to \(-k\) gives the same estimates for \(L^*\).

For the homogeneous equation the energy identity controls the
supremum and derivative terms by \(C\|w(s)\|_{L^2}\). We estimate the
other three terms by duality. Solve \(-\partial_t q+L^*q=h\), \(q(s')=0\).
For \(\|g\|_{L^2_J L^2}=1\), take successively
\[
 h=d_kg,\qquad h=|k|^{1/2} B^{-1/2}g,\qquad h=\mathcal W_k g .
\]
These have unit source norm as \(G,F^+,\mathcal W_k\zeta\), respectively,
since \(\|(\partial_y,k)B^{-1/2}g\|_{L^2_J L^2}=\|g\|_{L^2_J L^2}\).
Time reversal and the estimate for \(L^*\) with zero initial data
give \(\|q(s)\|_{L^2}\le C\). The product rule in the energy space now yields
\[
 \left|\int_J\langle w,h\rangle\,\dd t\right|
   =|\langle w(s),q(s)\rangle|\le C\|w(s)\|_{L^2} .
\]
Taking the supremum over \(g\) bounds \(d_k\|w\|_{L^2_J L^2}\),
\(|k|^{1/2}\|B^{-1/2}w\|_{L^2_J L^2}\) and \(\|\mathcal W_kw\|_{L^2_J L^2}\),
respectively. The last norm controls \(s_k\||y|^{1/3}w\|_{L^2_J L^2}\).
For the term \(F^0\), Minkowski's inequality applied to Duhamel's
formula bounds the response in \(E_k\) by
\(\int_s^{s'}E_k(e^{-(\cdot-r)L}F^0(r);[r,s'])\,\dd r
\le C\|F^0\|_{L^1_J L^2}\).

\emph{Step 2. The time-dependent profile.}
Set \(v=\eta w\) and \(\ell=M d_k^{-2}\), where \(M\ge1\) will be
chosen independently of \(\nu,k\). Take a locally finite smooth real partition
\(\sum_j\chi_j(t)^2=1\) on \(\R\), with bounded overlap, supports of
diameter at most \(2\ell\) and \(|\partial_t\chi_j|\le C/\ell\).
For each cutoff meeting \(J\), choose \(r_j\in J\cap\operatorname{supp}\chi_j\).
Then \(v_j=\chi_j v\) satisfies
\[
 (\partial_t+\nu B+ik(b+A(r_j)-2B^{-1}))v_j
   =\chi_j\eta f+\partial_t\chi_j\,v
    +\sigma v_j-ik(A(t)-A(r_j))v_j-ikA''(t)B^{-1}v_j .
\]
Apply Step~1 on \(J\) with \(v_j(s)=\chi_j(s)w(s)\), treating the last
four terms as \(G\). By \eqref{lin:reference-bound},
\(\|A(t)-A(r_j)\|_{L^\infty}\le Cc_0\nu^{4/3}\ell\) on \(\operatorname{supp}\chi_j\cap J\).
Using \(d_k^4\ge\nu |k|\), \(d_k|k|^{1/2}\ge\nu^{1/4}\)
and \(|k|\,\|B^{-1}v_j\|_{L^2}\le\|B^{-1/2}v_j\|_{L^2}\), we find
\begin{align*}
 d_k^{-1}\|\sigma v_j-ik(A(t)-A(r_j))v_j\|_{L^2_J L^2}
 &\le\left(\frac{\sigma}{d_k^2}
     +C\frac{M c_0\nu^{4/3}|k|}{d_k^4}\right)d_k\|v_j\|_{L^2_J L^2}
 \le (c+CMc_0\nu^{1/3})E_k(v_j;J),\\
 d_k^{-1}\|ikA''B^{-1}v_j\|_{L^2_J L^2}
 &\le Cc_0\nu^{1/3}d_k^{-1}\|B^{-1/2}v_j\|_{L^2_J L^2}
 \le Cc_0\nu^{1/12} E_k(v_j;J).
\end{align*}
Since \(\sum_j|\partial_t\chi_j|^2\le C\ell^{-2}\), the remaining error
satisfies
\(\sum_j d_k^{-2}\|\partial_t\chi_j\,v\|_{L^2_J L^2}^2
\le CM^{-2}d_k^2\|v\|_{L^2_J L^2}^2\).

Only finitely many cutoffs meet \(J\), so at fixed \(\nu,k\) we have
\(Y=(\sum_j E_k(v_j;J)^2)^{1/2}<\infty\).
The squared \(L^2_J\) norms and the squared norms of the initial data add
exactly. Since \(\sup_J\sum_j\|v_j(t)\|_{L^2}^2
\le\sum_j\sup_J\|v_j(t)\|_{L^2}^2\), we have \(E_k(v;J)\le5Y\).
For the \(L^1_J\) source, Minkowski's inequality and \(\sum_j\chi_j^2=1\) give
\((\sum_j\|\chi_j\eta F^0\|_{L^1_J L^2}^2)^{1/2}
\le\|\eta F^0\|_{L^1_J L^2}\).
Summing in \(\ell^2_j\) bounds \(Y\) by \(C\) times the sum of the
data and source norms in \eqref{lin:space-time-bound} plus
\[
 C_1(M^{-1}+c+Mc_0\nu^{1/3}+c_0\nu^{1/12})Y .
\]
Here \(C_1\) is independent of \(M,\nu,k,J\).
Choose \(M\ge\max\{1,8C_1\}\), then \(c\le1/(8C_1)\), and decrease
\(c_0\) so that \(C_1(M+1)c_0\le1/4\) and the frozen estimate applies.
As \(\nu\le1\), the error is at most \(Y/2\).
Absorption gives \eqref{lin:space-time-bound} since \(E_k^\sigma(w;J)=E_k(v;J)\).

Approximate \(F^0\in L^1_JL^2\) by \(L^2_JL^2\) sources. Applying
the estimate to differences gives convergence in
\(C(J;L^2)\cap L^2_JH_0^1\). The equation gives
\(\partial_t w-F^0\in L^2_JH^{-1}\), and uniqueness follows by applying
the variational theory to the homogeneous difference.
For \(k=0\), testing the heat equation against \(w\) and using Young's
inequality and the same approximation proves \eqref{lin:heat0}.
Monotone convergence extends both bounds to \(s'=\infty\).
\end{proof}

\section{Euler profiles and the viscous approximation}
\label{phase:section}

Inviscid damping controls the velocity in Proposition~\ref{prop:approximation}.
The Gaussian \(e^{-\frac43\nu k^2t^3y^2}\) gives no decay at the centreline.
There, vorticity depletion \eqref{app:h3-point} supplies the decay of
\(\omega_L(T)\) and the gain in \eqref{mix:reaction-result}.

\subsection{Damping and depletion near the stationary streamline}

Fix \(k\in\mathbb Z\setminus\{0\}\). For initial vorticity \(f\)
the linearized Euler equation reads
\[
 (\partial_t+ikb)w^E+2ik\psi^E=0,\qquad
 \Delta_k\psi^E=w^E,\quad \psi^E(\pm1)=0,\quad w^E(0)=f.
\]
The generator \(-ik(b-2B_k^{-1})\) is skew-adjoint on \(L^2\) and, for
fixed \(k\), bounded on \(H^j(I)\) for \(j\ge0\) by elliptic regularity.
Thus the group is unitary on \(L^2\), and the profile
\(\widetilde w=e^{iktb}w^E\) satisfies
\(\partial_t\widetilde w=-2ik e^{iktb}\psi^E\).
For \(f\in H^1(I)\) this gives \(\widetilde w(t,\pm1)=f(\pm1)\).

Removing the constant part of the shear gives
\((\partial_t-ik(y^2+2B_k^{-1}))(e^{ikt}w^E)=0\),
the equation for the shear \(V=y^2\) at frequency \(-k\).
As observed in \cite{IIJ2024}, strict positivity of \(V''\) on
\(\overline I\) suffices for the spectral condition used there.
We verify it for real \(k\ne0\) because rescaling to the unit interval
introduces half-integer frequencies.

\begin{lemma}[Absence of eigenvalues]\label{lin:inviscid-spectrum}
Suppose that \(V\in C^3(\overline I)\), \(V''>0\) and \(V\) attains
its minimum in \(I\). For every \(k\in\R\setminus\{0\}\), the operator
\(V+V''B_k^{-1}\) on \(L^2(I)\) has no eigenvalues and no generalized
embedded eigenvalues in the sense of \cite{IIJ2024}.
\end{lemma}
\begin{proof}
By subtracting a constant we may assume \(\min V=0\). We use the
Dirichlet realization of \(B_k\) for real \(k\ne0\). Given an eigenpair
\((\lambda,h)\), set \(\psi=B_k^{-1}h\in H^2\cap H_0^1\).
All level sets have measure zero, so \(V''\psi/(V-\lambda)=-h\) in \(L^2(I)\).
Testing \(B_k\psi=h\) against \(\psi\) yields
\[
 \|(\partial_y,k)\psi\|_{L^2}^2+\int_I\frac{V''|\psi|^2}{V-\lambda}\,\dd y=0.
\]
The imaginary part excludes nonreal \(\lambda\), and positivity excludes
\(\lambda\le0\). At the minimum the spectral condition in \cite{IIJ2024}
excludes only ordinary eigenvalues.

For \(\lambda>0\) all roots of \(V-\lambda\) are simple. In the ordinary
eigenvalue problem, square integrability forces \(\psi\) to vanish at
each root. In the generalized problem of \cite{IIJ2024} the equation
for \(\psi\in H_0^1\) is
\[
 B_k\psi+\operatorname{p.v.}\frac{V''\psi}{V-\lambda}
 +i\pi\sum_{V(z)=\lambda}\frac{V''(z)\psi(z)}{|V'(z)|}\delta_z=0 .
\]
Near each root \(z\), the one-dimensional Sobolev inequality gives,
for \(g\in H_0^1(I)\),
\[
 \frac{V''(y)\psi(y)\overline{g(y)}}{V(y)-\lambda}
 =\frac{V''(z)\psi(z)\overline{g(z)}}{V'(z)(y-z)}
  +O_z\!\left(|y-z|^{-1/2}\|\psi\|_{H^1}\|g\|_{H^1}\right)
\]
with vanishing pole coefficient at the endpoints. Thus the principal
value defines an element of \(H^{-1}(I)\). Taking the imaginary part
of the pairing with \(\psi\) gives
\(\sum_{V(z)=\lambda}V''(z)|\psi(z)|^2/|V'(z)|=0\).
Since \(V''>0\), \(\psi\) vanishes at every root. Near a root,
\(|V(y)-\lambda|\ge c_z|y-z|\), so Hardy's inequality on either side
gives \(\psi/(V-\lambda)\in L^2\). The atoms vanish and \(\psi\in H^2\).
The quadratic form identity therefore holds in both cases.

On \(\{V>\lambda\}\) the potential is positive. On each component of
\(\{V<\lambda\}\) set \(d=\lambda-V\). For a smooth function \(g\)
compactly supported in that component, integration by parts gives
\[
 \int d^2|(g/d)'|^2
 =\int\!\left(|g'|^2+\frac{d''}d|g|^2\right)
 =\int (|g'|^2-V'' d^{-1}|g|^2)\ge0 .
\]
By \(\int |g|^2/d\le\|g/d\|_{L^2}\|g\|_{L^2}\) and Hardy's inequality
at the zeros of \(d\), the bound extends by density to \(H_0^1\) of each
component. Since \(\psi\) has zero trace there, summation gives
\(0\ge k^2\|\psi\|_{L^2}^2\), a contradiction.
\end{proof}

We return to \(k\in\mathbb Z\setminus\{0\}\). For \(V=y^2\), the
velocity estimates of Wei, Zhang and Zhao \cite{WZZ2019} for symmetric
shears and the depletion estimate of Ionescu, Iyer and Jia \cite{IIJ2024}
give
\begin{equation}\label{app:Euler1}
 \|(\partial_y,k)\psi^E(t)\|_{L^2}\le C|k|^{-1/2}\langle t\rangle^{-1}\|f\|_{H^1(I)},\qquad
 \|\psi^E(t)\|_{L^2}\le C|k|^{-1/2}\langle t\rangle^{-2}\|f\|_{H^2(I)},
\end{equation}
\begin{equation}\label{app:Euler2}
 |\widetilde w(t,y)|\le C\big(|y|^{7/4}+\langle t\rangle^{-7/8}\big)\|(\partial_y,k)^4 f\|_{L^2}.
\end{equation}
These estimates require \(f\in H^1,H^2,H^4\), respectively.
Reversing the signs of both the vorticity and the stream function
leaves the scalar equation and the velocity norms unchanged.

For \(V=y^2\), Lemma~\ref{lin:inviscid-spectrum} excludes eigenvalues of
\(-ik(V+2B_k^{-1})\) for \(k\ne0\). Hence the discrete spectral projection
in \cite{WZZ2019} vanishes on mean-free vorticities. On \(D(B_k)\) the
stream function operator satisfies
\[
 B_k^{-1}(VB_k+2)\psi=V\psi+2B_k^{-1}\partial_y(V'\psi).
\]
The second term maps \(L^2\) into \(H_0^1\) via \(H^{-1}\) and is
therefore compact on \(L^2\). For an eigenvalue \(\lambda\notin[0,1]\),
the identity \(\psi=2(\lambda-V)^{-1}B_k^{-1}\partial_y(V'\psi)\)
gives first \(\psi\in H_0^1\), then \(\psi\in D(B_k)\) since
\((V'\psi)'\in L^2\). Thus \(B_k\psi\) would be an eigenvector of
\(V+2B_k^{-1}\), a contradiction.
The shear is smooth and even, with \(V'>0\) on \((0,1]\).
For \(0<\lambda\le1\) the weak Rayleigh equation in \cite{WZZ2019}
agrees with the generalized equation above, including at \(\lambda=1\).
At \(\lambda=0\) there are no simple roots. Testing the bilinear
formulation in \cite{WZZ2019} against \(\overline\psi\) gives
\[
 \|(\partial_y,k)\psi\|_{L^2}^2+
 \lim_{a\downarrow0}\int_{a<|y|<1}\frac{2|\psi(y)|^2}{y^2}\,\dd y=0 .
\]
Hence \(\psi=0\). For \(e^{-ikx}f(y)\), the \(H^{-1/2}_xH^1_y\) and
\(H^{1/2}_xH^2_y\) norms in \cite{WZZ2019} contribute the factors
\(\langle k\rangle^{-1/2}\) and \(\langle k\rangle^{1/2}\), respectively.
Dividing the cross-stream velocity bound by \(|k|\) gives the
second inequality in \eqref{app:Euler1}.

To apply the result of \cite{IIJ2024} on the unit interval, set
\(Y=(1+y)/2\), \(\tau=t/2\), \(\widetilde b(Y)=(2Y-1)^2\) and \(\ell=-2k\).
For \((t,y)=(2\tau,2Y-1)\), the pair \(e^{i\ell x+ikt}(w^E(t,y),\psi^E(t,y)/4)\)
solves their vorticity and stream function equations for \(\widetilde b\).
Indeed,
\(\partial_\tau=2\partial_t\),
\((\partial_Y^2-\ell^2)(e^{ikt}\psi^E/4)=e^{ikt}w^E\) and
\(-i\ell\partial_Y^2\widetilde b/4=4ik\).
The sole critical point is \(Y=1/2\). For every \(\ell\ne0\),
the Dirichlet identity \(\ell^2-\partial_Y^2=4B_{\ell/2}\) transforms
the Rayleigh operator into \(y^2+2B_{\ell/2}^{-1}\).
Both singular terms in the generalized equation scale by the same factor
of four as the differential operator, since \(\partial_Y\widetilde b=4y\)
and \(\delta(Y-(1+z)/2)=2\delta(y-z)\) at every simple root \(z\).
Thus Lemma~\ref{lin:inviscid-spectrum} verifies the spectral hypothesis
of \cite{IIJ2024} even for odd \(\ell\). At \(\ell=-2k\) the mean-free
datum \(e^{i\ell x}f(2Y-1)\) has \(H^4\) norm comparable to
\(\|(\partial_y,k)^4 f\|_{L^2}\) uniformly in \(k\), and the evolution
preserves \(H^4\) at fixed frequency. Summing the local and nonlocal
bounds gives \eqref{app:Euler2} since \(|Y-1/2|=|y|/2\) and \(\tau=t/2\).
Both results extend to complex data by linearity. They allow arbitrary
boundary values of \(f\), as required since the frequency cutoff used
below to pass from \(H^4\) to \(H^3\) can alter the traces.
The next lemma controls the boundary terms in the commuted Euler equation.

\begin{lemma}[Boundary traces and the forced linearized Euler equation]\label{app:boundary-trace}
For \(f,h\in L^2(I)\), let \(w^E\) solve the homogeneous linearized
Euler equation with datum \(f\), and let \(w\) solve the same equation
with datum \(h\) and forcing \(F\in L^2(0,\infty;H^1(I))\). Then
\begin{align}
 \sum_{\pm}\|(\psi^E)'(\cdot,\pm1)\|_{L^2(0,\infty)}
 &\le C|k|^{-1/2}\|f\|_{L^2},\label{app:boundary-trace-bound}\\
 \|w\|_{L^\infty_t L^2}
 &\le \|h\|_{L^2}+C|k|^{-1/2}\|(\partial_y,k)F\|_{L^2_t L^2}.\label{app:forced}
\end{align}
No boundary condition is imposed on \(F\).
\end{lemma}
\begin{proof}
\emph{Step 1. Interior estimate.}
Corollary~\ref{loc:evolving} implies
\begin{equation}\label{app:inviscid-smoothing}
 |k|^{1/2}\,\|(\partial_y,k)\psi^E\|_{L^2(0,\infty;L^2)}\le C\|f\|_{L^2} .
\end{equation}
Indeed, for fixed \(k\) the Euler generator preserves \(D(B_k)\) and is bounded
there. For \(f\in D(B_k)\) we have \(w^E\in C([0,R];D(B_k))\) for all \(R>0\).
Apply \eqref{lin:space-time-bound} on \([0,R]\) with \(A=\sigma=0\)
and \(F^0=(\partial_t+L_{b,k})w^E=\nu B_kw^E\).
Since \(\|(\partial_y,k)\psi^E\|_{L^2}=\|B_k^{-1/2}w^E\|_{L^2}\),
\[
 |k|^{1/2}\,\|(\partial_y,k)\psi^E\|_{L^2(0,R;L^2)}
 \le C\left(\|f\|_{L^2}+\nu\int_0^R\|B_kw^E(t)\|_{L^2}\,\dd t\right).
\]
For fixed \(k,R,f\) the integral is finite and independent of \(\nu\).
Let \(\nu\downarrow0\). By unitarity, changing the datum from \(f\) to \(f_n\)
changes the left-hand side by at most \((R/|k|)^{1/2}\|f_n-f\|_{L^2}\).
Density of \(D(B_k)\) in \(L^2\) and then \(R\to\infty\) give
\eqref{app:inviscid-smoothing} uniformly in \(k\).

\emph{Step 2. The traces.}
For \(f\in L^2\), \(\psi^E=-B_k^{-1}w^E\in C([0,R];H^2\cap H_0^1)\).
Green's identity gives
\[
 \pm(\psi^E)'(t,\pm1)=\int_I h_\pm(y)w^E(t,y)\,\dd y,
 \qquad h_\pm(y)=\frac{\sinh(|k|(1\pm y))}{\sinh(2|k|)}.
\]
Multiply \(h_\pm\) by a smooth cutoff supported in \(\{\pm y>1/2\}\)
and equal to one on \(\{\pm y\ge3/4\}\), and denote the product by \(q\).
Since \(h_\pm-q\in H_0^1\) and
\(\|(\partial_y,k)(h_\pm-q)\|_{L^2}\le C|k|e^{-|k|/4}\), integration
by parts and \eqref{app:inviscid-smoothing} bound
\(\|\langle w^E,h_\pm-q\rangle\|_{L^2_t}\) by \(C|k|^{-1/2}\|f\|_{L^2}\).
For the pairing with \(q\), use Duhamel's formula
\[
 w^E(t)=e^{-iktb}f-2ik\int_0^t e^{-ik(t-s)b}\psi^E(s)\dd s .
\]
Since \(b\) is one-to-one and \(|b'|\ge1\) on the support of \(q\),
Plancherel's theorem gives
\[
 \int_{\R}\left|\int_I e^{-iktb(y)}q(y)f(y)\,\dd y\right|^2\dd t
 =\frac{2\pi}{|k|}\int_{\operatorname{supp}q}
 \frac{|q(y)f(y)|^2}{|b'(y)|}\,\dd y\le C|k|^{-1}\|f\|_{L^2}^2 .
\]
In the convolution, multiply each factor by \(e^{-\varepsilon t}\)
for \(\varepsilon>0\) and extend it by zero to \(t<0\). Both factors are
integrable in time by unitarity and elliptic regularity. Since
\(\sqrt{2\pi}\,\widehat{\mathbf{1}_{\{t\ge0\}}e^{-(\varepsilon+ikb)t}}(\tau)
=(\varepsilon+i(\tau+kb))^{-1}\), the transformed Duhamel term is
\[
 -2ik\int_I\frac{q(y)\widehat{e^{-\varepsilon t}\psi^E}(\tau,y)}
 {\varepsilon+i(\tau+kb(y))}\dd y.
\]
By \eqref{app:inviscid-smoothing} and Plancherel,
\(\widehat\psi=\widehat{e^{-\varepsilon t}\psi^E}(\tau,\cdot)\in H_0^1(I)\)
for a.e.\ \(\tau\). On the branch \(\{\pm y>1/2\}\cap I\) supporting \(q\),
\(z=b(y)\) is a diffeomorphism onto \((0,3/4)\).
On this branch set \(G(b(y))=q(y)\widehat\psi(y)/|b'(y)|\).
Since \(\widehat\psi(\pm1)=0\) and \(q\) vanishes near \(|y|=1/2\),
\(G\in H_0^1(0,3/4)\). Its zero extension satisfies
\(\|G\|_{H^1(\R)}\le C\|(\partial_y,k)\widehat\psi\|_{L^2}\) since
\(|b'|\ge1\), \(|b''|=2\) and \(|q|+|k|^{-1}|q'|\le C\).
For \(\lambda\in\R\), \(\eta\ne0\), subtracting \(G(\lambda)\) on
\(|z-\lambda|<1\) and using Cauchy--Schwarz elsewhere yields
\[
 \left|\int_{\R}\frac{G(z)}{z-\lambda+i\eta}\,\dd z\right|
 \le \pi|G(\lambda)|+\|G'\|_{L^2}\int_{-1}^1|z|^{-1/2}\,\dd z
 +\sqrt2\|G\|_{L^2}\le C\|G\|_{H^1}.
\]
Here \(\big|\int_{-1}^1(z+i\eta)^{-1}\,\dd z\big|\le\pi\).
Taking \(\lambda=-\tau/k\) and \(\eta=-\varepsilon/k\) cancels the factor
\(k\) in the transformed Duhamel term. Plancherel and
\eqref{app:inviscid-smoothing} bound its squared \(L^2_\tau\) norm by
\(C\int_\R\|(\partial_y,k)\widehat\psi\|_{L^2}^2\,\dd\tau
\le C|k|^{-1}\|f\|_{L^2}^2\).
Monotone convergence as \(\varepsilon\downarrow0\) in the time domain
proves \eqref{app:boundary-trace-bound}.

\emph{Step 3. Duality.}
To prove \eqref{app:forced}, solve the homogeneous equation backwards
on \([0,t]\) with \(\|q(t)\|_{L^2(I)}=1\). Set \(\chi=-B_k^{-1}q\).
Skew-adjointness gives
\[
 \langle w(t),q(t)\rangle=\langle h,q(0)\rangle+
 \int_0^t\langle F(s),q(s)\rangle\,\dd s.
\]
Since \(q=\Delta_k\chi\), integration by parts gives
\[
 \langle F,q\rangle=-\langle (\partial_y,k)F,(\partial_y,k)\chi\rangle+
 [F\overline{\chi'}]_{-1}^1 .
\]
The trace inequality on the adjacent interval of length \(|k|^{-1}\)
gives \(|F(\pm1)|^2\le 2|k|^{-1}\|(\partial_y,k)F\|_{L^2}^2\).
After time reversal \(q\) solves the equation at frequency \(-k\).
Applying \eqref{app:inviscid-smoothing} in the interior and
\eqref{app:boundary-trace-bound} at the boundary yields
\[
 \int_0^t|\langle F,q\rangle|\,\dd s
 \le C(|k|^{-1/2}+|k|^{-1})\|(\partial_y,k)F\|_{L^2(0,t;L^2)}.
\]
Taking the supremum over the terminal data proves \eqref{app:forced}.
\end{proof}
The commuted Euler equation involves a harmonic lift of the boundary
values of \((\psi^E)'\) (see also \cite{CDLLZ2026}). Lemma~\ref{app:boundary-trace}
controls this lift for arbitrary initial traces.

\begin{lemma}[Uniform profile bounds]\label{app:profile-lemma}
Fix \(k\ne0\). For initial vorticity \(f\in H^2(I)\) write
\(M_k=\|(\partial_y,k)^2 f\|_{L^2}\). Then
\begin{equation}\label{app:phase-profile}
 \|\widetilde w'(t)\|_{L^2}\le CM_k,\qquad
 |\widetilde w(t,y)|\le CM_k\big(|y|^{1/2}+\langle t\rangle^{-1/2}\big),
\end{equation}
\begin{equation}\label{app:sharp-W}
 |k|\,\|\widetilde w(t)\|_{L^\infty}
 +\langle t\rangle^{3/2}\|\partial_t\widetilde w(t)\|_{L^\infty}
 +|k|^{-1/2}\langle t\rangle^2\|\partial_t\widetilde w(t)\|_{L^2}\le CM_k .
\end{equation}
\end{lemma}
\begin{proof}
The operator \(\partial_y+iktb'\) commutes with
\(\partial_t+ikb\). Set \(Z=(\partial_y+iktb')w^E\),
\(\Psi=-B_k^{-1}Z\) and \(J^E=(\partial_y+iktb')\psi^E-\Psi\).
Since \(b^{(3)}=0\) and \(\psi^E,\Psi\) vanish at the boundary,
\begin{align*}
 (\partial_t+ikb)Z+2ik\Psi&=-2ikJ^E,\qquad Z(0)=f',\\
 \Delta_k J^E&=2iktb''(\psi^E)',\qquad J^E(\pm1)=(\psi^E)'(\pm1).
\end{align*}
With \(h_\pm\) as in Step~2 of Lemma~\ref{app:boundary-trace},
\(J_0^E=J^E-\sum_\pm(\psi^E)'(\pm1)h_\pm\) solves
\(B_kJ_0^E=-2iktb''(\psi^E)'\) with zero trace. Testing against \(J_0^E\)
and integrating by parts gives
\(\|(\partial_y,k)J_0^E\|_{L^2}\le2|k|t|b''|\|\psi^E\|_{L^2}\).
Since \(\|(\partial_y,k)h_\pm\|_{L^2}^2=|k|\coth(2|k|)\),
\[
 |k|^{-1/2}\|(\partial_y,k)(2ikJ^E)\|_{L^2}
 \le C|k|\sum_\pm| (\psi^E)'(\pm1)|
       +C|k|^{3/2}t\|\psi^E\|_{L^2} .
\]
By \eqref{app:boundary-trace-bound} the first term has \(L^2_t\) norm at most
\(C|k|^{1/2}\|f\|_{L^2}\). For the second, combine unitarity and
\eqref{app:Euler1} with \(|k|\,\|\psi^E\|_{L^2}\le\|(\partial_y,k)\psi^E\|_{L^2}\).
Since \(\|f\|_{H^j}\le C|k|^{j-2}M_k\) for \(j=0,1,2\),
\begin{equation}\label{app:psi-min}
 \|\psi^E(t)\|_{L^2}\le CM_k\min\{k^{-4},\,
 |k|^{-5/2}\langle t\rangle^{-1},\,
 |k|^{-1/2}\langle t\rangle^{-2}\}.
\end{equation}
The last two bounds are comparable at \(t=k^2\). Splitting there gives
the power of \(|k|\) needed to estimate \(J^E\), since
\[
 \int_0^\infty t^2\|\psi^E(t)\|_{L^2}^2\dd t
 \le CM_k^2\left(|k|^{-5}\int_0^{k^2}\dd t+
 |k|^{-1}\int_{k^2}^\infty t^{-2}\dd t\right)
 \le C|k|^{-3}M_k^2 .
\]
Applying \eqref{app:forced} to \(Z=e^{-iktb}\widetilde w'\) gives
\(\|\widetilde w'\|_{L^2}\le\|f'\|_{L^2}
+C(|k|^{1/2}\|f\|_{L^2}+M_k)\le CM_k\).
Averaging \(|\widetilde w|^2\) over \(I\) and using unitarity gives
\(\|\widetilde w\|_{L^\infty}^2\le\tfrac12\|f\|_{L^2}^2+
2\|f\|_{L^2}\|\widetilde w'\|_{L^2}\le C k^{-2}M_k^2\).
For \(\partial_t\widetilde w=-2ik e^{iktb}\psi^E\), \eqref{app:psi-min} gives
the \(L^2\) bound. The zero trace of \(\psi^E\) and \eqref{app:Euler1} yield
\(\|\partial_t\widetilde w\|_{L^\infty}^2
\le8 k^2\|\psi^E\|_{L^2}\|(\psi^E)'\|_{L^2}
\le C\langle t\rangle^{-3}M_k^2\).
For \(f\in H^4(I)\), \eqref{app:Euler2} gives \(\widetilde w(t,0)\to0\)
as \(t\to\infty\). The uniform \(L^\infty\) bound extends this limit
to \(f\in H^2(I)\) by density. Thus
\[
 |\widetilde w(t,y)|\le |y|^{1/2}\|\widetilde w'(t)\|_{L^2}+\int_t^\infty\|\partial_s\widetilde w(s)\|_{L^\infty}\,\dd s
 \le CM_k(|y|^{1/2}+\langle t\rangle^{-1/2}).\qedhere
\]
\end{proof}

\begin{lemma}[Vorticity depletion for \(H^3\) data]\label{app:h3-depletion}
Let \(f\in H^3(I)\) and put \(d=|y|+\langle t\rangle^{-1/2}\). Then
\begin{equation}\label{app:h3-point}
 |\widetilde w(t,y)|\le C\|(\partial_y,k)^3 f\|_{L^2}d^{7/6}
          \le C'\|(\partial_y,k)^3 f\|_{L^2}d^{9/8}.
\end{equation}
\end{lemma}
\begin{proof}
Write \(\widetilde w_g\) for the profile with datum \(g\).
Choose a single extension \(E\colon H^i(I)\to H^i(\R)\) bounded for
\(0\le i\le3\). At \(a=\pm1\), for \(s>0\), multiply
\(6f(a-as)-8f(a-2as)+3f(a-3as)\) by a smooth cutoff equal to one near
\(s=0\) and supported in \(s<1/2\) to define \(Ef(a+as)\).
The traces agree through order two. Since \(|k|\ge1\),
\[
 \|(\partial_y,k)^3 Ef\|_{L^2(\R)}^2
 \le C\sum_{i=0}^3|k|^{6-2i}\|f\|_{H^i(I)}^2
 \le C\|(\partial_y,k)^3 f\|_{L^2}^2 .
\]
For \(R>0\) let
\(f_R=(\mathcal F^{-1}[\mathbf{1}_{\{k^2+\xi^2\le R^2\}}\widehat{Ef}])|_I\)
and \(h=f-f_R\). The squared Fourier weight of \((\partial_y,k)^j\) is
comparable to \((k^2+\xi^2)^j\), uniformly in \(k\) for \(0\le j\le4\).
Plancherel's theorem on the two frequency ranges and restriction to \(I\) give
\[
 R^{-1}\|(\partial_y,k)^4 f_R\|_{L^2}
 +R^3\|h\|_{L^2}+R\|(\partial_y,k)^2 h\|_{L^2}
 \le C\|(\partial_y,k)^3 f\|_{L^2}.
\]
This includes \(R\le|k|\), when \(f_R=0\). Lemma~\ref{app:profile-lemma}
applies to \(h\) regardless of its boundary traces. Its derivative bound,
unitarity and one-dimensional interpolation give
\[
 \|\widetilde w_h(t)\|_{L^\infty}^2
 \le C\|h\|_{L^2}\|(\partial_y,k)^2 h\|_{L^2}\le CR^{-4}\|(\partial_y,k)^3 f\|_{L^2}^2 .
\]
By linearity and \eqref{app:Euler2},
\[
 |\widetilde w(t,y)|\le |\widetilde w_{f_R}(t,y)|+|\widetilde w_h(t,y)|
 \le C(Rd^{7/4}+R^{-2})\|(\partial_y,k)^3 f\|_{L^2}.
\]
Taking \(R=d^{-7/12}\) balances the terms at \(d^{7/6}\).
Since \(0<d\le2\), the last inequality in \eqref{app:h3-point} follows.
\end{proof}

\subsection{The damped Euler approximation}
\label{app:h3-precision}

Henceforth assume compatible data with \(\omega_{\ne}^{(0)}\in H^3(\Omega)\)
and \(\|\omega_0^{(0)}\|_{H^2}\le\nu^{1/3}\). Recall that
\begin{equation}\label{app:two-pairs}
 S=\nu^{-1/3},\qquad T=\nu^{-11/25},\qquad N=\lceil\nu^{-1/9}\rceil .
\end{equation}
Compatibility gives \(\omega_k^{(0)}\in H^3(I)\cap H_0^1(I)\) for \(k\ne0\).
The cutoff gives \(N^{-3}\le\nu^{1/3}\) and \(\nu^{1/6}N=o(1)\) as
\(\nu\downarrow0\). To balance the decay in \eqref{app:h3-terminal-bound}
against the commutator in \eqref{app:h3-commutator-bound}, we require
\[
 (\nu T^3)^{-5/6}\le\nu^{4/15},\qquad
 \sqrt N\,\nu T^{3/2}\lesssim\sqrt{\nu T}.
\]
For \(T=\nu^{-p}\) this amounts to \(11/25\le p\le4/9\). The choice
\(p=11/25\) gives \(\nu^{4/15}\) at \(T\). Together with \eqref{main:data}
and the factor \(\nu^{-7/12}\) in \eqref{quad:mix}, this leaves a gain
of \(\nu^{1/60}\) at the second restart. Moreover,
\(\sqrt N\,\nu T^{3/2}\lesssim\nu^{1/225}\sqrt{\nu T}\).

As in \cite[(3.1)]{WZ2026}, set \(E_k^L=\|(\partial_y,k)^3\omega_k^{(0)}\|_{L^2}\)
for every \(k\ne0\). We use \(M_k=\|(\partial_y,k)^2\omega_k^{(0)}\|_{L^2}\)
for \(1\le|k|\le N\) and \(M_k=0\) otherwise.
Since \(|k|M_k\le E_k^L\) for \(k\ne0\), Parseval and Cauchy--Schwarz give
\begin{align}
 \sum_{k\ne0} (E_k^L)^2&\le C\|\omega_{\ne}^{(0)}\|_{H^3}^2,\qquad
 \|\omega_k^{(0)}\|_{L^2}\le k^{-2}M_k\quad (1\le|k|\le N),\label{app:smooth}\\
 \sum_{k\ne0}|k|^qM_k&\le C\|\omega_{\ne}^{(0)}\|_{H^3}\Big(\sum_{j=1}^N j^{2q-2}\Big)^{1/2},
 \qquad q\in\R,\label{phase:mode-sum}\\
 \sum_{k\ne0}\left(1+\frac{|k|^{1/2}}{\sqrt{\log(2+N)}}
       +\frac{|k|}{\sqrt N}\right) M_k&\le C\|\omega_{\ne}^{(0)}\|_{H^3}.
 \label{app:sum}
\end{align}
For \(1\le |k|\le N\), denote by \(w_k^E,\psi_k^E,\widetilde w_k\) the Euler
vorticity, stream function and profile for \(f=\omega_k^{(0)}\), and
set all three to zero otherwise. We modify the Gaussian multiplier of
Chen, Ding, Lin and Zhang \cite{CDLLZ2026} by omitting \(e^{-\sqrt{\nu|k|}\,t}\)
and including the displacement due to \(A\) in the phase. Write
\begin{align*}
 U_1(t,y)&=\int_0^t U(s,y)\,\dd s,\qquad H=U_1-tb,\\
 Q_k(t)&=\tfrac43\nu k^2t^3,\qquad g_k=e^{-\nu k^2t-Q_k y^2},\\
 \widetilde g_k&=e^{-ikH}g_k,\qquad w_k^L=\widetilde g_k w_k^E=e^{-ikU_1}g_k \widetilde w_k.
\end{align*}
In particular \(w_0^L=0\). The quantities \(\eta_k,J_k,\widetilde g_k'\psi_k^E\)
defined below are understood to vanish outside \(1\le|k|\le N\).
For a fixed retained mode we suppress \(k\) in \(Q_k,g_k,\widetilde g_k,\widetilde w_k\).
Write \(\phi_L=\Delta^{-1}\omega_L\) and
\(\phi_k^L=(\phi_L)_k=\Delta_k^{-1}w_k^L\) for \(k\ne0\).
We have \(\omega_L(0)=P_{\le N}\omega_{\ne}^{(0)}\) and
\(w_{-k}^L=\overline{w_k^L}\), so \(u_L\) is real.
The phase satisfies \(\partial_tU_1=U\), whereas the damping involves
only \(b\), through \(\partial_t g_k=-\nu k^2(1+t^2(b')^2)g_k\).
By \eqref{lin:reference-bound},
\begin{equation}\label{phase:mean}
 \|H(t)\|_{W^{2,\infty}}\le Ct \|\omega_0^{(0)}\|_{H^2}\le C\nu^{1/3}t .
\end{equation}
The sums below omit \(k=0\). We differentiate both \(e^{ikU_1}w_k^L\)
and \(e^{iktb}w_k^L\). In the second representation \(e^{-ikH}\) belongs
to the amplitude, so the only stationary point of \(ktb(y)\) for \(t>0\)
is \(y=0\), even when \(U_1'(t,0)\ne0\).

\begin{lemma}[Bounds for the approximation]\label{app:bounds}
On \([0,T]\), \(\omega_L\) has zero boundary trace and
\begin{align}
 \|\omega_L\|_{\ell^1 L^\infty_t L^2}
 +\|u_L\|_{\ell^1 L^2_t L^\infty}
 +\sqrt\nu\|\partial_y \omega_L\|_{\ell^1 L^2_t L^2}
 &\le C\|\omega_{\ne}^{(0)}\|_{H^3},\label{app:b1}\\
 \langle t\rangle^{-1}\sum_k\|(w_k^L)'(t)\|_{L^2}
 +T^{-1/2}\|\partial_x \omega_L\|_{\ell^1 L^2_t L^2}
 +\nu^{1/3}\|\partial_x \omega_L\|_{\ell^1 L^1_t L^2}
 &\le C\|\omega_{\ne}^{(0)}\|_{H^3}.\label{app:b2}
\end{align}
For \(1\le |k|\le N\) and \(0\le t\le T\),
\begin{align}
 (w_k^L)'&=\eta_k-ikU_1' w_k^L,\qquad
 \eta_k=e^{-ikU_1}(g \widetilde w)', \label{phase:good-derivative}\\
 \|e^{Qy^2/2}\eta_k(t)\|_{L^2}&\le CM_k,\label{phase:profile-derivative}\\
 |k|t\|\omega_0^{(0)}\|_{H^2}\|e^{Qy^2/2}w_k^L\|_{L^2}
 +\|e^{Qy^2/2}(\widetilde g\widetilde w)'\|_{L^2}&\le CM_k.\label{phase:full-derivative}
\end{align}
\end{lemma}
\begin{proof}
\emph{Step 1. Vorticity.}
The Euler evolution preserves the zero trace of \(\omega_k^{(0)}\).
Differentiating \(w_k^L=e^{-ikU_1}g\widetilde w\) gives \eqref{phase:good-derivative}.
We retain half the Gaussian when estimating the profile and its first
moment. With \(Q=Q_k(t)\), we claim that
\begin{equation}\label{app:pdec}
 \|e^{Qy^2/2}w_k^L\|_{L^2}
 +(1+Q)^{1/2}\|y e^{Qy^2/2}w_k^L\|_{L^2}
 \le CM_k\min\{k^{-2},(1+Q)^{-1/2}\}.
\end{equation}
Since \((1+\sqrt{1+Q}\,|y|)e^{Qy^2/2}g\le Ce^{-Qy^2/4}\) on \(I\),
it suffices to bound \(\|e^{-Qy^2/4}\widetilde w\|_{L^2}\).
Unitarity and \eqref{app:smooth} give the bound \(k^{-2}M_k\).
Alternatively, \eqref{app:phase-profile} yields
\begin{align*}
 \|e^{-Qy^2/4}\widetilde w\|_{L^2}^2
 &\le CM_k^2\int_I e^{-Qy^2/2}\big(|y|+\langle t\rangle^{-1}\big)\,\dd y\\
 &\le \frac{CM_k^2}{1+Q}
     \left(1+\frac{(1+Q)^{1/2}}{\langle t\rangle}\right).
\end{align*}
Here \((1+Q)/(1+t^2)\le1+\tfrac43\nu N^2T\le1+C\nu^{76/225}\).

In \eqref{phase:profile-derivative}--\eqref{phase:full-derivative}
the weight is applied after differentiation. Since \(g'=-2Qyg\), the first
moment in \eqref{app:pdec} and the derivative bound in \eqref{app:phase-profile} give
\[
 \|e^{Qy^2/2}\eta_k\|_{L^2}
 \le \|\widetilde w'\|_{L^2}+2Q\|y e^{Qy^2/2}w_k^L\|_{L^2}
 \le CM_k\left(1+\frac{Q}{1+Q}\right).
\]
To estimate the derivative of the mean phase, use \(|k|t\|\omega_0^{(0)}\|_{H^2}
\le |k|^{1/3}(3Q/4)^{1/3}\). Interpolating the two bounds in \eqref{app:pdec}
with exponents \(1/3\) and \(2/3\) gives
\[
 |k|t\|\omega_0^{(0)}\|_{H^2}\|e^{Qy^2/2}w_k^L\|_{L^2}
 \le CM_k |k|^{1/3}Q^{1/3}|k|^{-2/3}(1+Q)^{-1/3}
 \le CM_k |k|^{-1/3}.
\]
Since \((\widetilde g\widetilde w)'=e^{iktb}(\eta_k-ikH'w_k^L)\)
and \(\|H'\|_{L^\infty}\le Ct\|\omega_0^{(0)}\|_{H^2}\)
by \eqref{phase:mean}, \eqref{phase:full-derivative} follows with the same weight.

By \(\|U_1'\|_{L^\infty}\le Ct\) and \eqref{phase:good-derivative},
\(\|(w_k^L)'(t)\|_{L^2}\le CM_k(1+t/|k|)\), which gives the pointwise
bound in \eqref{app:b2}. For the dissipation, write
\((w_k^L)'=e^{-iktb}(\widetilde g\widetilde w)'-iktb'w_k^L\).
The first term contributes at most \(CM_k\sqrt{\nu T}\) by
\eqref{phase:full-derivative}. For the second, use
\(-\partial_t(g^2)=2\nu k^2(1+t^2(b')^2)g^2\) to obtain
\[
 \nu k^2\int_0^T t^2\|b' w_k^L\|_{L^2}^2\dd t
 \le -\tfrac12\sup_t\|\widetilde w(t)\|_{L^\infty}^2\int_I\int_0^T\partial_t(g^2)\dd t\dd y
 \le CM_k^2 .
\]
Unitarity gives \(|k|\,\|w_k^L\|_{L^2_t L^2}\le\sqrt T\,|k|^{-1}M_k\).
Integrating \eqref{app:pdec} with \(\tau=(\nu k^2)^{1/3}t\) gives
\(|k|\|w_k^L\|_{L^1_tL^2}\le C\nu^{-1/3}|k|^{1/3}M_k\).
Summing with \eqref{phase:mode-sum} gives \eqref{app:b2}.

\emph{Step 2. Cross-stream velocity.}
Set \(J_k=\phi_k^L-\widetilde g\psi_k^E\). The product rule and a test
against \(-J_k\) give
\begin{align}
 \Delta_kJ_k&=-2\partial_y(\widetilde g'\psi_k^E)+\widetilde g''\psi_k^E,\qquad J_k(\pm1)=0,
 \label{phase:commutator}\\
 \|(\partial_y,k)J_k\|_{L^2}&\le (2\|\widetilde g'\|_{L^\infty}+|k|^{-1}\|\widetilde g''\|_{L^\infty})\|\psi_k^E\|_{L^2} .
 \label{phase:commutator-energy}
\end{align}
Differentiating \(\widetilde g=e^{-ikH}g\) and using \eqref{phase:mean},
\(\|g'\|_{L^\infty}\le C\sqrt Q\) and \(\|g''\|_{L^\infty}\le CQ\), we find
\[
 2\|\widetilde g'\|_{L^\infty}+|k|^{-1}\|\widetilde g''\|_{L^\infty}
 \le C\big[\sqrt Q+Q/|k|+t \|\omega_0^{(0)}\|_{H^2}\big(|k|+\sqrt Q+|k|t \|\omega_0^{(0)}\|_{H^2}\big)\big].
\]
Since \(J_k\) has zero trace, \(k^2\|J_k\|_{L^\infty}^2
\le2 k^2\|J_k\|_{L^2}\|J_k'\|_{L^2}\le|k|\,\|(\partial_y,k)J_k\|_{L^2}^2\).
Since \(u_{L,k}^2=-ik(\widetilde g\psi_k^E+J_k)\) and
\(|k|\,|\widetilde g\psi_k^E|\le|\partial_t\widetilde w_k|/2\),
\eqref{app:sharp-W} and the bound \(|k|^{1/2}\|\psi_k^E\|_{L^2}
\le CM_k\langle t\rangle^{-2}\) in \eqref{app:Euler1} yield
\begin{equation}\label{phase:normal-velocity}
 \begin{aligned}
 \|u_{L,k}^2(t)\|_{L^\infty}
 &\le CM_k\langle t\rangle^{-3/2}
 +C|k| M_k\langle t\rangle^{-2}\Big[\sqrt\nu\,t^{3/2}+\nu t^3\\
 &\hspace{30mm}{}+t \|\omega_0^{(0)}\|_{H^2}\big(1+\sqrt\nu\,t^{3/2}+t \|\omega_0^{(0)}\|_{H^2}\big)\Big].
 \end{aligned}
\end{equation}
With \(z=\nu^{1/3}t\), the bracket is bounded by
\(z^{3/2}+z^3+z(1+z^{3/2}+z)\le C(z+z^3)\). After multiplication by
\(\langle t\rangle^{-2}\) this is at most \(C(\nu^{1/3}\langle t\rangle^{-1}+\nu t)\).
Taking \(L^2(0,T)\) norms and summing with \eqref{app:sum} gives
\(\|u_L^2\|_{\ell^1 L^2_t L^\infty}\le
C[1+\sqrt N(\nu^{1/3}+\nu T^{3/2})]\|\omega_{\ne}^{(0)}\|_{H^3}\),
where \(\sqrt N(\nu^{1/3}+\nu T^{3/2})\lesssim\nu^{5/18}+\nu^{64/225}\).

\hypertarget{green-kernel}{\emph{Step 3. Streamwise velocity.}}
Let \(G_k\) be the Dirichlet Green function of \(\Delta_k\) as in
\cite[(4.4)]{WZ2026}. For \(y<z\),
\begin{align*}
 G_k(y,z)&=-\frac{\sinh(|k|(1+y))\sinh(|k|(1-z))}
 {|k|\sinh(2|k|)},\\
 |k|\,|G_k|+|\partial_yG_k|
 &=e^{-|k|(z-y)}\frac{1-e^{-2|k|(1-z)}}{1-e^{-4|k|}}
 \le e^{-|k|(z-y)} .
\end{align*}
Reflection gives the same estimate for \(y>z\) with \(|y-z|\) in
the exponent. For fixed \(y\in I\), \(\partial_yG_k(y,\cdot)\) vanishes
at \(\pm1\), increases on either side of \(y\) and jumps by \(-1\) at \(y\).
Its total variation is two. For fixed \(z\), the jump in
\(\partial_yG_k(\cdot,z)\) at \(z\) is \(+1\), so in distributions
\(\partial_y^2G_k(\cdot,z)=k^2G_k(\cdot,z)+\delta_z\).
For \(t\le1\), \(\|u_{L,k}^1\|_{L^\infty}\le C\|w_k^L\|_{L^2}\le CM_k\).
For \(t>1\) localize near the stationary point \(z=0\) of \(ktb(z)\).
Set \(r=t^{-1/2}/4\) and choose a smooth cutoff \(\chi\) equal to one
on \(|z|\le r\) and zero on \(|z|\ge2r\), with \(|\chi'|\le C/r\).
In the representation \(u_{L,k}^1=\int_I\partial_yG_k(y,z)w_k^L(t,z)\,\dd z\),
\eqref{app:phase-profile} bounds the part with \(\chi\) by
\(CM_k(r^{3/2}+rt^{-1/2})\). On the support of \(1-\chi\), integrate by parts
using \(\partial_z e^{-iktb}=-iktb'e^{-iktb}\). The boundary terms vanish
since \(w_k^L(\pm1)=0\). Differentiation of the amplitude contributes at most
\[
 \frac{C}{|k| t}
 \left\|\frac{\mathbf{1}_{\{|z|\ge r\}}}{z}\right\|_{L^2}
 \big\|(\widetilde g\widetilde w)'\big\|_{L^2}
 \le \frac{CM_k}{|k| t\sqrt r}
\]
by \eqref{phase:full-derivative}.
The derivatives of the cutoff and of \(1/b'\) contribute at most
\[
 \frac{CM_k}{|k| t}\int_r^1\frac{z^{1/2}+t^{-1/2}}{z^2}\dd z
 \le\frac{CM_k}{|k| t}(r^{-1/2}+t^{-1/2}r^{-1}).
\]
The term with \(\partial_z\partial_yG_k\), including the atom at \(z=y\),
obeys the same bound by total variation and the supremum of
\(|\widetilde g\widetilde w/b'|/(|k|t)\) on \(|z|\ge r\). Since \(r=t^{-1/2}/4\),
\begin{equation}\label{phase:tangential-velocity}
 \|u_{L,k}^1(t)\|_{L^\infty}\le CM_k\langle t\rangle^{-3/4}.
\end{equation}
Taking the \(L^2_t\) norm and summing over modes proves \eqref{app:b1}.
\end{proof}

\begin{corollary}[Decay of the approximation]\label{app:h3-terminal}
For \(1\le |k|\le N\), \(0\le t\le T\) and \(Q=Q_k(t)\),
\[
 \|e^{Qy^2/2}w_k^L(t)\|_{L^2}
 +\sqrt{1+Q}\,\|y e^{Qy^2/2}w_k^L(t)\|_{L^2}
 \le \frac{CE_k^L}{(1+\nu t^3)^{5/6}}
 \left(|k|^{-5/3}+(\nu t^2)^{7/12}|k|^{-1/2}\right).
\]
Consequently, for \(0\le t\le T\),
\begin{equation}\label{app:h3-terminal-bound}
 \sum_{k\ne0}\|w_k^L(t)\|_{L^2}\le C\|\omega_{\ne}^{(0)}\|_{H^3}(1+\nu t^3)^{-5/6}.
\end{equation}
The same bound holds for the sum of the two Gaussian-weighted norms
above. At \(t=T\) the decay factor is at most \(\nu^{4/15}\).
\end{corollary}
\begin{proof}
For \(t\le S\), \eqref{app:smooth} and \eqref{app:pdec} bound the left side
by \(C|k|^{-3}E_k^L\), and \(\nu t^3\le1\). For \(S\le t\le T\), combine
the Gaussian bound from the proof of \eqref{app:pdec} with \eqref{app:h3-point}
to obtain
\begin{align*}
 &\|e^{Qy^2/2}w_k^L\|_{L^2}
   +\sqrt{1+Q}\,\|y e^{Qy^2/2}w_k^L\|_{L^2}\\
 &\quad\le CE_k^L\left(\int_I e^{-Qy^2/2}(|y|^{7/3}+t^{-7/6})\,\dd y\right)^{1/2}\\
 &\quad\le CE_k^L\big(Q^{-5/6}+t^{-7/12}Q^{-1/4}\big)\\
 &\quad\le CE_k^L(\nu t^3)^{-5/6}
       \big(|k|^{-5/3}+(\nu t^2)^{7/12}|k|^{-1/2}\big).
\end{align*}
Since \(\nu t^3\ge1\), this proves the modal estimate.
The ratio \(t^{-7/12}Q^{-1/4}/Q^{-5/6}=(Q/t)^{7/12}\) can be large,
since \(Q_N(T)/T\ge\tfrac43\nu^{-23/225}\). To sum the second term
we use \(N\le2\nu^{-1/9}\) and \(T=\nu^{-11/25}\).
For \(1\le |k|\le N\) and \(t\le T\),
\[
 (\nu t^2)^{7/12}|k|^{-1/2}
 \le (\nu T^2)^{7/12}\sqrt N\,|k|^{-1}
 \le \sqrt2\,\nu^{7/100-1/18}|k|^{-1}
 =\sqrt2\,\nu^{13/900}|k|^{-1}.
\]
Both coefficients are therefore bounded by \(C|k|^{-1}\).
Since \((|k|^{-1})_{k\ne0}\in\ell^2\), Cauchy--Schwarz and \eqref{app:smooth}
give \eqref{app:h3-terminal-bound}, including the weighted first moment.
At \(t=T\), \((\nu T^3)^{-5/6}=\nu^{4/15}\).
\end{proof}

\subsection{The error in the linear equation}

The linear residual is supported on \(1\le|k|\le N\), whereas
\(u_L\cdot\nabla\omega_L\) may generate the mean and frequencies up
to \(2N\) (Lemma~\ref{prod:p-self-all}). We treat \(2ikJ_k\) as an
\(F_k^+\) source on \([0,T]\) and as an \(L^1_t L^2\) source on \([0,S]\).

\begin{lemma}[Residual of the approximation]\label{app:h3-commutator}
We have \(P_0(\partial_t+L_U)\omega_L=0\). For \(k\ne0\),
\[
 (\partial_t+L_{U,k})w_k^L=\partial_yF_k^2+F_k^0+F_k^+,
 \qquad F_k^2=-\nu\eta_k,\qquad F_k^+=2ikJ_k\in L^2(0,T;H_0^1),
\]
where all coefficients vanish outside \(1\le|k|\le N\).
As in \eqref{lin:space-time-bound}, denote the corresponding fields
by \(F^2,F^0,F^+\). On \([0,T]\),
\begin{equation}\label{app:residual}
 \sum_{k\ne0}\left(\nu^{-1/2}\|F_k^2\|_{L^2_t L^2}
 +\|F_k^0\|_{L^1_t L^2}+|k|^{-1/2}\|(\partial_y,k)F_k^+\|_{L^2_t L^2}\right)
 \le C\nu^{7/25}\|\omega_{\ne}^{(0)}\|_{H^3}.
\end{equation}
On the shorter interval \([0,S]\),
\begin{equation}\label{app:initial-residual}
 \sum_{k\ne0}\left(\nu^{-1/2}\|F_k^2\|_{L^2(0,S;L^2)}
       +\|F_k^0+F_k^+\|_{L^1(0,S;L^2)}\right)\le C\nu^{1/3}\|\omega_{\ne}^{(0)}\|_{H^3}(1+|\log\nu|)^{3/2}.
\end{equation}
\end{lemma}
\begin{proof}
By Lemma~\ref{lin:reference}, \(H\in C^1([0,T];W^{2,\infty}(I))\).
The Euler group preserves \(D(B_k)\), so \(w_k^L\in L^\infty(0,T;D(B_k))\)
and \(\partial_t w_k^L\in L^2(0,T;L^2)\) for each retained mode.
Using \(\partial_t H=A\) and \eqref{phase:good-derivative}, we obtain
\begin{align*}
 (\partial_t+ikU)w_k^L&=-\nu k^2(1+t^2(b')^2)w_k^L-2ik\widetilde g\psi_k^E,\\
 (w_k^L)''&=\eta_k'-ikU_1'\eta_k-ikU_1''w_k^L- k^2(U_1')^2w_k^L .
\end{align*}
Streamwise diffusion cancels \(-\nu k^2w_k^L\). Substituting
\(ikb''B_k^{-1}w_k^L=2ik(\widetilde g\psi_k^E+J_k)\) yields
\begin{align}
 (\partial_t+L_{U,k})w_k^L
 ={}&-\nu\eta_k'+i\nu kU_1'\eta_k+i\nu kU_1''w_k^L
  +\nu k^2((U_1')^2-t^2(b')^2)w_k^L\notag\\
 &+2ikJ_k+ikA'' B_k^{-1}w_k^L .
 \label{phase:residual-identity}
\end{align}
The last three terms in the first line, together with \(ikA''B_k^{-1}w_k^L\),
constitute \(F_k^0\). The mean vanishes since \(w_0^L=0\) and \(L_U\)
preserves each mode.

\emph{Step 1. The commutator.}
The zero trace of \(J_k\) makes \(2ikJ_k\) an admissible \(F^+\)
source in \eqref{lin:space-time-bound}. For \(1\le R\le T\) we claim
\begin{equation}\label{app:h3-commutator-bound}
 \begin{aligned}
 &\sum_{k\ne0}|k|^{1/2}\left(\|(\partial_y,k)J_k\|_{L^2(0,R;L^2)}
     +\|\widetilde g_k'\psi_k^E\|_{L^2(0,R;L^2)}\right)\\
 &\quad\le C\|\omega_{\ne}^{(0)}\|_{H^3}\Big[\big(1+\sqrt{\nu N}\,R\big)\|\omega_0^{(0)}\|_{H^2}+\sqrt{NR}\,\|\omega_0^{(0)}\|_{H^2}^2
            +\sqrt N\big(\sqrt{\nu\log(2+R)}+\nu R^{3/2}\big)\Big]\\
 &\quad\le C\nu^{64/225}\|\omega_{\ne}^{(0)}\|_{H^3} .
 \end{aligned}
\end{equation}
By \eqref{phase:commutator-energy}, the contribution of mode \(k\)
is bounded by the \(L^2(0,R)\) norm of
\[
 C|k|^{1/2}\,\|\psi_k^E\|_{L^2}
 \big[\sqrt Q+Q/|k|+t \|\omega_0^{(0)}\|_{H^2}\big(|k|+\sqrt Q+|k|t \|\omega_0^{(0)}\|_{H^2}\big)\big].
\]
For the term \(|k|t\|\omega_0^{(0)}\|_{H^2}\), split at \(t=k^2\) as in
Lemma~\ref{app:profile-lemma}. The bound
\(|k|^{3/2}\|t\psi_k^E\|_{L^2(0,R;L^2)}\le CM_k\)
and \eqref{app:sum} give a total contribution of at most
\(C\|\omega_{\ne}^{(0)}\|_{H^3}\|\omega_0^{(0)}\|_{H^2}\).
The last bound in \eqref{app:psi-min} alone would cost a factor
\(\sqrt N\), leaving only \(\nu^{5/18}\) at the threshold.
This would not suffice for \eqref{app:residual} since \(5/18<7/25\).
For the remaining terms, \(|k|^{1/2}\|\psi_k^E\|_{L^2}\le CM_k\langle t\rangle^{-2}\)
and \(Q=\tfrac43\nu k^2t^3\) give the pointwise bound
\[
 C|k| M_k\langle t\rangle^{-2}
 \big(\sqrt\nu\,t^{3/2}+\nu t^3+\sqrt\nu\,t^{5/2}\|\omega_0^{(0)}\|_{H^2}+t^2\|\omega_0^{(0)}\|_{H^2}^2\big).
\]
The squared \(L^2(0,R)\) norm is at most
\[
 C k^2 M_k^2
 \big(\nu\log(2+R)+\nu^2R^3+\nu R^2\|\omega_0^{(0)}\|_{H^2}^2+R \|\omega_0^{(0)}\|_{H^2}^4\big),
\]
where the logarithm comes from \(t^3\langle t\rangle^{-4}\).
Taking square roots and summing with \eqref{app:sum} proves the first
inequality in \eqref{app:h3-commutator-bound}. Since \(R\le T\),
\(\|\omega_0^{(0)}\|_{H^2}\le\nu^{1/3}\) and \(\sqrt N\lesssim\nu^{-1/18}\),
the four terms in the last display yield, in that order, the factors
\[
 \nu^{4/9}\sqrt{\log(2+T)},\qquad
 \nu^{64/225},\qquad \nu^{76/225},\qquad \nu^{88/225}.
\]
The smallest exponent is \(64/225=7/25+1/225\), and the logarithm is absorbed by the excess power \(4/9-64/225>0\).

\emph{Step 2. The term involving \(A''\).}
Splitting at \(t=|k|^{7/4}\) and using the first and last bounds in
\eqref{app:psi-min} gives \(|k|\int_0^T\|\widetilde g\psi_k^E\|_{L^2}\,\dd t
\le C|k|^{-5/4}M_k\). Since \(-B_k^{-1}w_k^L=\widetilde g\psi_k^E+J_k\),
Cauchy--Schwarz in time, \eqref{lin:reference-bound} and
\eqref{app:h3-commutator-bound} yield
\begin{align*}
 \sum_{k\ne0}|k|\,\|A''B_k^{-1}w_k^L\|_{L^1_t L^2}
 &\le C\|\omega_0^{(0)}\|_{H^2}\sum_{k\ne0}
 \big(|k|^{-5/4}M_k+\sqrt T\|(\partial_y,k)J_k\|_{L^2_t L^2}\big)\\
 &\le C(1+\nu^{64/225-11/50})\|\omega_{\ne}^{(0)}\|_{H^3}\|\omega_0^{(0)}\|_{H^2}.
\end{align*}

\emph{Step 3. Diffusion.}
By \eqref{phase:profile-derivative},
\[
 \nu^{-1/2}\sum_k\|F_k^2\|_{L^2_t L^2}
 =\sqrt\nu\sum_k\|\eta_k\|_{L^2_t L^2}\le C\sqrt{\nu T}\|\omega_{\ne}^{(0)}\|_{H^3}.
\]
In the terms linear in \(U_1'\) and \(U_1''\), write \(U_1=tb+H\).
By \eqref{phase:mean} and \eqref{phase:profile-derivative},
\begin{align*}
 \nu\sum_k|k|\int_0^T
       (\|H'\eta_k\|_{L^2}+\|H''w_k^L\|_{L^2})\,\dd t
 &\le C\nu \|\omega_0^{(0)}\|_{H^2}\,T^2\sum_k|k|M_k
 \\
 &\le C\nu T^2\sqrt N\,\|\omega_{\ne}^{(0)}\|_{H^3}\|\omega_0^{(0)}\|_{H^2}.
\end{align*}
For the terms with \(tb'\) and \(tb''\), use \(b'=-2y\), \(b''=-2\)
and \(\|y e^{-Qy^2/2}\|_{L^\infty(I)}\le C(1+Q)^{-1/2}\).
By \eqref{phase:profile-derivative} and \eqref{app:pdec},
\begin{align*}
 \nu |k|\int_0^T t\big(\|b'\eta_k\|_{L^2}+\|b''w_k^L\|_{L^2}\big)\,\dd t
 &\le C\nu |k|M_k\int_0^T\frac{t}{(1+Q)^{1/2}}\,\dd t\\
 &\le C\sqrt\nu\, M_k\int_0^T t^{-1/2}\,\dd t
 \le CM_k\sqrt{\nu T}.
\end{align*}

Write \((U_1')^2-t^2(b')^2=2tb'H'+(H')^2\).
Since \(|H'|\le Ct\|\omega_0^{(0)}\|_{H^2}\) and \(k^2\|w_k^L\|_{L^2}\le M_k\),
the term with \((H')^2\) contributes at most
\(C\nu T^3\|\omega_0^{(0)}\|_{H^2}^2\|\omega_{\ne}^{(0)}\|_{H^3}\).
For the cross term, \(b'=-2y\), \eqref{phase:mean} and
\(\partial_t Q_k=4\nu k^2t^2\) give
\[
 \nu k^2\|2tb'H' w_k^L\|_{L^2}
 \le C\|\omega_0^{(0)}\|_{H^2}\,\partial_t Q_k\,\|yw_k^L\|_{L^2}.
\]
Up to \(S\), use \((1+Q_k)\|yw_k^L\|_{L^2}\le CM_k\) from
\eqref{app:pdec}. Since \(Q_k(S)=4k^2/3\), \eqref{app:smooth} yields
\[
 \sum_k\int_0^S\partial_t Q_k\,\|yw_k^L\|_{L^2}\,\dd t
 \le C\sum_k M_k\log(1+4k^2/3)
 \le C\Big(\sum_{k\ne0}\frac{\log^2(1+4k^2/3)}{k^2}\Big)^{1/2}
         \|\omega_{\ne}^{(0)}\|_{H^3}.
\]
For \(S\le t\le T\) and \(1\le|k|\le N\), the sum of the two frequency
factors in Corollary~\ref{app:h3-terminal} is at most \(C|k|^{-1}\).
Multiplying the first moment bound by
\(\sqrt{1+Q_k}\le C|k|(1+\nu t^3)^{1/2}\) thus gives
\(CE_k^L(1+\nu t^3)^{-1/3}\le CE_k^L S/t\).
Together with \eqref{app:pdec} this yields
\[
 (1+Q_k)\|yw_k^L\|_{L^2}
 \le CE_k^L\min\{|k|^{-1},S/t\}.
\]
Splitting the sum at \(|k|=t/S\) gives
\(\sum_{k\ne0}\min\{k^{-2},(S/t)^2\}\le CS/t\).
By Cauchy--Schwarz and \(\partial_t Q_k/(1+Q_k)\le3/t\),
\[
 \sum_k\int_S^T\partial_t Q_k\,\|yw_k^L\|_{L^2}\,\dd t
 \le C\|\omega_{\ne}^{(0)}\|_{H^3}\int_S^T(S/t)^{1/2}\frac{\dd t}{t}
 \le C\|\omega_{\ne}^{(0)}\|_{H^3}.
\]
Combining these bounds with Step~2, we obtain
\begin{align*}
 \sum_{k\ne0}\|F_k^0\|_{L^1(0,T;L^2)}
 &\le C\|\omega_{\ne}^{(0)}\|_{H^3}
 \big(\sqrt{\nu T}+\nu^{1/3}+\nu^{4/3}T^2\sqrt N+\nu^{5/3}T^3\big)\\
 &\le C\|\omega_{\ne}^{(0)}\|_{H^3}
 \big(\nu^{7/25}+\nu^{1/3}+\nu^{179/450}+\nu^{26/75}\big)
 \le C\nu^{7/25}\|\omega_{\ne}^{(0)}\|_{H^3}.
\end{align*}
Since \(|k|^{-1/2}\|(\partial_y,k)F_k^+\|_{L^2}=2|k|^{1/2}\|(\partial_y,k)J_k\|_{L^2}\),
\eqref{app:h3-commutator-bound} completes the proof of \eqref{app:residual}.

\emph{Step 4. The estimate up to \(S\).}
Put \(L=1+|\log\nu|\). Restricting Steps~2 and~3 to \([0,S]\) gives
\[
 \sum_{k\ne0}\big(\nu^{-1/2}\|F_k^2\|_{L^2(0,S;L^2)}
              +\|F_k^0\|_{L^1(0,S;L^2)}\big)
 \le C\|\omega_{\ne}^{(0)}\|_{H^3}
       \big(\nu^{1/3}+\nu^{11/18}+\nu^{2/3}\big).
\]
For \(F_k^+\) use \(t\|\omega_0^{(0)}\|_{H^2}\le\nu^{1/3}t\le1\).
In the derivative bound after \eqref{phase:commutator-energy}, the mixed
term is then at most \(\sqrt Q\) and the quadratic term at most \(|k|\nu^{1/3}t\).
Combining \eqref{phase:commutator-energy} with \eqref{app:Euler1} yields
\[
 \|F_k^+\|_{L^2}\le2\|(\partial_y,k)J_k\|_{L^2}\le
 C|k|^{1/2}M_k(\sqrt\nu\,t^{3/2}+\nu t^3+\nu^{1/3}t)\langle t\rangle^{-2}.
\]
For \(t\ge1\) the time factor is bounded by
\(C(\sqrt\nu\,t^{-1/2}+\nu t+\nu^{1/3}t^{-1})\).
Integration and \eqref{app:sum} give
\[
 \sum_{k\ne0}\|F_k^+\|_{L^1(0,S;L^2)}
 \le C\|\omega_{\ne}^{(0)}\|_{H^3}\sqrt{\log(2+N)}
       \big(\sqrt{\nu S}+\nu S^2+\nu^{1/3}\log(2+S)\big).
\]
Since \(\sqrt{\nu S}=\nu S^2=\nu^{1/3}\) and
\(\log(2+N)+\log(2+S)\le CL\), this gives \eqref{app:initial-residual}.
\end{proof}

\begin{proof}[Proof of Proposition~\ref{prop:approximation}]
The vorticity estimate follows from \eqref{app:b1}.
For \(1\le|k|\le N\), differentiating \(\phi_k^L=\widetilde g_k\psi_k^E+J_k\) gives
\[
 \|u_{L,k}\|_{L^2}=\|(\partial_y,k)\phi_k^L\|_{L^2}
 \le \|(\partial_y,k)\psi_k^E\|_{L^2}+\|\widetilde g_k'\psi_k^E\|_{L^2}+\|(\partial_y,k)J_k\|_{L^2} .
\]
For \(1\le t\le T\), the derivative estimate after \eqref{phase:commutator-energy}
and the bound on the bracket in \eqref{phase:normal-velocity} give
\[
 2\|\widetilde g_k'\|_{L^\infty}+|k|^{-1}\|\widetilde g_k''\|_{L^\infty}
 \le C|k|t(\nu^{1/3}+\nu t^2).
\]
For \(1\le|k|\le N\) and \(i=1,2\), we have
\(\|\omega_k^{(0)}\|_{H^i}\le C|k|^{i-2}M_k\).
Thus \eqref{app:Euler1} and \eqref{phase:commutator-energy} give
\begin{align*}
 |k|^{1/2}\|u_{L,k}(t)\|_{L^2}
 &\le \frac{C}{t}\|\omega_k^{(0)}\|_{H^1}
 +C|k|t(\nu^{1/3}+\nu t^2)\frac{\|\omega_k^{(0)}\|_{H^2}}{t^2}\\
 &\le \frac{CM_k}{t}\big[|k|^{-1}+|k|(\nu^{1/3}+\nu t^2)\big]
 \le \frac{CM_k}{t},
\end{align*}
since \(N(\nu^{1/3}+\nu T^2)\le 2(\nu^{2/9}+\nu^{2/225})\).
For \(0\le t\le1\), elliptic inversion and unitarity give
\(|k|^{1/2}\|u_{L,k}\|_{L^2}\le |k|^{-1/2}\|w_k^L\|_{L^2}\le |k|^{-5/2}M_k\).
Thus \(|k|^{1/2}\|u_{L,k}(t)\|_{L^2}\le CM_k/(1+t)\) on \([0,T]\).
By Parseval's identity, \((1+t)\|u_L(t)\|_{L^2(\Omega)}\) is bounded by
\(C(\sum_{k\ne0}|k|^{-1}M_k^2)^{1/2}\).
Taking the \(L^2_t\) norm of each mode and summing with \eqref{app:sum}
gives the last estimate.
\end{proof}

\section{Nonlinear estimates}\label{sec:products}

In the \(L^2\) energy identity for \(\omega_e\), transport by \(u_L\)
cancels. The weighted identity leaves a commutator, which we control by
\eqref{tail:dx}. In the reverse interaction, \(u_e\cdot\nabla\omega_L\),
differentiation of the Euler phase leads to the oscillatory integral
estimated in \eqref{mix:reaction-result}.

\subsection{The quadratic term in a moving frame}

Throughout this section the data are compatible, \(\omega_{\ne}^{(0)}\in H^3(\Omega)\)
and \(\|\omega_0^{(0)}\|_{H^2}\le c_0\nu^{1/3}\), with \(0<c_0\le1\)
as in Corollary~\ref{loc:evolving}. We use \(A\) and \(\omega_L\) from
Lemma~\ref{lin:reference} and Section~\ref{app:h3-precision}, respectively.
Assume \(0<\nu\le\nu_0\), with \(\nu_0\) small enough that \(N\le\nu^{-1/6}\).
The \emph{response} to \(F\) on \(J=[s,s']\) is the Dirichlet solution
of \((\partial_t+L_U)w=F\) with \(w(s)=0\).
Up to time \(S\) we control one weighted streamwise derivative of the error. Set
\[
 \delta=\nu^{1/6},\qquad
 \|q\|_*^2=\|q\|_{L^2}^2+\|\delta\partial_xq\|_{L^2}^2
       =2\pi\sum_k\langle\delta k\rangle^2\|q_k\|_{L^2}^2 .
\]
After \(S\) we retain half a derivative and sum in \(\ell^{6/5}\).
The corresponding norms are
\begin{equation}\label{norm:two}
 \|q\|_{X_2(J)}=\sqrt{2\pi}\,\big\|\big(\langle\delta k\rangle\,E_k(q_k;J)\big)_k\big\|_{\ell^2},
 \qquad
 \|q\|_{X_{6/5}(J)}=\big\|\big(\langle\delta k\rangle^{1/2}E_k(q_k;J)\big)_k\big\|_{\ell^{6/5}} .
\end{equation}
Replacing \(E_k\) by \(E_k^\sigma\), \(0\le\sigma\le c\sqrt\nu\), defines
\(X_2^\sigma\) and \(X_{6/5}^\sigma\). The exponential weight affects only nonzero modes.
In each space we require finite norm and \(q_k\in C(J;L^2(I))\cap L^2(J;H_0^1(I))\) for all \(k\).
We suppress \(J\) when clear and write \(\|h\|_{L^p(J;*)}=\|\,\|h(t)\|_*\,\|_{L^p(J)}\).
Since \(\delta N\le1\), \(\langle\delta(\ell+j)\rangle\le\langle\delta\ell\rangle+\delta|j|
\le3\langle\delta\ell\rangle\) for \(|j|\le2N\).

For real \(q\), the translation \(x\mapsto x+\Theta(t)\) with
\(\dot\Theta(t)=u_{q,0}^1(t,0)\) preserves \eqref{norm:two}.
In the translated variables the additional term \(\dot\Theta\partial_x q\)
combines with \(-\nabla\cdot(u_q q)\) to give \(\mathcal B(q,q)\), where
\[
 \mathcal B(q,h)=-\nabla\cdot\big((u_q-(u_{q,0}^1(t,0),0))h\big).
\]
The streamwise mean of the advecting velocity vanishes at the centreline.
Its contribution to mode \(k\ne0\) satisfies
\begin{equation}\label{prod:center}
 |k|\,\big\|\mathcal W_k^{-1}(u_{q,0}^1(t,y)-u_{q,0}^1(t,0))h_k\big\|_{L^2_t L^2_y}
 \le \nu^{-1/2}\|q_0\|_{L^\infty_t L^2}\|\mathcal W_k h_k\|_{L^2_t L^2_y} .
\end{equation}
Indeed, the difference \(\int_0^y q_0(t,z)\,\dd z=u_{q,0}^1(t,y)-u_{q,0}^1(t,0)\)
has modulus at most \(|y|^{1/2}\|q_0(t)\|_{L^2}\), and \eqref{loc:weight-mean} gives
\(|k|\,|y|^{1/2}\mathcal W_k^{-1}\le \nu^{-1/2}\mathcal W_k\).
Thus the mean advection has the form \(\mathcal W_k\zeta\) in
\eqref{lin:space-time-bound}, with
\(\|\mathcal W_k h_k\|_{L^2_t L^2_y}\le E_k(h_k;J)\). Its zero mode vanishes.

\begin{lemma}[Quadratic estimates]\label{quad:quadratic}
Let \(w\) be the response to \(\mathcal B(q,h)\) on \(J\).
For \(0\le\sigma\le c\sqrt{\nu}\), each estimate below holds when the corresponding input norms are finite.
\begin{align}
 \|w\|_{X_{6/5}^\sigma}&\le C\nu^{-7/12}\|q\|_{X_{6/5}^\sigma}\|h\|_{X_{6/5}^\sigma},
       \label{quad:mix}\\
 \|w\|_{X_2^\sigma}&\le C\nu^{-31/48}\|q\|_{X_2^\sigma}\|h\|_{X_2^\sigma}.
       \label{quad:square}
\end{align}
The nonzero velocity modes also satisfy the flux estimate
\begin{equation}\label{quad:flux}
 \nu^{-1/2}\|(P_{\ne}u_q)h\|_{L^2(J;*)}
 \le C\nu^{-31/48}\|q\|_{X_2(J)}\|h\|_{L^\infty(J;*)} .
\end{equation}
\end{lemma}
\begin{proof}
\emph{Step 1. Velocity estimates.}
We first take \(\sigma=0\) and finite Fourier sums. For \(\ell\ne0\)
write \(E_\ell=E_\ell(q_\ell;J)\). Integration by parts gives
\(\|u_{q,\ell}'\|_{L^2}^2+\ell^2\|u_{q,\ell}\|_{L^2}^2=\|q_\ell\|_{L^2}^2\).
The first component has zero mean in \(y\), and the second vanishes at the endpoints.
Hence either component satisfies \(\|u\|_{L^\infty}^2\le C\|u\|_{L^2}\|u'\|_{L^2}\).
H\"older's inequality in time and \((u_{q,\ell}^2)'=-i\ell u_{q,\ell}^1\) give
\begin{equation}\label{eq:velocity-products}
 \|u_{q,\ell}^1\|_{L^4_t L^\infty_y}\le C|\ell|^{-1/4}E_\ell,\quad
 \|u_{q,\ell}^1\|_{L^2_t L^\infty_y}\le C|\ell|^{-1/4}d_\ell^{-1/2}E_\ell,\quad
 \|u_{q,\ell}^2\|_{L^2_t L^\infty_y}\le CE_\ell .
\end{equation}

\emph{Step 2. Proof of \eqref{quad:mix} for \(\sigma=0\).}
Let \(k=\ell+j\), \(\ell\ne0\). By \eqref{eq:velocity-products},
\(\nu^{-1/2}\|u_{q,\ell}^2h_j\|_{L^2_tL^2}\le C\nu^{-1/2}E_\ell E_j(h_j;J)\).
This suffices at \(k=0\) by \eqref{lin:heat0}. For \(k\ne0\) we
use the dissipation of the input whose frequency has modulus at least \(|k|/2\).
The bound for \((|k|/d_k)\|u_{q,\ell}^1h_j\|_{L^2_tL^2}\)
is \(CE_\ell E_j(h_j;J)\) times
\[
 \begin{cases}
 \frac{|k|}{d_k}|\ell|^{-1/4}d_j^{-1/2}\le C|\ell|^{-1/4}|k| d_k^{-3/2},& |j|\ge|k|/2,\\
 \frac{|k|}{d_k}|\ell|^{-1/4}d_\ell^{-1/2}\le C|k|^{3/4}d_k^{-3/2},& |j|<|k|/2 .
 \end{cases}
\]
In the first case take both factors in \(L^4_t\), using
\(\|h_j\|_{L^4_t L^2}^2\le\|h_j\|_{L^\infty_t L^2}\|h_j\|_{L^2_t L^2}
\le d_j^{-1}E_j(h_j;J)^2\) and \(d_j\ge d_k/2\).
In the second case, which includes \(j=0\), use \(h_j\in L^\infty_t L^2\)
and \(|k|/2<|\ell|<3|k|/2\). For \(\alpha=1,3/4\), splitting at \(|k|=\nu^{-1/3}\) gives
\[
 |k|^\alpha d_k^{-3/2}
 \le\min\{\nu^{-3/8}|k|^{\alpha-3/8},\nu^{-3/4}|k|^{\alpha-3/2}\}
 \le\nu^{-1/4-\alpha/3}.
\]

For \(|j|\ge|k|/2\) we have \(\langle\delta k\rangle\le2\langle\delta j\rangle\).
Young's convolution inequality bounds the corresponding weighted \(\ell^{6/5}\) norm by
\(C\nu^{-7/12}\|h\|_{X_{6/5}}\sum_{\ell\ne0}|\ell|^{-1/4}E_\ell\).
H\"older's inequality bounds the sum by \(C\|q\|_{X_{6/5}}\),
since \((|\ell|^{-1/4})_{\ell\ne0}\in\ell^6\).
For \(|j|<|k|/2\) the coefficient is \(O(\nu^{-1/2})\) and
\(\langle\delta k\rangle\le2\langle\delta\ell\rangle\). Since
\(\sum_j\langle\delta j\rangle^{-r}\le C_r\delta^{-1}\) for \(r>1\),
\[
 \sum_jE_j(h_j;J)
 \le\left(\sum_j\langle\delta j\rangle^{-3}\right)^{1/6}\|h\|_{X_{6/5}}
 \le C\nu^{-1/36}\|h\|_{X_{6/5}}.
\]
For the cross-stream flux we use
\(\langle\delta k\rangle^{1/2}\le\langle\delta\ell\rangle^{1/2}+\langle\delta j\rangle^{1/2}\)
and sum the unweighted factor in \(\ell^1\). This gives the same bound
\(C\nu^{-1/2-1/36}\|q\|_{X_{6/5}}\|h\|_{X_{6/5}}\).
For the mean velocity \eqref{prod:center} gives the factor \(\nu^{-1/2}\).
Since \(1/2+1/36<7/12\), this proves \eqref{quad:mix}.

\emph{Step 3. The weighted \(\ell^2\) estimates.}
At each time, Young's convolution inequality and
\(\langle\delta(\ell+j)\rangle\le\langle\delta j\rangle+\delta|\ell|\) give
\begin{align*}
 \|(P_{\ne}u_q)h\|_*
 &\le C\|h\|_*\sum_{\ell\ne0}\|u_{q,\ell}\|_{L^\infty}
 +C\delta\Big(\sum_{\ell\ne0}|\ell|^2\|u_{q,\ell}\|_{L^\infty}^2\Big)^{1/2}
             \sum_j\|h_j\|_{L^2}.
\end{align*}
By Cauchy--Schwarz, \(\sum_j\|h_j\|_{L^2}\le C\delta^{-1/2}\|h\|_*\).
For \(\beta=1/4,3/8\), splitting at \(|\ell|=\delta^{-1}\) gives
\[
 \sum_{\ell\ne0}\frac{|\ell|^{-2\beta}}{\langle\delta\ell\rangle^2}
 \le C\delta^{2\beta-1},\qquad
 \sup_{\ell\ne0}\frac{\delta|\ell|^{1-\beta}}{\langle\delta\ell\rangle}
 \le\delta^\beta .
\]
Applying Cauchy--Schwarz to the first velocity sum and the supremum
estimate to the second gives
\[
 \|(P_{\ne}u_q)h\|_*
 \le C\delta^{\beta-1/2}\|h\|_*
 \left(\sum_{\ell\ne0}\langle\delta\ell\rangle^2
                   |\ell|^{2\beta}\|u_{q,\ell}\|_{L^\infty}^2\right)^{1/2}.
\]
We use \(\beta=1/4\) in Section~\ref{sec:early}. For \(\beta=3/8\)
the interpolation inequality in Step~1 gives
\[
 \|u_{q,\ell}\|_{L^2_t L^\infty_y}^2
 \le C|\ell|^{-1/2}d_\ell^{-1} E_\ell^2
 \le C\nu^{-1/4}|\ell|^{-3/4}E_\ell^2 .
\]
Squaring and integrating the product estimate with \(\beta=3/8\) gives
\eqref{quad:flux}, since \(\nu^{-1/2}\delta^{-1/8}\nu^{-1/8}=\nu^{-31/48}\).
For \eqref{quad:square}, apply \eqref{lin:space-time-bound}--\eqref{lin:heat0}
in weighted \(\ell^2\), using \(|k|/d_k\le\nu^{-1/2}\) and \eqref{quad:flux}
for the nonzero velocity modes, \eqref{prod:center} for the mean and
\(\|h\|_{L^\infty(J;*)}\le\|h\|_{X_2}\).

\emph{Step 4. Exponential weights and passage to the limit.}
For \(\sigma>0\) and \(k=\ell+j\),
\[
 e^{\sigma(t-s)\mathbf{1}_{\{k\ne0\}}}\le
 e^{\sigma(t-s)\mathbf{1}_{\{\ell\ne0\}}}e^{\sigma(t-s)\mathbf{1}_{\{j\ne0\}}} .
\]
Since the convolution estimates use only absolute values, the weights on
the inputs control the output, including the contribution from \(\ell=0\).
Thus \eqref{lin:space-time-bound} gives \eqref{quad:mix} and
\eqref{quad:square} for \(\sigma\le c\sqrt\nu\le cd_k^2\) on nonzero modes.

By bilinearity the same bounds on the Fourier tails of each input make
the responses Cauchy. At fixed \(\nu>0\), Parseval and \(\ell^{6/5}\subset\ell^2\)
give continuous embeddings of both spaces in \eqref{norm:two} into
\(C(J;L^2)\cap L^2(J;H_0^1)\). The truncated velocities therefore converge
in \(L^\infty(J;H^1)\) and the vorticities in \(L^2(J;L^4)\).
Since truncation preserves the mean and \(H^1\hookrightarrow L^4\),
the fluxes converge in \(L^2(J\times\Omega)\), identifying the limiting equation.
For \eqref{quad:flux}, the projections of \(h\in L^\infty(J;*)\) converge
in \(\|\cdot\|_*\) for a.e.\ \(t\). The pointwise estimate with
\(\beta=3/8\) gives convergence of both flux tails in \(L^2(J;*)\)
by dominated convergence, since Step~3 gives
\(\sum_{\ell\ne0}\langle\delta\ell\rangle^2|\ell|^{3/4}\|u_{q,\ell}\|_{L^\infty}^2\in L^1(J)\).
\end{proof}

\subsection{Transport by the approximate velocity}

To bound \(u_L\omega_e\) after time \(S\), we need
\(\|u_L\|_{\ell^1 L^2(S,T;L^\infty)}\le CS^{-1/2}\|\omega_{\ne}^{(0)}\|_{H^3}\),
since \(\nu^{-1/2}S^{-1/2}=\nu^{-1/3}\).
Direct integration of \eqref{phase:tangential-velocity} gives only
\(CS^{-1/4}\|\omega_{\ne}^{(0)}\|_{H^3}\).
We recover the missing decay by exploiting oscillation on each side of the centreline.

\begin{lemma}[Streamwise and cross-stream velocity components]\label{mix:tail}
The velocity of the approximation in Section~\ref{app:h3-precision} satisfies
\begin{align}
 \sum_{k\ne0}\|u_{L,k}^1\|_{L^2(s,T;L^\infty)}
 &\le Cs^{-1/2}\|\omega_{\ne}^{(0)}\|_{H^3}\qquad(1\le s\le T),\label{eq:tangential-tail}\\
 \sum_{k\ne0}\|u_{L,k}^2\|_{L^2(s,S;L^\infty)}
 &\le Cs^{-1}\|\omega_{\ne}^{(0)}\|_{H^3}\qquad(1\le s\le S).
 \label{eq:normal-tail}
\end{align}
Moreover, \(\|u_L^2\|_{\ell^1 L^2(S,T;L^\infty)}\le C\|\omega_{\ne}^{(0)}\|_{H^3} S^{-1/2}\) and
\(\|\partial_x u_L\|_{\ell^1 L^2(0,S;L^\infty)}\le C\|\omega_{\ne}^{(0)}\|_{H^3}\).
\end{lemma}
\begin{proof}
\emph{Step 1. Cross-stream velocity and streamwise derivatives.}
For \(1\le t\le T\) and \(1\le|k|\le N\), \eqref{phase:normal-velocity}
and the subsequent estimate give
\[
 \|u_{L,k}^2(t)\|_{L^\infty}
 \le CM_k\big[t^{-3/2}+|k|(\nu^{1/3}t^{-1}+\nu t)\big].
\]
Summing by \eqref{phase:mode-sum} gives
\begin{equation}\label{eq:normal-simple}
 \sum_k\|u_{L,k}^2(t)\|_{L^\infty}\le C\|\omega_{\ne}^{(0)}\|_{H^3}\big(t^{-3/2}+N^{1/2}(\nu^{1/3}t^{-1}+\nu t)\big).
\end{equation}
We take time norms before summing in \(k\).
By \eqref{app:two-pairs} the correction to \(t^{-3/2}\) satisfies
\begin{align*}
 \sup_{1\le t\le S}|k|t^{3/2}(\nu^{1/3}t^{-1}+\nu t)
 &\le N(\nu^{1/3}S^{1/2}+\nu S^{5/2})\le C\nu^{1/18},\\
 \sup_{S\le t\le T}|k|t(\nu^{1/3}t^{-1}+\nu t)
 &\le N(\nu^{1/3}+\nu T^2)\le C(\nu^{2/9}+\nu^{2/225}).
\end{align*}
Thus \(\|u_{L,k}^2(t)\|_{L^\infty}\) is bounded by \(CM_kt^{-3/2}\) on \([1,S]\)
and by \(CM_kt^{-1}\) on \([S,T]\). Integration and \eqref{app:sum}
give \eqref{eq:normal-tail} and the bound on \([S,T]\).

We next prove
\begin{equation}\label{tail:dx}
 \|\partial_x u_L\|_{\ell^1 L^2(0,S;L^\infty)}\le C\|\omega_{\ne}^{(0)}\|_{H^3}.
\end{equation}
The \hyperlink{green-kernel}{Green function bound} and Cauchy--Schwarz give
\(\|u_{L,k}\|_{L^\infty}\le C|k|^{-1/2}\|w_k^L\|_{L^2}\le C|k|^{-5/2}M_k\).
Combining this with the cross-stream bound and
\eqref{phase:tangential-velocity} on \([1,S]\), we obtain for \(0\le t\le S\)
\[
 |k|\,\|u_{L,k}\|_{L^\infty}
 \le C|k| M_k\min\{|k|^{-5/2},\langle t\rangle^{-3/4}\}
 \le C|k|^{3/8}M_k\langle t\rangle^{-9/16}.
\]
Now \(\langle t\rangle^{-9/16}\in L^2(\R_+)\), and
\eqref{phase:mode-sum} with \(q=3/8\) gives \eqref{tail:dx}.

\emph{Step 2. A local derivative estimate for the Euler profile.}
Near the centreline, pointwise depletion suffices for \eqref{eq:tangential-tail}.
Away from it, integration by parts in the phase requires a bound on
the profile derivative. Fix \(1\le |k|\le N\) and write \(\psi=\psi_k^E\)
and \(\widetilde w=\widetilde w_k=e^{iktb}w_k^E\).
By \eqref{app:h3-point}, \eqref{app:sharp-W} and \(|k| M_k\le E_k^L\),
\begin{equation}\label{tail:Wtime}
 |\widetilde w(t,y)|\le CE_k^L\min\{k^{-2},\,|y|^{9/8}+\langle t\rangle^{-9/16}\},
 \qquad \|\partial_t\widetilde w(t)\|_{L^2}\le C|k|^{-1/2}E_k^L\langle t\rangle^{-2}.
\end{equation}
Let \(I_r\) denote either interval
\(I_r^\pm=\{y\in I:r/2\le\pm y\le2r\}\), \(r=2^{-q}\), \(q=0,1,\ldots\).
For \(F\in H^2(I_r)\), rescaling gives
\begin{equation}\label{tail:interpolation}
 \|F'\|_{L^2(I_r)}\le C\big(\|F\|_{L^2(I_r)}^{1/2}\|F''\|_{L^2(I_r)}^{1/2}
                          +r^{-1}\|F\|_{L^2(I_r)}\big)
\end{equation}
uniformly in \(r\), without boundary conditions.
Differentiating \(\partial_t\widetilde w=-2ik e^{iktb}\psi\) twice in \(y\)
gives a term involving \(ktb'\psi'\). Since \(|b'|\le4r\) on \(I_r\),
\eqref{tail:interpolation} and Young's inequality give
\[
 |k|tr\|\psi'\|_{L^2(I_r)}
 \le C\|\psi''\|_{L^2(I_r)}+C(k^2t^2r^2+|k|t)\|\psi\|_{L^2(I_r)}.
\]
With \(\psi''=w_k^E+k^2\psi\) and \(|w_k^E|=|\widetilde w|\) this yields
\[
 \|\widetilde w''(\tau)\|_{L^2(I_r)}\le \|\partial_y^2 \omega_k^{(0)}\|_{L^2}
 +C|k|\int_0^\tau\big[\|\widetilde w(t)\|_{L^2(I_r)}
 +(k^2+|k| t+ k^2t^2r^2)\|\psi(t)\|_{L^2}\big]\,\dd t .
\]
By \eqref{tail:Wtime},
\(\int_0^\tau\|\widetilde w(t)\|_{L^2(I_r)}\,\dd t
\le CE_k^L(\tau r^{13/8}+r^{1/2}\tau^{7/16})\).
For the other terms use \(\|\psi(t)\|_{L^2}\le C|k|^{-3/2}E_k^L\langle t\rangle^{-2}\)
from \eqref{app:Euler1}. Integrating gives, for \(\tau\ge r^{-2}\),
\begin{align}
 \|\widetilde w''(\tau)\|_{L^2(I_r)}
 &\le C E_k^L|k|^{3/2}\big(1+\tau r^{13/8}+r^{1/2}\tau^{7/16}
                    +\log(2+\tau)+r^2\tau\big)\notag\\
 &\le C E_k^L|k|^{3/2}\tau r^{13/8},\label{tail:Wyy}
\end{align}
since \(r^{1/2}\tau^{7/16}/(\tau r^{13/8})=(\tau r^2)^{-9/16}\le1\)
and \(\log(2+\tau)\lesssim \tau^{3/16}\le \tau r^{13/8}\).
We offset the growth in \eqref{tail:Wyy} by interpolating time increments.
At \(t=r^{-2}\) we have \(\|\widetilde w(r^{-2})\|_{L^2(I_r)}\le CE_k^Lr^{13/8}\)
and \(\|\widetilde w''(r^{-2})\|_{L^2(I_r)}\le CE_k^L|k|^{3/2}r^{-3/8}\).
Thus \eqref{tail:interpolation} gives
\(\|\widetilde w'(r^{-2})\|_{L^2(I_r)}\le CE_k^L|k|^{3/4}r^{5/8}\).
For \(r^{-2}\le \tau\le \tau'\le2\tau\), \eqref{tail:Wtime} gives
\(\|\widetilde w(\tau')-\widetilde w(\tau)\|_{L^2}\le C|k|^{-1/2}E_k^L\tau^{-1}\).
Applying \eqref{tail:interpolation} to the increment and using
\eqref{tail:Wyy} at both times yields
\begin{align*}
 \|\widetilde w'(\tau')-\widetilde w'(\tau)\|_{L^2(I_r)}
 &\le CE_k^L\big[(|k|^{-1/2}\tau^{-1})^{1/2}
        (|k|^{3/2}\tau r^{13/8})^{1/2}+|k|^{-1/2}r^{-1}\tau^{-1}\big]\\
 &\le CE_k^L(|k|^{1/2}r^{13/16}+|k|^{-1/2}r).
\end{align*}
The last expression is at most \(CE_k^L|k|^{3/4}r^{5/8}\).
For \(r\ge R^{-1/2}\), summing these increments from \(r^{-2}\) to \(R\)
over at most \(1+\log_2(Rr^2)\) successive dyadic intervals yields
\begin{equation}\label{tail:Wy}
 \|\widetilde w'(R)\|_{L^2(I_r)}\le CE_k^L|k|^{3/4}r^{5/8}\log(2+R)
 \qquad(r\ge R^{-1/2}).
\end{equation}

\emph{Step 3. Partial Fourier integrals.}
Because the derivative of the Green function has a jump, we need a bound
uniform in the upper limit of integration. For \(F\in L^2(\R)\) supported
on an interval of length at most \(C_0\), set
\(\mathcal C_F(\xi)=\sup_{v\in\R}|\int_{-\infty}^v e^{-i\xi\lambda}F(\lambda)\,\dd\lambda|\).
For \(\Lambda\ge1\), with \(C\) depending only on \(C_0\),
\begin{equation}\label{tail:fourier}
 \|\mathcal C_F\|_{L^2(\Lambda\le|\xi|\le 2\Lambda)}\le C\log(2+\Lambda)\|F\|_{L^2}.
\end{equation}
Bisect the interval until each piece has length at most \(\Lambda^{-1}\).
Any initial segment is a disjoint union of at most one dyadic piece
per generation and a remainder of length at most \(\Lambda^{-1}\).
At each generation, bound the maximum over the pieces by the
\(\ell^2\) norm. Plancherel bounds the resulting \(L^2_\xi\) norm by
\((2\pi\sum_{I'}\|F\mathbf{1}_{I'}\|_{L^2}^2)^{1/2}=\sqrt{2\pi}\|F\|_{L^2}\).
The remainder contributes at most \(\Lambda^{-1/2}\|F\|_{L^2}\) pointwise.
On the indicated band, summing over the \(O_{C_0}(\log(2+\Lambda))\)
generations proves \eqref{tail:fourier}. For \(F\in H^1(\R)\) with the same
support, integration by parts at the variable endpoint gives
\(\mathcal C_F(\xi)\le|\xi|^{-1}(\|F\|_{L^\infty}+\mathcal C_{\partial_\lambda F}(\xi))\).
It follows that
\begin{equation}\label{tail:fourier-high}
 \|\mathcal C_F\|_{L^2(\Lambda\le|\xi|\le 2\Lambda)}
 \le C \Lambda^{-1/2}\|F\|_{L^\infty}+C \Lambda^{-1}\log(2+\Lambda)\|\partial_\lambda F\|_{L^2} .
\end{equation}

\emph{Step 4. A change of variables on each side of the centreline.}
Fix \(1\le s\le R\le T\), put \(\Lambda=|k|R\) and restrict \(t\) to
\(R\le t\le\min\{2R,T\}\).
Choose a nonincreasing \(\chi\in C^\infty([0,\infty))\) equal to one on
\([0,1]\) and zero on \([2,\infty)\). For \(r=2^{-q}\), \(q=0,1,\ldots\), put
\[
 \chi_r^\pm(y)=\mathbf{1}_{\{\pm y>0\}}
       \big[\chi(|y|/r)-\chi(2|y|/r)\big].
\]
These cutoffs form a partition of unity on \(0<|y|<1\), with support in
\(I_r^\pm\) and \(|(\chi_r^\pm)'|\le C/r\). At most three supports meet
since \(|y|/2\le r\le2|y|\). We suppress the sign on each branch.
The sum over \(r<\Lambda^{-1/2}\) is bounded by one and supported on
\(|y|\le2\Lambda^{-1/2}\). For \(r\ge \Lambda^{-1/2}\), write \(w_k^L=e^{-ikt\lambda}\widetilde G \widetilde w\), where
\[
 \lambda=U(0,y),\qquad
 \widetilde G(t,y)=g_k(t,y)e^{-ik(H(t,y)-tA(0,y))}.
\]
Since \(\nu^{1/3}/r\le\nu^{1/3}\sqrt{NT}\lesssim\nu^{13/225}\), we can
choose \(\nu_0\) so that \(\|\omega_0^{(0)}\|_{L^\infty}\le C\nu^{1/3}\le r/2\)
on every such scale. Thus \(\lambda\) is strictly monotone on \(I_r\), with
\[
 r/2\le|\lambda'(y)|=|-2y+W(0,y)|\le 9r/2,\qquad
 |\lambda''(y)|\le C\quad(y\in I_r).
\]
Since \(\omega_0^{(0)}\in H^2\cap H_0^1\), contractivity of the heat semigroup gives
\(\|\partial_t W(t)\|_{L^2}
=\nu\|e^{\nu t\partial_{yy,\mathrm{D}}}\partial_y^2 \omega_0^{(0)}\|_{L^2}\le C\nu^{4/3}\).
Two integrations in time yield
\(\|\partial_y(H-tA(0,\cdot))\|_{L^2}\le C\nu^{4/3}t^2\). Monotonicity of \(g_k\) on \(I_r\) gives
\[
 \int_{I_r}|\partial_y\widetilde G|\,\dd y
 \le \int_{I_r}|g_k'|\,\dd y+
       |k|\,|I_r|^{1/2}\|\partial_y(H-tA(0,\cdot))\|_{L^2}
 \le 1+C N\nu^{4/3}T^2\le 1+C\nu^{77/225} .
\]

For a fixed profile \(F_0(y)\), define
\(F_r(\lambda(y))=\chi_r(y)F_0(y)/|\lambda'(y)|\) on this branch and extend by zero.
At \(y_0\in I\) the contribution to the streamwise velocity is
\[
 \int_{I_r}\partial_{y_0}G_k(y_0,y)
       e^{-ikt\lambda(y)}\widetilde G(t,y)\chi_r(y)F_0(y)\,\dd y
 =\int_\alpha^\beta e^{-ikt\lambda}M(\lambda)F_r(\lambda)\,\dd\lambda ,
\]
where \([\alpha,\beta]=\overline{\lambda(I_r)}\) and
\(M(\lambda(y))=\partial_{y_0}G_k(y_0,y)\widetilde G(t,y)\).
The bound \(\beta-\alpha\le Cr^2\) makes the constant in \eqref{tail:fourier}
uniform in \(r\). As a function of \(y\), \(\partial_{y_0}G_k(y_0,y)\)
has modulus at most one and variation at most two. Monotonicity of
\(\lambda\) and the variation bound on \(\widetilde G\) thus imply
\(\|M\|_{L^\infty}+\operatorname{Var}M\le C\).
Integrating by parts against the primitive of \(e^{-ikt\lambda}F_r\)
vanishing at \(\alpha\) gives, uniformly in \(y_0,t\),
\[
 \left|\int_\alpha^\beta e^{-ikt\lambda}M(\lambda)F_r(\lambda)\,\dd\lambda\right|
 \le \big(|M(\beta^-)|+\operatorname{Var}M\big)\mathcal C_{F_r}(kt)
 \le C\mathcal C_{F_r}(kt).
\]

\emph{Step 5. Proof of \eqref{eq:tangential-tail}.}
Write \(\widetilde w(t)=\widetilde w(R)+\int_R^t\partial_\tau\widetilde w(\tau)\,\dd\tau\).
The bound by \(\mathcal C_{F_r}(kt)\) is uniform in \(y_0\), so we can
take the supremum in \(y_0\) before applying Minkowski's inequality
in \(\tau\). On either branch,
\[
 \|F_r\|_{L^2}^2=\int_{I_r}\frac{|\chi_r F_0|^2}{|\lambda'|}\,\dd y
       \le Cr^{-1}\|F_0\|_{L^2(I_r)}^2 .
\]
For \(F_0\in H^1(I_r)\), differentiation in the interior gives
\[
 \partial_\lambda F_r
 =\frac{(\chi_r F_0)'}{\lambda'|\lambda'|}
     -\frac{\lambda''\chi_r F_0}{|\lambda'|^3}.
\]
For \(F_0=\widetilde w(R)\) and \(r\ge R^{-1/2}\), use the derivative
bounds on \(\lambda,\chi_r\) together with \eqref{tail:Wtime} and \eqref{tail:Wy} to obtain
\[
 \|F_r\|_{L^\infty}\le CE_k^Lr^{1/8},\qquad
 \|\partial_\lambda F_r\|_{L^2}\le C\big(r^{-3/2}\|\widetilde w'(R)\|_{L^2(I_r)}+r^{-5/2}\|\widetilde w(R)\|_{L^2(I_r)}\big)
 \le CE_k^L|k|^{3/4}r^{-7/8}\log(2+R).
\]
Here \(\|\widetilde w(R)\|_{L^2(I_r)}\le CE_k^Lr^{13/8}\).
At interior endpoints of \(I_r\) the cutoff vanishes. At \(y=\pm1\),
compatibility gives \(\widetilde w(R,\pm1)=\omega_k^{(0)}(\pm1)=0\).
This uses the trace of the full profile only, without imposing trace
conditions on the two parts in Lemma~\ref{app:h3-depletion}.
Thus \(F_r\in H_0^1(\alpha,\beta)\), and differentiation commutes with
extension by zero. For either sign of \(k\),
\[
 \|\mathcal C_{F_r}(kt)\|_{L^2(R,\min\{2R,T\})}
 \le |k|^{-1/2}\|\mathcal C_{F_r}\|_{L^2(\Lambda\le|\xi|\le2\Lambda)} .
\]
Summing \eqref{tail:fourier-high} over \(r\ge R^{-1/2}\) gives the bound
\[
 CE_k^L|k|^{-1/2}\big(\Lambda^{-1/2}
      + \Lambda^{-1}|k|^{3/4}R^{7/16}\log^2(2+\Lambda)\big)
 =CE_k^L\big(|k|^{-1}R^{-1/2}
    +|k|^{-3/4}R^{-9/16}\log^2(2+\Lambda)\big).
\]
We used \(\sum_r r^{1/8}\lesssim1\) and
\(\sum_{r\ge R^{-1/2}}r^{-7/8}\lesssim R^{7/16}\).
For \(\Lambda^{-1/2}\le r<R^{-1/2}\),
\[
 \|F_r\|_{L^2}\le C\|\widetilde w(R)\|_{L^\infty(I_r)}
 \le CE_k^L\min\{k^{-2},R^{-9/16}\}
 \le CE_k^L|k|^{-1/5}R^{-81/160},
\]
by interpolation with weights \(1/10\) and \(9/10\).
Apply \eqref{tail:fourier} on these \(O(\log(2+|k|))\) intervals.
On \(|y|\le2\Lambda^{-1/2}\) we use the same pointwise bound for \(\widetilde w(R)\)
and integrate the kernel directly. This contributes a factor
\(CR^{1/2}\Lambda^{-1/2}=C|k|^{-1/2}\) in \(L^2_tL^\infty_y\).
The two regions together contribute at most
\(CE_k^L|k|^{-7/10}R^{-81/160}\log^2(2+\Lambda)\).

For \(F_0=\partial_\tau\widetilde w(\tau)\) at fixed \(\tau\), the factor
\(\mathbf{1}_{\{\tau\le t\}}\) only restricts the time integral.
Cauchy--Schwarz and bounded overlap give
\[
 \sum_{r\ge \Lambda^{-1/2}}\|F_r\|_{L^2}
 \le C\Big(\sum_{r\ge \Lambda^{-1/2}}r^{-1}\Big)^{1/2}
       \Big(\sum_{r\ge \Lambda^{-1/2}}\|\partial_\tau\widetilde w(\tau)\|_{L^2(I_r)}^2\Big)^{1/2}
 \le C\Lambda^{1/4}\|\partial_\tau\widetilde w(\tau)\|_{L^2} .
\]
On the central interval the \(L^1_y\) norm is at most
\(C\Lambda^{-1/4}\|\partial_\tau\widetilde w(\tau)\|_{L^2}\), with \(R^{1/2}\Lambda^{-1/4}=|k|^{-1/2}\Lambda^{1/4}\).
By \eqref{tail:fourier}, Minkowski's inequality and \eqref{tail:Wtime},
the increment contributes at most
\[
 C|k|^{-1/2}\Lambda^{1/4}\log(2+\Lambda)\int_R^{\min\{2R,T\}}\|\partial_\tau\widetilde w(\tau)\|_{L^2}\,\dd\tau
 \le CE_k^L|k|^{-3/4}R^{-3/4}\log(2+\Lambda).
\]
The leading term \(|k|^{-1}R^{-1/2}\) has no logarithmic loss.
Using \(\log^2(2+|k|R)\le C|k|^{1/10}R^{1/160}\) in the other terms
bounds the total by \(CE_k^L|k|^{-3/5}R^{-1/2}\).
Summing over \(R=2^p s<T\), \(p\ge0\), gives
\(CE_k^L|k|^{-3/5}s^{-1/2}\). Since \(\sum_{k\ne0}|k|^{-6/5}<\infty\),
Cauchy--Schwarz and \eqref{app:smooth} give \eqref{eq:tangential-tail}.
\end{proof}

\begin{lemma}[Self-interaction of the approximation]\label{prod:p-self-all}
The approximation \(\omega_L\) satisfies
\[
 \|u_L\cdot\nabla \omega_L\|_{\ell^1 L^1(0,T;L^2)}
 \le C\|\omega_{\ne}^{(0)}\|_{H^3}^2(1+|\log\nu|)^{3/2}.
\]
\end{lemma}
\begin{proof}
The sum includes the mean generated by opposite frequencies.
Unitarity, \(|\widetilde g_k|\le1\) and \eqref{phase:mode-sum} give
\(\sum_{k\ne0}|k|\,\|w_k^L\|_{L^\infty_t L^2}\le\sum_{k\ne0}|k|^{-1}M_k\le C\|\omega_{\ne}^{(0)}\|_{H^3}\).
On \([0,1]\), summing before integrating and using
\eqref{app:b1}--\eqref{app:b2} gives the bound
\(\|u_L\|_{\ell^1 L^1(0,1;L^\infty)}\sup_{t\le1}\sum_j
(|j|\|w_j^L(t)\|_{L^2}+\|(w_j^L)'(t)\|_{L^2})\le C\|\omega_{\ne}^{(0)}\|_{H^3}^2\).
On \(J=[R,2R]\cap[1,T]\), \(R=2^p<T\), \(p=0,1,\ldots\), \eqref{eq:tangential-tail} gives
\[
 \|u_L^1\partial_x\omega_L\|_{\ell^1 L^1_J L^2}
 \le \sqrt R\,\|u_L^1\|_{\ell^1 L^2_J L^\infty}
          \sum_k|k|\,\|w_k^L\|_{L^\infty_J L^2}
 \le C\|\omega_{\ne}^{(0)}\|_{H^3}^2 .
\]
The sum over \(R\) is \(O(\|\omega_{\ne}^{(0)}\|_{H^3}^2\log(2+T))\).
For \(u_L^2\partial_y\omega_L\) we write, for \(1\le|k|\le N\),
\[
 (w_k^L)'=e^{-iktb}(\widetilde g_k\widetilde w_k)'-iktb'w_k^L .
\]
By \eqref{phase:full-derivative} and \eqref{phase:mode-sum}, the
sum of the \(L^2_y\) norms of the first term is at most \(C\|\omega_{\ne}^{(0)}\|_{H^3}\).
Integrating \eqref{eq:normal-simple} on \([1,T]\) and using \eqref{app:b1} on \([0,1]\), we obtain
\[
 \sum_k\|u_{L,k}^2\|_{L^1_t L^\infty_y}
 \le C\|\omega_{\ne}^{(0)}\|_{H^3}[1+\sqrt N(\nu^{1/3}\log(2+T)+\nu T^2)]\le C\|\omega_{\ne}^{(0)}\|_{H^3} ,
\]
since \(\sqrt N\,\nu^{1/3}\lesssim\nu^{5/18}\) and
\(\sqrt N\,\nu T^2\lesssim\nu^{29/450}\). Thus the first term contributes \(O(\|\omega_{\ne}^{(0)}\|_{H^3}^2)\).

For the phase term we bound \(b'w_k^L=-2yw_k^L\) in \(L^\infty_y\)
to use the faster \(L^2_y\) decay of \(u_L^2\).
On \([1,T]\) the estimate following \eqref{phase:normal-velocity}
bounds the coefficient in \eqref{phase:commutator-energy} by
\(C|k|t(\nu^{1/3}+\nu t^2)\). Since
\(\|u_{L,k}^2\|_{L^2}\le |k|\|\psi_k^E\|_{L^2}+\|(\partial_y,k)J_k\|_{L^2}\),
we apply \eqref{app:Euler1} and \eqref{phase:commutator-energy}
and sum the resulting factors \(|k|^{1/2}M_k\) by \eqref{app:sum} to obtain
\[
 \sum_k\|u_{L,k}^2(t)\|_{L^2}
 \le C\|\omega_{\ne}^{(0)}\|_{H^3}\sqrt{\log(2+N)}\big(t^{-2}+\nu^{1/3}t^{-1}+\nu t\big).
\]
For the vorticity factor we claim
\begin{equation}\label{eq:weighted-sup}
 \sum_k|k|\,\|yw_k^L(t)\|_{L^\infty}\le C\|\omega_{\ne}^{(0)}\|_{H^3}\min\{1,(\nu t^3)^{-13/12}\}.
\end{equation}
For \(\nu t^3\le1\) use \(|k|\,\|w_k^L\|_{L^\infty}\le CM_k\) and \eqref{app:sum}.
For \(\nu t^3\ge1\) and \(1\le|k|\le N\), apply \eqref{app:h3-point} and
\(\sup_y |y|^\mu g_k\le C_\mu(\nu k^2t^3)^{-\mu/2}\)
with \(\mu=13/6,1\) to obtain
\[
 |k|\,\|yw_k^L(t)\|_{L^\infty}
 \le CE_k^L(\nu t^3)^{-13/12}
       \big(|k|^{-7/6}+(\nu t^2)^{7/12}\big).
\]
The second coefficient is independent of \(k\). On \(1\le|k|\le N\)
its \(\ell^2\) norm is \(\sqrt{2N}(\nu t^2)^{7/12}\le C\nu^{13/900}\)
by Corollary~\ref{app:h3-terminal} and its proof. Since
\(\sum_{k\ne0}|k|^{-7/3}<\infty\), Cauchy--Schwarz and
\eqref{app:smooth} give \eqref{eq:weighted-sup}.
After summation in the modes, the differentiated phase contributes at most
\[
 2\int_1^T t
 \Big(\sum_\ell\|u_{L,\ell}^2(t)\|_{L^2}\Big)
 \Big(\sum_j |j|\|y w_j^L(t)\|_{L^\infty}\Big)\,\dd t .
\]
With \(z=\nu^{1/3}t\),
\[
 \int_1^T t\min\{1,(\nu t^3)^{-13/12}\}\big(t^{-2}+\nu^{1/3}t^{-1}+\nu t\big)\,\dd t
 \le \log T+\int_0^\infty(1+z^2)\min\{1,z^{-13/4}\}\,\dd z
\]
and the last integrand is \(O(z^{-5/4})\) at infinity. The resulting
bound \(C\|\omega_{\ne}^{(0)}\|_{H^3}^2\sqrt{\log(2+N)}(1+\log T)\) proves the lemma.
\end{proof}

\subsection{Transport by the error velocity}\label{sec:reaction}

In \(u_{e,\ell}^2\partial_y w_j^L\), differentiation of the Euler phase
produces the factor \(-ijtb'\). For large \(|\ell|\) the spatial weight in
\eqref{lin:space-time-bound} suffices. For smaller \(|\ell|\) we adapt
the argument of \cite{WZ2026,CJWZ2025} to the two monotone branches of \(b\).
A common time partition allows square summation over spatial scales
before absolute summation of the left traces in time.
Homogeneous solutions cancel the interior jumps.

\begin{lemma}[Transport of the approximate vorticity]\label{mix:reaction}
Let \(J\subset[0,T]\) be a closed interval of positive length, with
\(A,\omega_L\) as at the start of Section~\ref{sec:products}.
For each \(\ell\ne0\), let \(u_{e,\ell}\in L^2(J\times I;\mathbb C^2)\)
be any velocity mode satisfying
\[
 \partial_y u_{e,\ell}^2=-i\ell u_{e,\ell}^1\quad\text{in distributions},\qquad
 u_{e,\ell}^2(t,\pm1)=0\quad\text{for a.e. }t\in J .
\]
The first condition implies \(u_{e,\ell}^2\in L^2(J;H^1(I))\), so the
boundary traces are well defined. Set
\[
 \mathcal V_\ell(t)=|\ell|^{1/2}\|u_{e,\ell}(t)\|_{L^2},\qquad
 Z_\ell(J)=\|\mathcal V_\ell\|_{L^2(J)},\qquad \ell\ne0.
\]
Set \(Z_0(J)=0\) and suppose at least one of the sequence norms below is finite.
For the response \(w\) to \((P_{\ne}u_e)\cdot\nabla\omega_L\) on \(J\),
governed by the heat equation at \(k=0\), each of the following estimates
holds whenever the corresponding sequence norm is finite.
\begin{equation}\label{mix:reaction-result}
 \begin{aligned}
 \|w\|_{X_2(J)}&\le C\nu^{-1/3}\rho^{1/16}\|\omega_{\ne}^{(0)}\|_{H^3}
                \|(\langle\delta\ell\rangle Z_\ell(J))_{\ell\ne0}\|_{\ell^2},\\
 \|w\|_{X_{6/5}(J)}&\le C\nu^{-1/3}\rho^{1/16}\|\omega_{\ne}^{(0)}\|_{H^3}
                \|(\langle\delta\ell\rangle^{1/2} Z_\ell(J))_{\ell\ne0}\|_{\ell^{6/5}} .
 \end{aligned}
\end{equation}
Both estimates hold with \(\rho=1\), and also with \(\rho=R/S\) if
\(J\subset[0,2R]\) for some \(1\le R\le S\). They extend to the forcing
\[
 \nabla\cdot\sum_{1\le|j|\le N}\sum_{\ell\ne0}
 e^{i(\ell+j)x}\theta_{\ell,j}(t)u_{e,\ell}(t,y)w_j^L(t,y),
\]
where \(\theta_{\ell,j}:J\to\mathbb C\) are measurable and \(|\theta_{\ell,j}|\le1\).
For fixed \(\nu>0\) the flux and its divergence converge
in \(L^2(J\times\Omega)\) under truncation in \(\ell\).
\end{lemma}

\begin{proof}
\emph{Step 1. Reduction to a pair of modes.}
Finiteness of either sequence norm in \eqref{mix:reaction-result} implies
\((Z_\ell(J))_{\ell\ne0}\in\ell^2\), hence \(P_{\ne}u_e\in L^2(J\times\Omega)\).
The multipliers \(\theta_{\ell,j}\) allow translations and projections.

Set \(k=\ell+j\), \(\lambda=|\ell|\ge1\), \(n=|j|\in[1,N]\),
\(\kappa=|k|\), \(v=u_{e,\ell}^2\) and \(C_j=\widetilde g_j\widetilde w_j\), so \(w_j^L=e^{-ijtb}C_j\).
By \eqref{app:phase-profile}--\eqref{app:sharp-W},
\eqref{phase:full-derivative} and \eqref{app:smooth},
\begin{equation}\label{mix:modal-profile}
 n\|\widetilde w_j\|_{L^\infty}+\|\widetilde w_j'\|_{L^2}+\|C_j'\|_{L^2}\le CM_j,\qquad
 M_j\le n^{-1}E_j^L,\qquad \sum_{j\ne0}(E_j^L)^2\le C\|\omega_{\ne}^{(0)}\|_{H^3}^2 .
\end{equation}
On every subinterval \(J'\subset J\),
\begin{equation}\label{mix:modal-velocity}
 \|v\|_{L^2_{J'} L^\infty}+\lambda^{-1/2}\|v'\|_{L^2_{J'} L^2}
      +\lambda^{1/2}\|u_{e,\ell}\|_{L^2_{J'} L^2}\le CZ_\ell(J'),
\end{equation}
since \(v'=-i\ell u_{e,\ell}^1\) and \(v(-1)=0\) give
\(\|v\|_{L^\infty}^2\le2\|v\|_{L^2}\|v'\|_{L^2}\le\lambda\|u_{e,\ell}\|_{L^2}^2\)
at almost every time.
Let \(w_{k,j}\) be the response at mode \(k\) to
\[
 \theta_{\ell,j}e^{-ijtb}
 \big[iju_{e,\ell}^1 C_j+v C_j'-ijt b'v C_j\big].
\]
Since \(n\|C_j\|_{L^\infty}\le CM_j\) and \(\|b'\|_{L^\infty}=2\),
\eqref{mix:modal-profile}--\eqref{mix:modal-velocity} give
\[
 \|ij u_{e,\ell}^1 w_j^L+v(w_j^L)'\|_{L^2_J L^2}
 \le CM_j\big((1+T)\|u_{e,\ell}\|_{L^2_J L^2}+\|v\|_{L^2_J L^\infty}\big)
 \le C(1+T)M_j Z_\ell(J).
\]
This suffices to identify the source at fixed \(\nu\). For the response we claim
\begin{equation}\label{mix:pair}
 E_k(w_{k,j};J)\le C\nu^{-1/3}\rho^{1/16}n^{-13/24}E_j^L Z_\ell(J).
\end{equation}

To deduce \eqref{mix:reaction-result} from \eqref{mix:pair}, truncate the
given velocity to \(0<|\ell|\le K\), \(K\ge N\). Corollary~\ref{loc:evolving}
applies to each source. Here \(K\) restricts only the input modes.
Any restriction on the output is part of \(\theta_{\ell,j}\) and
remains fixed as \(K\to\infty\).
Since \((u_{e,\ell}^2)'=-i\ell u_{e,\ell}^1\),
\[
 ij u_{e,\ell}^1w_j^L+u_{e,\ell}^2(w_j^L)'
 =ik u_{e,\ell}^1 w_j^L+\partial_y(u_{e,\ell}^2w_j^L).
\]
A direct application of \eqref{eq:freq} and
\eqref{lin:space-time-bound}--\eqref{lin:heat0} to this divergence gives
\[
 E_k(w_{k,j};J)
 \le C\nu^{-1/2}\|\theta_{\ell,j}u_{e,\ell}w_j^L\|_{L^2_J L^2}
 \le C\nu^{-1/2}\lambda^{-1/2}n^{-1}M_j Z_\ell(J).
\]
At fixed low frequencies, \eqref{main:data} leaves a loss of \(\nu^{-1/6}\)
in this bound. Estimate \eqref{mix:pair} recovers that factor.
The pairs \(\ell=-j\) generate the mean, which solves
\[
 (\partial_t-\nu\partial_y^2)P_0w
 =\partial_y\sum_{1\le|j|\le N}\theta_{-j,j}u_{e,-j}^2 w_j^L,
 \qquad P_0w(\inf J)=0,\qquad (P_0w)(t,\pm1)=0.
\]
The convention \(Z_0=0\) excludes only the input \(\ell=0\).
For \(k=0\), the factors \(Z_{-j}\) remain in \eqref{mix:pair}, which
bounds the response in \(E_0\).

For the response and the cutoff errors alike, take \((q,\mu)=(2,1)\)
or \((6/5,1/2)\). For \(1\le|j|\le N\), \(\delta N\le1\) gives
\(\langle\delta k\rangle^\mu\le2^\mu\langle\delta(k-j)\rangle^\mu\).
Transferring the weight to \(k-j\) before summing yields, for \(\beta\ge13/24\),
\begin{align*}
 \Big\|\Big(\langle\delta k\rangle^\mu
    \sum_{1\le|j|\le N}|j|^{-\beta}E_j^L Z_{k-j}(J)\Big)_k\Big\|_{\ell^q}
 &\le 2^\mu\sum_{1\le|j|\le N}|j|^{-\beta}E_j^L
       \|(\langle\delta\ell\rangle^\mu Z_\ell(J))_\ell\|_{\ell^q}\\
 &\le C\|\omega_{\ne}^{(0)}\|_{H^3}\|(\langle\delta\ell\rangle^\mu Z_\ell(J))_\ell\|_{\ell^q}.
\end{align*}
The first inequality follows from Minkowski's inequality after the shift
\(\ell=k-j\). For both values of \(q\), we use Cauchy--Schwarz only in
the profile frequency \(j\). By \eqref{mix:modal-profile},
\[
 \sum_{1\le |j|\le N}|j|^{-\beta}E_j^L
 \le \Big(2\sum_{n=1}^\infty n^{-13/12}\Big)^{1/2}
       \Big(\sum_{j\ne0}(E_j^L)^2\Big)^{1/2}
 \le C\|\omega_{\ne}^{(0)}\|_{H^3}.
\]
Taking \(\beta=13/24\) and summing \eqref{mix:pair} proves \eqref{mix:reaction-result}
for the truncated input, including \(k=0\), uniformly in \(N\) and \(K\).

The same bound for \(K<|\ell|\le K'\) gives convergence in \(X_q(J)\).
At fixed \(j\) the output frequencies \(\ell+j\) are distinct.
Parseval in \(x\), \eqref{mix:modal-profile} and \(\sum_j M_j\le C\|\omega_{\ne}^{(0)}\|_{H^3}\) give
\[
 \left\|\sum_{1\le |j|\le N}\sum_{K<|\ell|\le K'}
 e^{i(\ell+j)x}\theta_{\ell,j}u_{e,\ell}w_j^L\right\|_{L^2(J\times\Omega)}
 \le C\|\omega_{\ne}^{(0)}\|_{H^3}\left(\sum_{|\ell|>K}\frac{Z_\ell(J)^2}{|\ell|}\right)^{1/2}
 \longrightarrow0 .
\]
By incompressibility the velocity derivatives cancel in the divergence.
The same argument, with the estimate preceding \eqref{mix:pair}, bounds
the \(L^2(J\times\Omega)\) norm of the divergence of the tail by
\[
 C\|\omega_{\ne}^{(0)}\|_{H^3}(1+T)\Big(\sum_{|\ell|>K}Z_\ell(J)^2\Big)^{1/2}\longrightarrow0 .
\]
The factor \(1+T\) serves only to identify the limit at fixed \(\nu\).
For \(\theta_{\ell,j}=1\), the truncated velocities converge to
\(P_{\ne}u_e\) in \(L^2(J\times\Omega)\). By \eqref{mix:modal-profile} and
finite Fourier support, \(\omega_L\in L^\infty(J\times\Omega)\) and
\(\nabla\omega_L\in L^2(J\times\Omega)\). Thus the fluxes converge in
\(L^2\) to \((P_{\ne}u_e)\omega_L\) and their divergences in
\(L^1\) to \((P_{\ne}u_e)\cdot\nabla\omega_L\).
The tail estimate gives convergence to the same limit in \(L^2\).

By \eqref{norm:two}, Parseval and \(\ell^q\subset\ell^2\), the responses
converge in \(C(J;L^2)\cap L^2(J;H_0^1)\) at fixed \(\nu\).
Since \(U\partial_x w=\partial_x(Uw)\) and
\(\|U''\partial_x\phi_w\|_{L^2}\le C\|w\|_{L^2}\), we have
\(\|L_Uw\|_{H^{-1}}\le C(\nu\|\nabla w\|_{L^2}+\|w\|_{L^2})\).
The time derivatives therefore converge in \(L^2(J;H^{-1})\).
The limit has zero initial and boundary data, and Corollary~\ref{loc:evolving}
gives uniqueness mode by mode. For \(|k|\le K-N\) the truncation
retains every contributing pair, in particular all pairs generating the mean.
This convergence for a fixed input is independent of the nonlinear
approximation in Lemma~\ref{en:solution}.

\emph{Step 2. The transport equation.}
For \eqref{mix:pair}, first use \eqref{mix:modal-profile}--\eqref{mix:modal-velocity}
to bound \(iju_{e,\ell}^1 C_j\) and \(v C_j'\) in \(L^1_t L^2_y\)
by \(C\sqrt T M_jZ_\ell(J)\).
Since \(M_j\le n^{-1}E_j^L\) and
\(\sqrt T\le\nu^{-1/4}\le\nu^{-1/3}\rho^{1/16}\) for \(\rho\ge\nu^{1/3}\),
\eqref{lin:space-time-bound} and \eqref{lin:heat0} give \eqref{mix:pair}
for their response.

For the remaining term \(-ijt b'\theta_{\ell,j}vw_j^L\), suppose first that
\(\lambda>4\nu^{-1/5}\). Then \(n\le2\nu^{-1/9}<\lambda/2\),
so \(\lambda/2<\kappa<3\lambda/2\). We use the weighted source estimate
in Corollary~\ref{loc:evolving}. By \(n\|\widetilde w_j\|_{L^\infty}\le CM_j\) and
\(\|v\|_{L^2_t L^2_y}\le\lambda^{-1/2} Z_\ell(J)\),
\[
 \left\|\frac{jt b'v w_j^L}{s_k|y|^{1/3}}\right\|_{L^2_t L^2_y}
 \le C\nu^{-1/6}\lambda^{-5/6}M_jZ_\ell(J)
       \sup_{t\in J,y\in I}t|y|^{2/3}g_j
 \le C\nu^{-1/3}\rho M_j Z_\ell(J).
\]
Indeed, \(\nu^{-1/6}\lambda^{-5/6}\le1\), and the Gaussian in
\(g_j\) gives \(t|y|^{2/3}g_j\le C(\nu n^2)^{-1/3}\).
For \(J\subset[0,2R]\) use \(t\le2R=2\nu^{-1/3}\rho\).
Now \(\rho M_j\le\rho^{1/16}n^{-13/24}E_j^L\), proving \eqref{mix:pair}.

It remains to treat \(\lambda\le4\nu^{-1/5}\), including \(k=0\).
For each pair \((\ell,j)\), partition \(J\) into intervals \(J'=[s_0,s_1]\)
of length \(\Delta t=\rho^{1/8}(\nu n^2\lambda)^{-1/3}\), shortening
the last if necessary. The partition is the same on both sides of the
centreline and at every spatial scale. On each \(J'\) solve
\[
 (\partial_t+ik(b+A))h
     = -ijt b'\theta_{\ell,j} v w_j^L,\qquad h(s_0)=0 .
\]
Using \(k-j=\ell\) and \(\partial_t H=A\), we obtain
\begin{equation}\label{mix:passive}
 h(t)=\int_{s_0}^t e^{-i(kt-\ell s)b-ik(H(t)-H(s))}
      \theta_{\ell,j}(s)(-ijsb')C_j(s)v(s)\,\dd s .
\end{equation}
For \(d=1,2\), define \(h_d\) by
\[
 e^{ikU_1(t)}h_d(t)=\int_{s_0}^t e^{i\ell sb+ikH(s)}
        \theta_{\ell,j}(s)(-ijsb')^d C_j(s)v(s)\,\dd s .
\]
Then \(h_1=h\), and \(h_2\) accounts for the additional factor
\(-ijsb'\) from differentiating the phase in Step~5.
By \eqref{mix:modal-profile}--\eqref{mix:modal-velocity},
\(C_j\in L^\infty(J';H^1)\) and \(v\in L^2(J';H_0^1)\).
Since \(H^1(I)\) is an algebra, the integrand belongs to \(L^2(J';H_0^1)\)
for fixed modes. As \(U_1\in C^1(J';W^{1,\infty})\), we obtain
\(h_d\in H^1(J';H_0^1)\) without differentiating \(\theta_{\ell,j}\).
Each local solution extends continuously to the endpoints. At each
interior partition point \(t_i\) we write \(h(t_i^-)\) for the left
trace and restart with \(h(t_i^+)=0\).

\emph{Step 3. Spatial localization and depletion.}
With the time-independent cutoffs of Lemma~\ref{mix:tail}, use \(z=(b-1)/r^2=-y^2/r^2\)
on each \(I_r^\pm\). The inverse \(y=\pm r\sqrt{-z}\) satisfies
\(r/4\le|\dd y/\dd z|=r^2/(2|y|)\le r\), independently of \(y_c(t)\).
The choice \(\alpha=23/24<1\) retains a gain from depletion and gives
\(\alpha-1/3-1/12=13/24\) in \eqref{mix:pair}.
For \(f\) on \(J'\times\R\) with finite right-hand side,
Fourier transformation in \(z\) gives
\begin{equation}\label{mix:shell}
 \sup_{t\in J'}\Big\|\int_{s_0}^t e^{i\ell r^2sz}f(s,z)\,\dd s\Big\|_{L^2_z}
 \le C\frac{\sqrt{1+\lambda r}}{r\sqrt\lambda}
       \|\langle\xi/(1+\lambda r)\rangle^\alpha\widehat f(s,\xi)\|_{L^2_{s,\xi}} .
\end{equation}
Indeed, modulation in \(z\) translates \(\widehat f(s,\cdot)\) by
\(\ell r^2s\). Cauchy--Schwarz in \(s\) gives
\[
 \left|\int_{s_0}^t\widehat f(s,\xi-\ell r^2s)\,\dd s\right|^2
 \le \frac{C_\alpha (1+\lambda r)}{\lambda r^2}
    \int_{J'}\langle(\xi-\ell r^2s)/(1+\lambda r)\rangle^{2\alpha}|\widehat f(s,\xi-\ell r^2s)|^2\,\dd s ,
\]
since \(\int_\R\langle(\xi-\ell r^2s)/(1+\lambda r)\rangle^{-2\alpha}\dd s=C_\alpha (1+\lambda r)/(\lambda r^2)\).
Integrating in \(\xi\) and undoing the translation gives \eqref{mix:shell}
by Plancherel and density. The time integral is continuous into \(L^2_z\).

On either branch put
\[
 F(s)=e^{ik(H(s)-H(s_0))}\theta_{\ell,j}(s)C_j(s)v(s),\qquad
 F_r(s,z)=(\chi_r F(s))(y(z)).
\]
For a.e.\ \(s\), the zero extension of \(F_r\) from \(z(I_r)\) lies in
\(H^1(\R)\), since \(\chi_r\) vanishes at interior endpoints and \(v\)
at \(y=\pm1\). Thus \(\partial_z F_r\) has no boundary measure.
As \(b=1+r^2z\), factoring \((b')^d e^{-ik(tb+H(t)-H(s_0))}\)
out of \(\chi_r h_d\) leaves the integral in \eqref{mix:shell} with
\(f(s,z)=e^{i\ell s}(-ijs)^d F_r(s,z)\).
For the spatial and temporal weights write
\[
 D=r^{1/2}+\langle s\rangle^{-1/2},\qquad
 \tau_r=(\nu n^2r^2)^{-1/3},\qquad \mathcal G_r(s)=e^{-(s/\tau_r)^3/6}.
\]
For a.e.\ \(s\in J'\) we claim
\begin{equation}\label{mix:shell-amplitude}
 \begin{aligned}
 \|F_r\|_{L^2_z} &\le C E_j^L D^{7/6} \mathcal G_r (1+\lambda r)^{-1/2}\mathcal V_\ell(s),\\
 \|F_r\|_{L^2_z}+(1+\lambda r)^{-1}\|\partial_z F_r\|_{L^2_z}
       &\le C M_j D \mathcal G_r (1+\lambda r)^{-1/2}\mathcal V_\ell(s).
 \end{aligned}
\end{equation}
The bounds \(\|v(s)\|_{L^\infty}\le\mathcal V_\ell(s)\) and
\(\|v(s)\|_{L^2}\le\lambda^{-1/2}\mathcal V_\ell(s)\) give
\[
 \|v(s,y(z))\|_{L^2(z(I_r))}
 \le C\min\{1,(\lambda r)^{-1/2}\}\mathcal V_\ell(s)
 \le C(1+\lambda r)^{-1/2}\mathcal V_\ell(s).
\]
On \(I_r^\pm\) we have \(r/2\le|y|\le2r\), so
\(|y|+\langle s\rangle^{-1/2}\le 2D\),
\(|y|^{1/2}+\langle s\rangle^{-1/2}\le\sqrt2D\) and
\(Q_j(s)y^2/2\ge(s/\tau_r)^3/6\).
Thus \eqref{app:h3-point} and \eqref{app:phase-profile}--\eqref{app:sharp-W} give
\[
 \|C_j(s)\|_{L^\infty(I_r)}
 \le C\mathcal G_r\min\{E_j^L D^{7/6},\,M_j D,\,M_j/n\}.
\]
Together with the estimate on \(v(s,y(z))\), this gives both bounds
for \(\|F_r\|_{L^2_z}\) in \eqref{mix:shell-amplitude}.
In \(C_j'=e^{ijsb}(\eta_j-ijH'(s)w_j^L)\) the full derivative
\(H'(s)\) of the mean phase occurs. Both terms retain half the Gaussian
weight by \eqref{phase:profile-derivative}--\eqref{phase:full-derivative}.
On either branch the squared \(L^2_z\) norm of \(\partial_z[C_j(s,y(z))]\)
equals \(\int_{I_r}|C_j'|^2|\dd y/\dd z|\,\dd y\).
Since \(|\dd y/\dd z|\le r\), \(\mathcal G_r^{-2}\le e^{Q_j(s)y^2}\) on \(I_r\)
and at most three intervals meet, we have at fixed \(s\)
\begin{align*}
 \sum_{\pm,r}\frac{\mathcal G_r^{-2}}{r}
       \|\partial_z[C_j(s,y(z))]\|_{L^2(z(I_r^\pm))}^2
 &\le \sum_{\pm,r} \mathcal G_r^{-2}\|C_j'(s)\|_{L^2(I_r^\pm)}^2\\
 &\le 3\|e^{Q_j(s)y^2/2}C_j'(s)\|_{L^2(I)}^2\le CM_j^2 .
\end{align*}
In particular, \(\|\partial_z[C_j(s,y(z))]\|_{L^2(z(I_r))}\le
Cr^{1/2}M_j\mathcal G_r\) on each branch.
Using the same change of variables for \(v\) and
\(|\partial_z\chi_r(y(z))|\le C\), we find
\begin{align*}
 \frac{\|\partial_z[(\chi_r C_jv)(s,y(z))]\|_{L^2_z}}{1+\lambda r}
 &\le \frac{CM_j\mathcal G_r}{1+\lambda r}
 \left(D\|v(s,y(z))\|_{L^2(z(I_r))}+r^{1/2}\|v\|_{L^\infty}
       +r^{1/2}D\|v'\|_{L^2}\right)\\
 &\le CM_jD\mathcal G_r(1+\lambda r)^{-1/2}\mathcal V_\ell(s),
\end{align*}
because \(r^{1/2}\le D\) and \(\|v'(s)\|_{L^2}\le\sqrt\lambda\,\mathcal V_\ell(s)\).

Differentiating \(e^{ik(H(s)-H(s_0))}\) requires only the phase difference
on \(J'\). By \eqref{lin:reference-bound},
\[
 \|H'(s)-H'(s_0)\|_{L^\infty}
 =\left\|\int_{s_0}^s W(\tau)\,\dd\tau\right\|_{L^\infty}
 \le C\nu^{1/3}\Delta t,\qquad
 \nu^{1/3}\Delta t=\rho^{1/8}(n^2\lambda)^{-1/3}\le1 .
\]
Using \(\kappa\le\lambda+n\) and \(|\dd y/\dd z|\le r\), we get on \(I_r\)
\[
 \frac{\kappa|\partial_z(H(s)-H(s_0))|\,|C_j|}{1+\lambda r}
 \le C\nu^{1/3}\Delta t\big(|C_j|+rn|C_j|\big)
 \le CM_jD\mathcal G_r .
\]
Here \(n|C_j|\le CM_j\mathcal G_r\) controls the term with \(rn\), since \(r\le D\).
Multiplying by \(\chi_r v\) and using the \(L^2_z\) bound for \(v\)
proves \eqref{mix:shell-amplitude}, including \(k=0\).

H\"older's inequality at fixed \(s\) gives
\begin{align*}
 \|\langle\xi/(1+\lambda r)\rangle^\alpha\widehat{F_r}\|_{L^2}
 &\le C\|F_r\|_{L^2}^{1-\alpha}
       (\|F_r\|_{L^2}+(1+\lambda r)^{-1}\|\partial_z F_r\|_{L^2})^\alpha\\
 &\le C (E_j^L)^{1-\alpha}M_j^\alpha
       D^{(7/6)(1-\alpha)+\alpha}\mathcal G_r (1+\lambda r)^{-1/2}\mathcal V_\ell(s)\\
 &\le C n^{-\alpha}E_j^L D^{1+1/144}\mathcal G_r(1+\lambda r)^{-1/2}\mathcal V_\ell(s).
\end{align*}
Here \(M_j\le n^{-1}E_j^L\), and depletion contributes the extra exponent
\((1-\alpha)/6=1/144\). The factors \((1+\lambda r)^{\pm1/2}\)
cancel in \eqref{mix:shell}. Using \(|b'|\le4r\) and
\(|\dd y/\dd z|\le r\) thus gives
\[
 \sup_{t\in J'}\|\chi_r^\pm h_d(t)\|_{L^2_y}^2
 \le C n^{-2\alpha}(E_j^L)^2\frac{r^{2d-1}}{\lambda}
     \int_{J'}(ns)^{2d}D^{2+1/72}\mathcal G_r^2\mathcal V_\ell(s)^2\,\dd s .
\]
At \(s_1\) we take the left trace. Bounding the scalar weight by its
supremum leaves the same factor \(Z_\ell(J')\) at every scale, giving
\begin{equation}\label{mix:shell-cost}
 \|\chi_r^\pm h_d\|_{L^\infty_{J'} L^2_y}
 \le C n^{-\alpha}E_j^L Z_\ell(J')\lambda^{-1/2}
 r^{d-1/2}\sup_{s\in J'}(ns)^dD^{1+1/144}\mathcal G_r .
\end{equation}
On a single interval \(D^{1+1/144}\lesssim D\) suffices.
Rescaling time by \(\tau_r\) gives
\[
 r^{d-1/2}\sup_{s\ge0}(ns)^dD^{1+1/144}\mathcal G_r
 \le C r^{d-1/2}(n\tau_r)^d(r^{1/2}+\tau_r^{-1/2})
 \le C (Sn^{1/3})^d(r^{d/3}+r^{d/3-1/6}).
\]
Here \(s^d\langle s\rangle^{-1/2}\mathcal G_r\le C\tau_r^{d-1/2}\),
\(n\tau_r=S n^{1/3} r^{-2/3}\) and
\(\tau_r^{-1/2}=(\nu n^2)^{1/6}r^{1/3}\lesssim r^{1/3}\) since
\(\nu n^2\le4\nu^{7/9}\).
The smallest exponent of \(r\) is \(1/6\), so the series for \(h\) and \(h_2\)
converge absolutely in \(C(J';L^2)\). For \(J\subset[0,2R]\), \(1\le R\le S\),
take \(\rho=R/S\) in \(\Delta t\). When \(d=1\), the bound \(s\le2R\) also gives
\(r^{1/2}\sup_{s\in J'}nsD^{1+1/144}\mathcal G_r\le CnRr^{1/2}\).
Summing in \(r\) and interpolating with \(R=\rho S\) gives
\(\min\{Sn^{1/3},nR\}\le Sn^{1/3}(\rho n^{2/3})^{1/16}\).
For \(\rho=1\) the general bound suffices. Since
\(n^{-\alpha}n^{1/3}=n^{-5/8}\) and \(5/8-1/24=7/12\), we obtain
\begin{align}
 \|h\|_{L^\infty_{J'} L^2_y}
 &\le C S n^{-7/12}\rho^{1/16}\lambda^{-1/2}E_j^L Z_\ell(J'),
 \label{mix:passive-sup}\\
 \|h_2\|_{L^\infty_{J'} L^2_y}
 &\le C S^2 n^{-7/24}\lambda^{-1/2}E_j^L Z_\ell(J').\notag
\end{align}

\emph{Step 4. Summation of the jumps.}
For fixed \((\ell,j)\), let \(t_0=\inf J\) and denote the interior partition
points by \(t_1,\ldots,t_{M_J}\). Each \(J_i=[t_{i-1},t_i]\),
\(1\le i\le M_J\), has length \(\Delta t\). The jump at \(t_i\)
is \(-h(t_i^-)\). There is no jump at \(\sup J\).

For \(0<r_*\le1\), let \(r_0\) be dyadic with \(r_*/2<r_0\le r_*\).
The sum \(\chi_{\le r_*}=\sum_{\pm,r\le r_*}\chi_r^\pm\) telescopes
a.e. to \(\chi(|y|/r_0)\). We use this smooth representative, equal to
one near zero. Thus \(0\le\chi_{\le r_*}\le1\), \(\chi_{\le1}=1\) on \(I\)
and \(\|\chi_{\le r_*}'\|_{L^2_y}\le Cr_*^{-1/2}\).
By Step~3 the series for \(\chi_{\le r_*}h\) converges in \(C(J_i;L^2)\)
with traces taken from within \(J_i\). The partition is independent of \(r\),
and at most three terms overlap at a.e.\ \(y\). Hence
\[
 \|\chi_{\le r_*}h(t_i^-)\|_{L^2}^2
 \le 3\sum_{\pm,r\le r_*}\|\chi_r^\pm h(t_i^-)\|_{L^2}^2 .
\]
The homogeneous corrections overlap in time, so we sum the data
in \(\ell^1_i(L^2_y)\). In \eqref{mix:shell-cost} with \(d=1\),
\(Z_\ell(J_i)\) is common to all scales. Factoring it out of the
square root and applying Cauchy--Schwarz in \(i\) with
\(\sum_i Z_\ell(J_i)^2\le Z_\ell(J)^2\) gives
\begin{align*}
 \sum_i\|\chi_{\le r_*}h(t_i^-)\|_{L^2}
 &\le C n^{-\alpha}E_j^L\lambda^{-1/2}
     \sum_i Z_\ell(J_i)\left(\sum_{r\le r_*} n^2r\sup_{J_i}s^2D^{2+1/72}\mathcal G_r^2\right)^{1/2}\\
 &\le C n^{-\alpha}E_j^L\lambda^{-1/2}Z_\ell(J)
     \left(\sum_{r\le r_*} n^2r\sum_i\sup_{J_i}s^2D^{2+1/72}\mathcal G_r^2\right)^{1/2}.
\end{align*}
Split \(D^{2+1/72}\le C(r^{1+1/144}+\langle s\rangle^{-1})\).
For \(f(s)=s^2\mathcal G_r^2\) we have
\(\sup_{J_i}f\le(\Delta t)^{-1}\int_{J_i}f+\operatorname{Var}_{J_i}f\).
Since \(f\) increases to its maximum and then decreases,
\(\operatorname{Var}_{[0,\infty)}f=2\max f\lesssim\tau_r^2\).
Using \(\Delta t/\tau_r=\rho^{1/8}(r^2/\lambda)^{1/3}\le1\), we find
\[
 \sum_i\sup_{J_i}(s\mathcal G_r)^2\le
 (\Delta t)^{-1}\int_0^\infty f(s)\,\dd s+2\max f
 \le C((\Delta t)^{-1}\tau_r^3+\tau_r^2)\le C(\Delta t)^{-1}\tau_r^3 .
\]
For the other term, \(s^2\langle s\rangle^{-1}\mathcal G_r^2\le s\mathcal G_r^2\le C\tau_r\)
and \(M_J\Delta t\le |J|\le T\). Hence
\begin{align*}
 n^2r\sum_i\sup_{J_i}s^2D^{2+1/72}\mathcal G_r^2
 &\le C(\Delta t)^{-1}n^2r\big(r^{1+1/144}\tau_r^3+T\tau_r\big)\\
 &=C(\nu\Delta t)^{-1}\big(r^{1/144}+\nu^{2/3}Tn^{4/3}r^{1/3}\big).
\end{align*}
Since \(\nu^{2/3}TN^{4/3}\lesssim\nu^{53/675}\), the last square root
in the trace estimate is bounded by
\[
 C(\nu\Delta t)^{-1/2}
 \left(\sum_{r\le r_*}(r^{1/144}+r^{1/3})\right)^{1/2}
 \le C(\nu\Delta t)^{-1/2}r_*^{1/288}.
\]
Substitution of \(\Delta t\) gives
\[
 \sum_i\|\chi_{\le r_*}h(t_i^-)\|_{L^2}
 \le C S n^{-5/8} E_j^L Z_\ell(J)\lambda^{-1/3}
           r_*^{1/288}\rho^{-1/16}.
\]
For arbitrary \(J\) and \(\rho=1\) this suffices, since
\(r_*^{1/288}\le r_*^{1/384}\) and \(n\ge1\).

If \(J\subset[0,2R]\) and \(\rho=R/S\), we also use
\(\|\chi_{\le r_*} h(t_i^-)\|_{L^2}\le\|h(t_i^-)\|_{L^2}\).
On this partition the estimate before interpolation in the proof
of \eqref{mix:passive-sup} and \(M_J\Delta t\le2R\) give
\begin{align*}
 \sum_i\|h(t_i^-)\|_{L^2}
 &\le C S n^{-5/8} E_j^L \lambda^{-1/2}\sum_i Z_\ell(J_i)\\
 &\le C S n^{-5/8} E_j^L \lambda^{-1/2}(2R/\Delta t)^{1/2} Z_\ell(J).
\end{align*}
Since \(\lambda^{-1/2}(R/\Delta t)^{1/2}=\lambda^{-1/3}\rho^{7/16}n^{1/3}\),
interpolation of the two bounds on this tail yields
\[
 \min\{r_*^{1/288}\rho^{-1/16},\,\rho^{7/16}n^{1/3}\}
 \le (r_*^{1/288}\rho^{-1/16})^{3/4}(\rho^{7/16}n^{1/3})^{1/4}
 = r_*^{1/384}\rho^{1/16}n^{1/12}.
\]
Taking \(r_*=1\) and using \(\lambda^{-1/3}\le1\) and
\(n^{-5/8}n^{1/12}=n^{-13/24}\), we obtain
\begin{equation}\label{mix:passive-time}
 \sum_i\|h(t_i^-)\|_{L^2}
 \le C S n^{-13/24}\rho^{1/16}E_j^L Z_\ell(J).
\end{equation}

With \(h\) replaced by \(\chi_{\le r_*}h\), the right-hand side of
\eqref{mix:passive-time} gains the factor \(r_*^{1/384}\).

\emph{Step 5. Dissipation on a single interval.}
Restricting the dyadic sum in Step~3 to \(r\le r_*\) gives factors
\(r_*^{1/6}\) for \(h\) and \(r_*^{1/2}\) for \(h_2\), from the powers
\(d/3-1/6\). The short-time bound \(CnR\) gains \(r_*^{1/2}\), so
interpolation retains at least \(r_*^{1/6}\) in \eqref{mix:passive-sup}.
At \(r_*=1\) we recover the full bound.

For \(k\ne0\), \(\kappa\le n+\lambda\lesssim\nu^{-1/5}\) gives
\(d_k^2/s_k^2=(\nu/\kappa)^{1/6}+\nu^{2/3}\kappa^{4/3}\lesssim1\).
Since \(\sqrt\nu\,\kappa\le d_k\) and \(|y|\le1\), on \(J'\)
\[
 (\sqrt\nu\,\kappa+d_k)\|\chi_{\le r_*}h\|_{L^2_t L^2_y}
       +s_k\||y|^{1/3}\chi_{\le r_*}h\|_{L^2_t L^2_y}
 \le C s_k\sqrt{\Delta t}\,\|\chi_{\le r_*}h\|_{L^\infty_{J'} L^2_y}.
\]
In \eqref{mix:passive-sup} the resulting factor is
\[
 s_k\sqrt{\Delta t/\lambda}
 =\rho^{1/16}\kappa^{1/3}n^{-1/3}\lambda^{-2/3}
 \le 2^{1/3}\rho^{1/16}\lambda^{-1/3}\le C,
\]
since \(\kappa\le n+\lambda\le2n\lambda\).
Write the integrand of \eqref{mix:passive} as \(e^{-i(kt-\ell s)b}G(t,s)\), where
\[
 G(t,s)=e^{-ik(H(t)-H(s))}\theta_{\ell,j}(s)(-ijsb')C_j(s)v(s).
\]
When \(\partial_y\) falls on \(e^{-i(kt-\ell s)b}\), we use
\(kt-\ell s=js+k(t-s_0)-k(s-s_0)\).
This part of \(\partial_y(\chi_{\le r_*}h)\) is
\[
 \chi_{\le r_*}\left(h_2(t)-ik(t-s_0)b'h(t)
   +ikb'\int_{s_0}^t(s-s_0)e^{-i(kt-\ell s)b}G(t,s)\,\dd s\right).
\]
Step~3 allows the multiplier \((s-s_0)/\Delta t\). Before short-time
interpolation, its estimates bound \(\sqrt\nu\) times the \(L^2_{t,y}\)
norm of these terms by
\[
 Cr_*^{1/6}S n^{-5/8}E_j^L Z_\ell(J')\sqrt{\nu\Delta t/\lambda}
      (Sn^{1/3}+\kappa\Delta t)
 \le Cr_*^{1/6}S n^{-5/8}\rho^{1/16}E_j^L Z_\ell(J').
\]
Indeed, \(\sqrt{\nu\Delta t/\lambda}\,S n^{1/3}=\rho^{1/16}\lambda^{-2/3}\) and
\(\sqrt{\nu/\lambda}\,\kappa(\Delta t)^{3/2}=\rho^{3/16}\kappa/(n\lambda)\).
Only the first term occurs at \(k=0\).

To differentiate the amplitude, take \((\gamma,r)=(\chi_{\le r_*},r_*)\)
or, for Step~7, \((1-\chi_{\le r_*},1)\).
In either case \(\gamma b'\) and its derivative are supported on a set
of length at most \(4r\), with \(|\gamma b'|\le4r\) and
\(|(\gamma b')'|\le C\) since \(b'=-2y\) offsets the factor \(r_*^{-1}\)
in \(\chi_{\le r_*}'\). For a.e.\ \(s\), uniformly in \(t\in J'\),
\begin{align*}
 \|\gamma G(t,s)\|_{H^1_y}
 &\le Cs M_j\big(\sqrt r+nr+r\sqrt\lambda
       +r\kappa\nu^{1/3}\Delta t/\sqrt\lambda\big)\mathcal V_\ell(s)\\
 &\le C\sqrt r\,T M_j(n+\sqrt\lambda)\mathcal V_\ell(s).
\end{align*}
Here the first term covers \(\gamma b'\) and its derivative, using
\(n\|C_j\|_{L^\infty}\le CM_j\) and \(\|v\|_{L^\infty}\le\mathcal V_\ell(s)\).
The next two use \(\|C_j'\|_{L^2}\le CM_j\) and
\(\|v'\|_{L^2}\le\sqrt\lambda\,\mathcal V_\ell(s)\). The last follows from
\(\|H'(t)-H'(s)\|_{L^\infty}\le C\nu^{1/3}\Delta t\) and
\(\|v\|_{L^2}\le\lambda^{-1/2}\mathcal V_\ell(s)\).
We used \(\nu^{1/3}\Delta t\le1\) and \(\kappa\le n+\lambda\).

The Volterra integral over \(s_0<s<t\) has \(L^2\) operator norm at most \(\Delta t\).
Since \(\lambda\le4\nu^{-1/5}\),
\[
 \frac{\sqrt\nu\,\Delta t\,T(n+\sqrt\lambda)}{S n^{1/3}}
 =\rho^{1/8}\nu^{3/50}(\lambda^{-1/3}+n^{-1}\lambda^{1/6})
 \le C\rho^{1/8}\nu^{2/75}.
\]
Taking \(\gamma=\chi_{\le r_*}\) and using \(M_j\le n^{-\alpha}E_j^L\)
therefore gives, including the phase terms,
\[
 \sqrt\nu\|\partial_y(\chi_{\le r_*}h)\|_{L^2(J'\times I)}
 \le Cr_*^{1/6}S n^{-5/8}\rho^{1/16}E_j^L Z_\ell(J').
\]

\emph{Step 6. A dual estimate for the velocity.}
For \(k\ne0\), let \(h_\varepsilon\) denote the integral in
\eqref{mix:passive} restricted to \(|kt-\ell s|>\varepsilon\) on each
\(J'=[s_0,s_1]\), including the left trace at \(s_1\).
Integration by parts in \(y\) introduces the denominator \(kt-\ell s\).
For \(f\in L^2(J')\) we claim, uniformly in \(\varepsilon>0\),
\begin{equation}\label{mix:passive-ibp}
 \left\|\int_{\substack{s<t\\|kt-\ell s|>\varepsilon}}
 \frac{f(s)}{kt-\ell s}\,\dd s\right\|_{L^2_t}
 \le C\frac{\log(2+\lambda)}{\sqrt{\kappa\lambda}}\|f\|_{L^2_s}.
\end{equation}
Extend \(f\) by zero off \(J'\). For \(k\ell<0\), the substitution \(s=ut\),
\(\|f(u\,\cdot)\|_{L^2(\R_+)}=u^{-1/2}\|f\|_{L^2}\) and Minkowski's
inequality bound the operator norm by
\(\int_0^\infty u^{-1/2}(\kappa+\lambda u)^{-1}\dd u=\pi/\sqrt{\kappa\lambda}\).
If \(k\ell>0\) and \(\kappa>\lambda\), the same substitution and a split at \(1/2\) give
\[
 \int_0^1\frac{u^{-1/2}\dd u}{\kappa-\lambda u}
 \le \frac C\kappa+\frac C\lambda\log\Big(1+\frac{\lambda}{2(\kappa-\lambda)}\Big)
 \le \frac{C\log(2+\lambda)}{\kappa}.
\]
The last inequality follows from \(\log(1+x)\le x\) for \(\kappa\ge2\lambda\)
and from \(\kappa-\lambda\ge1\) for \(\lambda<\kappa<2\lambda\).

For \(k\ell>0\), \(j=k-\ell\ne0\) excludes \(\kappa=\lambda\).
It remains to consider \(k\ell>0\) and \(\kappa<\lambda\), when the
resonance \(s=(\kappa/\lambda)t\) lies in \(0<s<t\) for \(t>0\).
With the same cutoff, subtract the operator on \(s>t\) from the one on
\(J'\times J'\). The adjoint of the former acts on \(g\in L^2(J')\) by
\[
 -\int_{\substack{t<s\\|\ell s-kt|>\varepsilon}}
       \frac{g(t)}{\ell s-kt}\,\dd t.
\]
Interchanging \(\ell,k\) in the preceding bound gives
\(C\log(2+\kappa)/\lambda\le C\log(2+\lambda)/\sqrt{\kappa\lambda}\).
On the square \(J'\times J'\) we have
\(|kt/\ell-s|\le s_1\), since \(0<k/\ell<1\) and \(0\le s,t\le s_1\).
For \(\varepsilon/\lambda\ge s_1\) the truncated integral vanishes.
Otherwise the operator on the square is exactly
\(\ell^{-1}(K_{\varepsilon/\lambda}*f)(kt/\ell)\), where
\(K_{\varepsilon/\lambda}(x)=\mathbf{1}_{\{\varepsilon/\lambda<|x|\le s_1\}}/x\).
Its convolution multiplier is
\[
 \sqrt{2\pi}\,\widehat{K_{\varepsilon/\lambda}}(\xi)
 =-2i\,\operatorname{sgn}(\xi)\int_{\varepsilon|\xi|/\lambda}^{s_1|\xi|}
                  \frac{\sin u}{u}\,\dd u .
\]
Integration by parts above \(1\) bounds the sine integral uniformly
in both endpoints. Plancherel and the dilation \(t\mapsto kt/\ell\)
bound the operator norm by
\(C\lambda^{-1}(\lambda/\kappa)^{1/2}=C/\sqrt{\kappa\lambda}\).
This proves \eqref{mix:passive-ibp}.

By duality,
\(\sqrt\kappa\|B_k^{-1/2}(\chi_{\le r_*}h_\varepsilon)\|_{L^2(J'\times I)}\)
is the supremum of
\(\sqrt\kappa|\int_{J'}\langle\chi_{\le r_*}h_\varepsilon,\varphi\rangle\,\dd t|\)
over \(\varphi\in L^2(J';H_0^1)\) with
\(\|(\partial_y,k)\varphi\|_{L^2(J'\times I)}=1\).
This includes \(r_*=1\), for which the cutoff is identically one on \(I\).
Put \(\Psi(t)=e^{-ik(H(t)-H(s_0))}\overline{\varphi(t)}\).
With \(L^2=L^2(J'\times I)\), we have by \eqref{lin:reference-bound}
and \(\nu^{1/3}\Delta t\le1\)
\[
 \Psi'=e^{-ik(H(t)-H(s_0))}
    \big(\overline{\varphi'}-ik[H'(t)-H'(s_0)]\overline{\varphi}\big),
 \qquad \|\Psi'\|_{L^2}+\kappa\|\Psi\|_{L^2}\le C .
\]
By the zero trace and Cauchy--Schwarz,
\(\kappa\|\Psi\|_{L^2_tL^\infty_y}^2\le2\kappa\|\Psi\|_{L^2}\|\Psi'\|_{L^2}\le C\).
Hence
\[
 \sqrt\kappa\|\mathbf{1}_{\{|y|\le2r_*\}}\Psi\|_{L^2}
 \le C\min\{r_*^{1/2},\kappa^{-1/2}\}\le C r_*^{1/4}\kappa^{-1/4}.
\]

For \(s\le r_*^{-1}\) we have \(s|b'|\le4\) on the cutoff support.
Since \(n|C_j|\le CM_j\), the \(L^2\) norm of this part of the source
is at most \(Cr_*^{1/2}M_j\|v\|_{L^2_sL^\infty_y}\).
The kernel has modulus at most one and \(\sqrt\kappa\|\varphi\|_{L^2}\le1\),
so the pairing contributes at most \(C\Delta t\,r_*^{1/2}M_j Z_\ell(J')\).

For the remaining times put \(F_{\mathrm{loc}}=\mathbf{1}_{\{s>r_*^{-1}\}}\chi_{\le r_*}F\),
with \(F\) as in Step~3. For \(s>r_*^{-1}\) and \(|y|\le 2r_*\),
we have \(|y|^{1/2}+\langle s\rangle^{-1/2}\le3r_*^{1/2}\), so
\eqref{app:phase-profile}--\eqref{app:sharp-W} give \(|C_j|\le CM_j\min\{\sqrt{r_*},1/n\}\).
Thus \(\|\chi_{\le r_*}'\|_{L^2_y}\le Cr_*^{-1/2}\) gives
\(\|\mathbf{1}_{\{s>r_*^{-1}\}}\chi_{\le r_*}'C_jv\|_{L^2}\le CM_j\|v\|_{L^2_sL^\infty_y}\).
Differentiating the other three factors \(C_j\), \(v\) and the phase
in \(F\), and using \eqref{mix:modal-profile}--\eqref{mix:modal-velocity}, we find
\begin{align*}
 \|F_{\mathrm{loc}}\|_{L^2}&\le C M_j r_*^{1/2}\lambda^{-1/2}Z_\ell(J'),\\
 \|F_{\mathrm{loc}}'\|_{L^2}
 &\le C M_j Z_\ell(J')
       +\|C_j'\|_{L^\infty_s L^2_y}\|v\|_{L^2_sL^\infty_y}
       +C(M_j/n)\big(\|v'\|_{L^2}+\kappa\nu^{1/3}\Delta t\|v\|_{L^2}\big)\\
 &\le C M_j Z_\ell(J')\big(1+\sqrt\lambda/n+\kappa/(n\sqrt\lambda)\big).
\end{align*}
Here \eqref{phase:full-derivative} controls the full mean phase derivative in \(C_j'\),
while \(k[H'(s)-H'(s_0)]=O(\kappa\nu^{1/3}\Delta t)\).
Since \(js=(kt-\ell s)-k(t-s)\), integration by parts for \(|kt-\ell s|>\varepsilon\) gives
\[
 \int_I(-ijs b')e^{-i(kt-\ell s)b}F_{\mathrm{loc}}\Psi\,\dd y
 =-\left(1-\frac{k(t-s)}{kt-\ell s}\right)
    \int_I e^{-i(kt-\ell s)b}(F_{\mathrm{loc}}'\Psi+F_{\mathrm{loc}}\Psi')\,\dd y .
\]
The boundary terms vanish by the trace conditions. For fixed \(y\),
\(e^{-iktb}\) and \(e^{i\ell sb}\) act isometrically on \(L^2(J')\).
Schur's test bounds the operator with kernel
\(\mathbf{1}_{\{s<t,\ |kt-\ell s|>\varepsilon\}}\) by \(\Delta t\), the common bound on its row and column integrals.
Denote the operator in \eqref{mix:passive-ibp} by \(\mathcal T_\varepsilon\).
With \(Mf(t)=(t-s_0)f(t)\), we have
\[
 \int_{\substack{s<t\\|kt-\ell s|>\varepsilon}}
       \frac{k(t-s)}{kt-\ell s} f(s)\,\dd s
 =k[M,\mathcal T_\varepsilon]f(t).
\]
Since \(\|M\|_{2\to2}\le\Delta t\), \eqref{mix:passive-ibp} gives
\[
 \|k[M,\mathcal T_\varepsilon]\|_{2\to2}
 \le2\kappa\Delta t\|\mathcal T_\varepsilon\|_{2\to2}
 \le C\Delta t\sqrt{\kappa/\lambda}\log(2+\lambda).
\]
For fixed \(\varepsilon>0\) the kernels are bounded, so Fubini's theorem applies.
At each \(y\) apply the time operators to \(e^{i\ell sb}F_{\mathrm{loc}}'\)
and \(e^{i\ell sb}F_{\mathrm{loc}}\), then multiply by \(e^{-iktb}\Psi\)
and \(e^{-iktb}\Psi'\), respectively. The bounds are uniform in \(y,\varepsilon\).
Taking absolute values after integration in \(s\) preserves cancellation
across \(kt=\ell s\). Cauchy--Schwarz in \(t,y\) bounds this part of the pairing by
\[
 C\Delta t\big(1+\sqrt{\kappa/\lambda}\log(2+\lambda)\big)
 \sqrt\kappa\left(\|F_{\mathrm{loc}}'\|_{L^2}\|\mathbf{1}_{\{|y|\le2r_*\}}\Psi\|_{L^2}
                         +\|F_{\mathrm{loc}}\|_{L^2}\|\Psi'\|_{L^2}\right).
\]
Since \(|\kappa-\lambda|\le n\), \(\max\{\kappa/\lambda,\lambda/\kappa\}\le2n\). Hence
\[
 \kappa^{-1/4}\big(1+\sqrt\lambda/n+\kappa/(n\sqrt\lambda)\big)
 =\kappa^{-1/4}+\frac{\lambda^{1/4}}n
  \big((\lambda/\kappa)^{1/4}+(\kappa/\lambda)^{3/4}\big)
 \le C\lambda^{1/4}.
\]
The contribution from \(s>r_*^{-1}\) is at most
\(C\Delta t\,r_*^{1/4}M_j Z_\ell(J')
(1+\sqrt{\kappa/\lambda}\log(2+\lambda))(\lambda^{1/4}+\sqrt{\kappa/\lambda})\).
The last two factors have product at most \(Cn\lambda^{1/4}\log(2+\lambda)\)
since \(\kappa/\lambda\le2n\). Using \(n\Delta t=S n^{1/3}\rho^{1/8}\lambda^{-1/3}\)
and \(\sup_{\lambda\ge1}\lambda^{-1/12}\log(2+\lambda)<\infty\), we conclude
\[
 \sqrt\kappa\left|\int_{J'}\langle\chi_{\le r_*}h_\varepsilon,\varphi\rangle\,\dd t\right|
 \le C r_*^{1/4} M_j S n^{1/3}\rho^{1/8} Z_\ell(J').
\]

\emph{Step 7. Removal of the two cutoffs.}
To identify the limit in Step~6 we return to \eqref{mix:passive}
before integration by parts in \(y\). The time kernel now has modulus at most one.
For \(k\ne0\) the strip \(|kt-\ell s|\le\varepsilon\) has sections of
length at most \(2\varepsilon/\lambda\) in \(s\) and \(2\varepsilon/\kappa\) in \(t\).
Schur's test at fixed \(y\) gives
\[
 \|h-h_\varepsilon\|_{L^2(J'\times I)}
 \le \frac{2\varepsilon}{\sqrt{\kappa\lambda}}\,
       \|jsb'\theta_{\ell,j}C_jv\|_{L^2(J'\times I)} .
\]
The Gaussian gives \(s|y|^{2/3}g_j\le C(\nu n^2)^{-1/3}\). For the
short-time estimate we also have \(s\le2R=2\nu^{-1/3}\rho\).
Since \(b'=-2y\), \(|C_j|=g_j|\widetilde w_j|\) and \(n\|\widetilde w_j\|_{L^\infty}\le CM_j\),
both choices of \(\rho\) give
\[
 |jsb'C_j|\le C\nu^{-1/3}|y|^{1/3}\min\{\rho,n^{-2/3}\}M_j
 \le C\nu^{-1/3}\rho\,n^{-1}E_j^L .
\]
By \eqref{mix:modal-velocity}, \(\|v\|_{L^2(J\times I)}\le\lambda^{-1/2}Z_\ell(J)\).
Using \(\|B_k^{-1/2}\|_{2\to2}\le\kappa^{-1}\) and summing squares over \(J'\), we find
\[
 \sqrt\kappa\|B_k^{-1/2}(h-h_\varepsilon)\|_{L^2(J\times I)}
 \le \frac{C\varepsilon\nu^{-1/3}\rho}{n\kappa\lambda}\,E_j^L Z_\ell(J).
\]
For \(r_*=1\), the supremum of the pairing error over the unit ball
in Step~6 is precisely the norm on the left restricted to \(J'\).
The same estimate with \(Z_\ell(J')\) thus allows us to let
\(\varepsilon\downarrow0\) on each \(J'\), giving
\[
 \sqrt\kappa\|B_k^{-1/2}h\|_{L^2(J'\times I)}
 \le C M_j S n^{1/3}\rho^{1/8} Z_\ell(J').
\]
For the joint limit in Section~\ref{sec:early}, write
\begin{align*}
 h-(1-\chi_{\le r_*})h_\varepsilon
  &=(h-h_\varepsilon)+\chi_{\le r_*}h_\varepsilon\\
  &=\chi_{\le r_*}h+(1-\chi_{\le r_*})(h-h_\varepsilon).
\end{align*}
For the velocity, the first decomposition avoids any need for a uniform
\(H^{-1}\) multiplier bound on \(\chi_{\le r_*}\). Taking the supremum
over the tests in Step~6 on each \(J'\), summing squares and using
\(n^{1/3}M_j\le n^{-2/3}E_j^L\), we obtain
\[
 \sqrt\kappa\|B_k^{-1/2}\big[h-(1-\chi_{\le r_*})h_\varepsilon\big]\|_{L^2(J\times I)}
 \le C\nu^{-1/3}E_j^L Z_\ell(J)
 \left(\frac{r_*^{1/4}\rho^{1/8}}{n^{2/3}}
             +\frac{\varepsilon\rho}{n\kappa\lambda}\right).
\]

This also holds on \(J'\) with \(Z_\ell(J')\). For \(k=0\) we set
\(h_\varepsilon=h\), since \(E_0\) contains no velocity term.
For the remaining norms we use the second decomposition. Steps~3 and~5 give
\(r_*^{1/6}\) for the spatial tail. For \(k\ne0\), Cauchy--Schwarz at fixed \(t\) and Schur's test give
\[
 \|h-h_\varepsilon\|_{L^\infty_{J'}L^2}+\|h-h_\varepsilon\|_{L^2(J'\times I)}
 \le C\left(\sqrt{\frac{\varepsilon}{\lambda}}+
             \frac{\varepsilon}{\sqrt{\kappa\lambda}}\right)
 \frac{\nu^{-1/3}\rho}{n\sqrt\lambda}\,E_j^L Z_\ell(J').
\]
In the range \(\kappa\le\lambda+n\lesssim\nu^{-1/5}\) we have
\(d_k+s_k+\sqrt\nu\,\kappa\le C\), which controls the undifferentiated terms.
The strip is independent of \(y\). There differentiation of
\(e^{-i(kt-\ell s)b}\) gives a factor of modulus at most \(2\varepsilon\),
and \(|b'\chi_{\le r_*}'|\le C\) uniformly in \(r_*\).
Applying Step~5 with \(\gamma=1-\chi_{\le r_*}\), then Schur's test
to the spatial norm, gives, for \(0<\varepsilon\le1\),
\[
 \sqrt\nu\|\partial_y[(1-\chi_{\le r_*})(h-h_\varepsilon)]\|_{L^2(J'\times I)}
 \le C\frac{\varepsilon\sqrt\nu\,T}{\sqrt{\kappa\lambda}}M_j(n+\sqrt\lambda)Z_\ell(J')
 \le C\varepsilon\rho^{1/8}S n^{1/3} M_j Z_\ell(J').
\]
For the last inequality, \(n\le2\nu^{-1/9}\), \(\lambda\le4\nu^{-1/5}\)
and \(\rho\ge\nu^{1/3}\) imply
\(\sqrt\nu\,T(n+\sqrt\lambda)\lesssim\nu^{3/50-1/9}\le\nu^{-7/24}\le\rho^{1/8}S n^{1/3}\).
At \(k=0\) only the spatial tail occurs. For \(k\ne0\) the velocity
bound fits the same estimate since \(r_*^{1/4}\le r_*^{1/6}\) and
\(n^{-2/3}\le n^{-7/12}\). Combining the bounds yields
\[
 E_k\big(h-(1-\chi_{\le r_*})h_\varepsilon;J'\big)
 \le C(r_*^{1/6}+\sqrt\varepsilon)\nu^{-1/3}\rho^{1/16}n^{-7/12}E_j^L Z_\ell(J').
\]

On \(J'=[s_0,s_1]\) let
\(f(s)=e^{i\ell sb+ikH(s)}\theta_{\ell,j}(s)(-ijsb')C_j(s)v(s)\)
and set \(f=0\) off \(J'\). For fixed modes, Step~2 gives
\(f\in L^2(\R;H_0^1)\) and \(e^{ikU_1(t)}h(t)=\int_{s_0}^t f(s)\,\dd s\).
For \(k\ne0\), intersecting the strip with \(s\le t\) gives, for \(t\in J'\),
\[
 e^{ikU_1(t)}(h-h_\varepsilon)(t)
 =\int_{\min\{t,kt/\ell-\varepsilon/\lambda\}}^{\min\{t,kt/\ell+\varepsilon/\lambda\}}
      f(s)\,\dd s .
\]
The primitive of \(f\) is locally absolutely continuous with values
in \(H_0^1\). Both endpoints are continuous and piecewise affine with
slopes \(1\) or \(k/\ell\ne0\). On the latter pieces the change of variables gives
\[
 \int_{J'}\|f(kt/\ell\pm\varepsilon/\lambda)\|_{H_0^1}^2\,\dd t
 \le(\lambda/\kappa)\|f\|_{L^2(\R;H_0^1)}^2 .
\]
The chain rule gives \(h_\varepsilon\in H^1(J';H_0^1)\), with no
atoms at the switching points since the traces agree. The minima select
different branches precisely when \(|t-kt/\ell|=nt/\lambda<\varepsilon/\lambda\),
up to null sets. Subtracting \(f(kt/\ell)\) in both moving endpoint
terms gives
\begin{align*}
 \partial_t[e^{ikU_1}(h-h_\varepsilon)]
 &=\mathbf{1}_{\{nt<\varepsilon\}}\big[f(t)-(k/\ell)f(kt/\ell)\big]\\
 &\quad+\frac{k}{\ell}\sum_{\pm}(\pm1)\mathbf{1}_{\{kt/\ell\pm\varepsilon/\lambda<t\}}
       \big[f(kt/\ell\pm\varepsilon/\lambda)-f(kt/\ell)\big].
\end{align*}
The \(L^2(J'\times I)\) norm of the first line is bounded by
\[
 \|f\|_{L^2((0,\varepsilon/n)\times I)}
 +\sqrt{\kappa/\lambda}\,
   \|\mathbf{1}_{\{|s|<\kappa\varepsilon/(\lambda n)\}}f\|_{L^2(\R\times I)},
\]
which tends to zero by absolute continuity of the integral. The second line has norm at most
\(\sqrt{\kappa/\lambda}\sum_\pm\|f(\cdot\pm\varepsilon/\lambda)-f\|_{L^2(\R\times I)}\),
which tends to zero for fixed \(f\) by continuity of translations.
This includes \(k/\ell<0\) and requires no time derivative of \(\theta_{\ell,j}\).

For the interior left traces, suppose \(k\ne0\). If \(s\in J_i\) and
\(|kt_i-\ell s|\le\varepsilon\), then \(ni\Delta t\le nt_i\le\varepsilon+\lambda\Delta t\)
since \(t_i=\inf J+i\Delta t\) and \(jt_i=kt_i-\ell s-\ell(t_i-s)\). Thus
\[
 \sum_i\big|\{s\in J_i:|kt_i-\ell s|\le\varepsilon\}\big|
 \le \frac{\varepsilon+\lambda\Delta t}{n\Delta t}
       \min\{\Delta t,2\varepsilon/\lambda\}\le 3\varepsilon/n .
\]
Cauchy--Schwarz on these disjoint time sections gives
\[
 \sum_i\|h(t_i^-)-h_\varepsilon(t_i^-)\|_{L^2}
 \le (3\varepsilon/n)^{1/2}\|jsb'\theta_{\ell,j} C_jv\|_{L^2(J\times I)}
 \le \frac{C\sqrt\varepsilon\,\nu^{-1/3}\rho}{n^{3/2}\sqrt\lambda}\,E_j^L Z_\ell(J).
\]
The second decomposition and Step~4 now give, including \(k=0\),
\[
 \sum_i\|h(t_i^-)-(1-\chi_{\le r_*})h_\varepsilon(t_i^-)\|_{L^2}
 \le C\nu^{-1/3} E_j^L Z_\ell(J)
 \left(r_*^{1/384}\rho^{1/16}n^{-13/24}
       +\frac{\sqrt\varepsilon\,\rho}{n^{3/2}\sqrt\lambda}\right).
\]
The sum involves only interior partition points. On the last interval
\(J'=[s_0,s_1]\), \(s_1=\sup J\), continuity up to \(s_1\) and the local
\(E_k\) bound give
\[
 \|h(s_1^-)-(1-\chi_{\le r_*})h_\varepsilon(s_1^-)\|_{L^2}
 \le C(r_*^{1/6}+\sqrt\varepsilon) S\rho^{1/16}n^{-7/12}E_j^L Z_\ell(J').
\]
This bound holds for every \(0<s_1-s_0\le\Delta t\), independently
of the relative sizes of \(r_*\) and \(\varepsilon\).

\emph{Step 8. Recovery of the viscous solution.}
Let \(p\) extend from the interior of each \(J'=[s_0,s_1]\) to a function
in \(H^1(J';H_0^1)\) with \(p(s_0^+)=0\). Take traces from within \(J'\)
for the local norms. Globally take right traces except at \(\sup J\),
where we use the left trace. In distributions on \(\operatorname{int}J\),
\[
 \partial_t p=\sum_{J'}\mathbf{1}_{\operatorname{int}J'}\partial_t(p|_{J'})
                   -\sum_i p(t_i^-)\delta_{t_i}.
\]
Let \(w^0\) solve the equation with operator \(\partial_t+L_{U,k}\),
zero initial value at \(\inf J\) and source
\[
 -\nu B_kp-ikb''B_k^{-1}p-ikA''B_k^{-1}p
 \quad (k\ne0),\qquad
 \partial_y(\nu p')\quad(k=0).
\]
For \(k\ne0\), the form operator of Section~\ref{sec:form} gives \(B_kp\in L^2(J;H^{-1})\).
For each \(i\), let \(q_i\) solve the homogeneous equation from \(t_i\)
with datum \(p(t_i^-)\), and extend it by zero to earlier times. Set
\[
 w^b[p](t)=p(t)+w^0(t)+\sum_{t_i\le t}q_i(t).
\]
At each interior \(t_i\) we have \([p]_{t_i}=-p(t_i^-)\) and
\([q_i]_{t_i}=p(t_i^-)\), with brackets denoting right minus left traces.
The atoms cancel for each pair of modes, even when several pairs
have the same partition point. At \(\sup J\) we retain the left trace
without further correction. The source of \(w^0\) cancels the diffusion
and curvature terms acting on \(p\). Hence
\[
 (\partial_t+L_{U,k})w^b[p]
 =\sum_{J'}\mathbf{1}_{\operatorname{int}J'}(\partial_t+ikU)(p|_{J'}),
 \qquad w^b[p](\inf J)=0 .
\]
This identity includes \(k=0\). In particular \(w^b[p]\in L^2(J;H_0^1)
\cap H^1(J;H^{-1})\subset C(J;L^2)\). For \(p=h\), the transport
equation of Step~2 and uniqueness identify \(w^b[h]\) with the response
to \(-ijt b'\theta_{\ell,j}vw_j^L\) on all of \(J\).

For \(k\ne0\), write \(-\nu B_kp=ik(i\nu k p)+\partial_y(\nu p')\).
Since \(b''=-2\), \(b''B_k^{-1}p\in H_0^1\). Use the \(F^+\) norm in
\eqref{lin:space-time-bound} for this term and the \(G\) norm for the
term involving \(A''\). With \(L^2=L^2(J\times I)\),
\begin{align*}
 \nu\kappa^2d_k^{-1}\|p\|_{L^2}+\sqrt\nu\|p'\|_{L^2}
 &\le C\sqrt\nu\|(\partial_y,k)p\|_{L^2},\\
 \kappa^{-1/2}\|(\partial_y,k)(ikb'' B_k^{-1}p)\|_{L^2}
 &=2\sqrt\kappa\|B_k^{-1/2}p\|_{L^2},\\
 d_k^{-1}\|ikA'' B_k^{-1}p\|_{L^2}
 &\le C\frac{\nu^{1/3}}{d_k\sqrt\kappa}\sqrt\kappa\|B_k^{-1/2}p\|_{L^2} .
\end{align*}
Here \(\|A''\|_{L^\infty}\le C\nu^{1/3}\),
\(\kappa\|B_k^{-1}p\|_{L^2}\le\|B_k^{-1/2}p\|_{L^2}\) and
\(d_k\ge\max\{\sqrt\nu\,\kappa,(\nu\kappa)^{1/4}\}\), so
\(\nu^{1/3}/(d_k\sqrt\kappa)\le\nu^{1/12}\). For \(k=0\),
\eqref{lin:heat0} bounds \(E_0(w^0;J)\) by \(C\sqrt\nu\|p'\|_{L^2}\).

The squared space--time norms in \(E_k(p;J)\) are additive over \(J'\),
and the \(\ell^2\) norm of the local suprema bounds the global supremum.
Since the \(q_i\) overlap in time, we sum their norms in \(\ell^1\).
Applying Corollary~\ref{loc:evolving} to \(w^0\) on \(J\) and each
\(q_i\) on \([t_i,\sup J]\) before extension by zero gives
\[
 E_k(w^b[p];J)\le C\left(\Big(\sum_{J'}E_k(p;J')^2\Big)^{1/2}
                    +\sum_i\|p(t_i^-)\|_{L^2}\right).
\]
Set \(p=h\). Since \(\chi_{\le1}=1\) on \(I\), the local \(E_k\) estimate
in Step~7 with \(r_*=\varepsilon=1\) bounds \(E_k(h;J')\).
We sum its square using \(\sum_{J'}Z_\ell(J')^2=Z_\ell(J)^2\)
and use \eqref{mix:passive-time} for the absolute sum of the left traces.
It follows that
\[
 E_k(w^b[h];J)
 \le C S\rho^{1/16} E_j^L Z_\ell(J)
          \big(n^{-7/12}+n^{-13/24}\big).
\]
Since \(7/12>13/24\), adding the first two responses in Step~2 proves
\eqref{mix:pair}. Step~1 now gives \eqref{mix:reaction-result}.
It remains to control the errors as the spatial cutoff and the strip
\(|kt-\ell s|\le\varepsilon\) shrink independently.

Fix \(0<r_*,\varepsilon\le1\). For \(1\le|\ell|\le4\nu^{-1/5}\) and \(1\le|j|\le N\), put
\(p_{\ell,j}=(1-\chi_{\le r_*})h_\varepsilon-h\), with \(h_\varepsilon=h\)
at \(k=0\). Restrict all subsequent sums over \(\ell+j=k\) to these
pairs. The other pairs are unchanged. The difference of the truncated and
full responses is \(z=\sum_k z_ke^{ikx}\), with \(z_k=\sum_{\ell+j=k}w^b[p_{\ell,j}]\).
Since \(\chi_{\le r_*}\) commutes with \(\partial_t+ikU\), cancellation of the
jumps gives on each \(J'\), with \(f\) defined there as in Step~7,
\[
 e^{ikU_1}(\partial_t+L_{U,k})w^b[p_{\ell,j}]
 =-\chi_{\le r_*}f-(1-\chi_{\le r_*})\partial_t[e^{ikU_1}(h-h_\varepsilon)] .
\]
On \(|y|\le2r_*\) we use \(\min\{\rho,n^{-2/3}\}\le\rho^{1/2}n^{-1/3}\)
in Step~7. Bounding \(v\) in \(L^2_{J'}L^2\) or \(L^2_{J'}L^\infty\) by
\eqref{mix:modal-velocity} and using
\(\|\mathbf{1}_{\{|y|\le2r_*\}}|y|^{1/3}\|_{L^2}\le Cr_*^{5/6}\), we get
\[
 \|\chi_{\le r_*}f\|_{L^2(J'\times I)}
 \le C\nu^{-1/3}\rho^{1/2}n^{-4/3}E_j^L Z_\ell(J')
       \min\{r_*^{1/3}\lambda^{-1/2},r_*^{5/6}\}.
\]
Taking \(r_*=1\) bounds \(f\) itself. The second source term is zero for
\(k=0\). Otherwise its norm is at most \(C(1+\sqrt{\kappa/\lambda})\|f\|_{L^2(J'\times I)}\)
by Step~7, and tends to zero for fixed \(f\), uniformly in \(r_*\).
Since \(\kappa\le2n\lambda\), summing squares over \(J'\) gives
\[
 \|(\partial_t+L_{U,k})w^b[p_{\ell,j}]\|_{L^2(J\times I)}
 \le C\nu^{-1/3}\rho^{1/2}n^{-5/6}E_j^L Z_\ell(J).
\]
Step~1 with \(\beta=4/3\) bounds the spatial error by a multiple of
\(r_*^{5/6}\), uniformly in \(\varepsilon\). For the second term take
\(\beta=5/6\). At fixed \(\nu\) the finitely many mode pairs and subintervals
are independent of both cutoffs, and the translation errors tend to zero
uniformly in \(r_*\). Thus for fixed inputs and multipliers, with either weight,
\[
 \Big\|\Big(\langle\delta k\rangle^\mu
 \|(\partial_t+L_{U,k})z_k\|_{L^2(J\times I)}\Big)_k\Big\|_{\ell^q}
 \longrightarrow0\qquad(r_*,\varepsilon\downarrow0).
\]
Parseval and \(\ell^q\subset\ell^2\) give strong convergence in \(L^2(J\times\Omega)\).

For the energy bound, sum squares in Step~7 using
\(\sum_{J'}Z_\ell(J')^2=Z_\ell(J)^2\), then add the left traces in
\(\ell^1\). Since \(7/12>13/24\), \(1/6>1/384\) and \(\rho^{15/16}/\sqrt\lambda\le1\),
the estimate for \(w^b[p]\) gives
\[
 E_k(z_k;J)+\sum_{\ell+j=k}\sum_i\|p_{\ell,j}(t_i(\ell,j)^-)\|_{L^2}
 \le C\nu^{-1/3}\rho^{1/16}(r_*^{1/384}+\sqrt\varepsilon)
       \sum_{1\le |j|\le N}|j|^{-13/24}E_j^L Z_{k-j}(J).
\]
Before adding the homogeneous corrections, the total variation of the
jump measure at \(k\) is
\[
 \sum_{\tau}\Big\|\sum_{\substack{\ell+j=k,\ i\\t_i(\ell,j)=\tau}}
          p_{\ell,j}(\tau^-)\Big\|_{L^2}
 \le \sum_{\ell+j=k}\sum_i\|p_{\ell,j}(t_i(\ell,j)^-)\|_{L^2},
\]
where \(\tau\) ranges over the distinct interior partition points at \(k\).
The homogeneous corrections cancel the atoms at each \(\tau\).
At \(\sup J\) there is no jump. The local \(E_k\) estimate in Step~7
controls the terminal left trace. Step~1 with \(\beta=13/24\) gives,
for \((q,\mu)=(2,1),(6/5,1/2)\),
\begin{align*}
 &\|z\|_{X_q(J)}
 +\Big\|\Big(\langle\delta k\rangle^\mu
      \sum_{\ell+j=k}\sum_i\|p_{\ell,j}(t_i(\ell,j)^-)\|_{L^2}\Big)_k\Big\|_{\ell^q}\\
 &\quad\le C\nu^{-1/3}\rho^{1/16}(r_*^{1/384}+\sqrt\varepsilon)
 \|\omega_{\ne}^{(0)}\|_{H^3}
 \|(\langle\delta\ell\rangle^\mu Z_\ell(J))_\ell\|_{\ell^q}.
\end{align*}
Here the absolute sum in time precedes the frequency norm.
The \(X_q\) bound is uniform on bounded sets of inputs at fixed \(\nu\).
Convergence of the source uses continuity of translations for each
fixed \(f\) in Step~7. For fixed inputs and multipliers, Step~1 gives
\[
 \|\partial_t z\|_{L^2_JH^{-1}}
 \le C\big(\|(\partial_t+L_U)z\|_{L^2_JL^2}
        +\nu\|\nabla z\|_{L^2_JL^2}+\|z\|_{L^2_JL^2}\big)\longrightarrow0 .
\]

Truncating to \(|\ell|\le K\) preserves the mean for \(K\ge N\)
and leaves \(z\) and its source unchanged for \(K\ge4\nu^{-1/5}\).
In the latter range the omitted part of \(w+z\) comes entirely from
\(w\). By \eqref{mix:reaction-result} its \(X_q(J)\) norm is bounded by
\(C\nu^{-1/3}\rho^{1/16}\|\omega_{\ne}^{(0)}\|_{H^3}
 \|(\langle\delta\ell\rangle^\mu Z_\ell(J))_{|\ell|>K}\|_{\ell^q}\),
which tends to zero at fixed \(\nu\) and input, uniformly in both cutoffs.
\end{proof}

\section{Proof of Proposition~\texorpdfstring{\ref{prop:difference}}{B}}\label{sec:proof}

Let \(\omega^K\) be as in Lemma~\ref{en:solution}, with \(K\ge2N\)
and compatible data satisfying \eqref{main:data}. Since \(A,W\) are independent of \(x\),
subtracting the heat equation for \(W\) gives
\[
 (\partial_t+L_U)\omega_{\mathrm{ob}}
 =-P_{\le K}\nabla\cdot(u_{\mathrm{ob}}\omega_{\mathrm{ob}}),
 \qquad \omega_{\mathrm{ob}}(0)=P_{\le K}\omega_{\ne}^{(0)}.
\]
The projection \(P_{\le K}\) commutes with derivatives and is orthogonal for the inner product
\(\langle g,h\rangle_*=\langle g,h\rangle+\delta^2\langle\partial_xg,\partial_xh\rangle\).
If \(f\in H^{-1}\) and \(q=P_{\le K}q\in H_0^1\), then
\((1-\delta^2\partial_x^2)q\in H_0^1\) has the same Fourier support as \(q\).
Thus \(\langle P_{\le K}f,q\rangle_*=\langle f,q\rangle_*:=
\langle f,(1-\delta^2\partial_x^2)q\rangle\) and
\(\langle\nabla\cdot F,q\rangle_*=-\langle F,\nabla q\rangle_*\)
for \(F,\partial_xF\in L^2\), with no trace condition on \(F\).
We assume \(\omega_{\ne}^{(0)}\ne0\), since otherwise \(\omega^K=W\)
by uniqueness. Recall that \(L=1+|\log\nu|\).

\subsection{The error up to time \texorpdfstring{\(S=\nu^{-1/3}\)}{S}}\label{sec:early}

Transport by \(u_L\) cancels in the \(L^2\) energy of \(\omega_e\).
For \(u_e\cdot\nabla\omega_L\), we use \eqref{mix:reaction-result}
to subtract the response to the low nonzero modes of \(u_e\).

\begin{proposition}\label{early:energy}
The projected solution satisfies
\begin{equation}\label{early:goal}
 \sup_{0\le t\le S}\|\omega_e(t)\|_*+\sqrt\nu\|\nabla \omega_e\|_{L^2(0,S;*)}
 \le C\nu^{1/3}L^{3/2}\|\omega_{\ne}^{(0)}\|_{H^3}.
\end{equation}
\end{proposition}
\begin{proof}
Set \(q^\Theta(t,x,y)=q(t,x+\Theta(t),y)\), where
\(\Theta(0)=0\) and \(\dot\Theta=u_{e,0}^1(t,0)\).
The identity \((u_{e,0}^1)'=w_0^e\) and the zero-flux condition imply
\(\|u_{e,0}^1\|_{H^1}\le C\|w_0^e\|_{L^2}\). Thus \(\dot\Theta\) is continuous
by Lemma~\ref{en:solution}. We substitute \(\omega_{\mathrm{ob}}=\omega_L+\omega_e\)
before translating, so that
\(((\partial_t+L_U)\omega_L)^\Theta=(\partial_t+L_U-\dot\Theta\partial_x)\omega_L^\Theta\).
The translation subtracts \(u_{e,0}^1(t,0)\) from the mean velocity advecting \(\omega_e\).
Since \(K\ge2N\), \(P_{\le K}\mathcal R=\mathcal R\).
Omitting the superscript \(\Theta\) on the translated fields, we obtain
\begin{equation}\label{early:eq}
 (\partial_t+L_U)\omega_e=-\mathcal R+P_{\le K}\big[-u_L\cdot\nabla \omega_e-u_e\cdot\nabla \omega_L
                    +\mathcal B(\omega_e,\omega_e)\big] .
\end{equation}
By \eqref{phase:residual-identity},
\(\mathcal R=\partial_yF^2+F^0+F^++u_L\cdot\nabla\omega_L\).
Only \(u_L\cdot\nabla\omega_L\) contributes to the mean.

For \(0\le s\le S\) define
\[
 Z=Z(s)=\nu^{1/3}L^{3/2}\|\omega_{\ne}^{(0)}\|_{H^3}+\sup_{0\le t\le s}\|\omega_e(t)\|_*
                +\sqrt\nu\|\nabla\omega_e\|_{L^2(0,s;*)}.
\]
The initial error and the residual satisfy
\begin{equation}\label{early:known}
 \|\omega_e(0)\|_*+\nu^{-1/2}\|F^2\|_{L^2(0,s;*)}
     +\|\mathcal R-\partial_yF^2\|_{L^1(0,s;*)}\le C\nu^{1/3}L^{3/2}\|\omega_{\ne}^{(0)}\|_{H^3} .
\end{equation}
Indeed, \(\omega_e(0)=P_{\le K}P_{>N}\omega^{(0)}\), so Parseval's identity
and \(\delta N\le1\) give
\(\|\omega_e(0)\|_*\le (N^{-3}+\delta N^{-2})\|\partial_x^3\omega_{\ne}^{(0)}\|_{L^2}
\le 2\nu^{1/3}\|\omega_{\ne}^{(0)}\|_{H^3}\).
As \(\langle\delta k\rangle\le\sqrt5\) on \(|k|\le2N\),
\eqref{app:initial-residual} and Lemma~\ref{prod:p-self-all} bound the two source terms by
\(C(\nu^{1/3}+\|\omega_{\ne}^{(0)}\|_{H^3})L^{3/2}\|\omega_{\ne}^{(0)}\|_{H^3}\),
which gives \eqref{early:known} by \eqref{main:data}.

By continuity of the finitely many modes in \(L^2\) and absolute continuity of the
dissipation integral, \(Z\) is continuous. For \(M>1\) independent of \(K,\nu\), assume
\[
 Z(s)\le M\nu^{1/3}L^{3/2}\|\omega_{\ne}^{(0)}\|_{H^3}\le M\epsilon_1\nu^{2/3}L^{3/2}.
\]

\emph{Step 1. The quadratic flux.}
Up to \(T_0=\nu^{-1/6}\) the energy estimate suffices.
For \(R=2^pT_0<s\), \(p=0,1,\ldots\), let \(J=[R,2R]\cap[0,s]\) and set
\[
 \rho=R/S,\qquad P_J=P_{\le K}P_{\le R+N},\qquad X=\|P_J \omega_e\|_{X_2(J)}.
\]
The projection \(P_J\) retains every output \(|\ell+j|\le K\) with
\(|\ell|\le R\) and \(|j|\le N\), but also admits contributions from \(|\ell|>R\).
For the full quadratic flux, put
\(\mathcal V(t)^2=\sum_{\ell\ne0}\langle\delta\ell\rangle^2
\mathcal V_\ell(t)^2\), with \(\mathcal V_\ell\) as in
Lemma~\ref{mix:reaction}.
Elliptic inversion gives
\(\sqrt{|\ell|}\|u_{e,\ell}(t)\|_{L^2}\le|\ell|^{-1/2}\|w_\ell^e(t)\|_{L^2}\),
so \(\mathcal V(t)\le Z\). We claim that
\begin{equation}\label{early:rough-flux}
 \|(P_{\ne}u_e)\omega_e\|_*\le C\delta^{-1/4}\mathcal V(t)^{1/2}Z^{3/2}.
\end{equation}
Apply the convolution bound in Lemma~\ref{quad:quadratic} with
\(\beta=1/4\) and \(q=h=\omega_e\). For the velocity factor, interpolation
as in that lemma and Cauchy--Schwarz give
\[
 \sum_{\ell\ne0}\langle\delta\ell\rangle^2|\ell|^{1/2}
                \|u_{e,\ell}(t)\|_{L^\infty}^2
 \le C\sum_{\ell\ne0}\langle\delta\ell\rangle^2
 \mathcal V_\ell(t)\|w_\ell^e(t)\|_{L^2}\le C\mathcal V(t)Z .
\]
Before \(T_0\), \eqref{early:rough-flux} and \(\mathcal V\le Z\) give
\[
 \nu^{-1/2}\|(P_{\ne}u_e)\omega_e\|_{L^2(0,\min\{s,T_0\};*)}
 \le C\nu^{-1/2}\delta^{-1/4}T_0^{1/2}Z^2=C\nu^{-5/8}Z^2 .
\]
On \(J\), we use \(X\) for \(0<|\ell|\le R\) and elliptic inversion for \(|\ell|>R\), obtaining
\[
 \|\mathcal V\|_{L^2(J)}^2
 \le X^2+\int_J\sum_{|\ell|>R}\frac{\langle\delta\ell\rangle^2}{|\ell|}
                    \|w_\ell^e(t)\|_{L^2}^2\,\dd t
 \le X^2+\frac{|J|}{R}Z^2\le X^2+Z^2 .
\]
For the latter modes we sum before taking the supremum in time. By
\eqref{early:rough-flux} and \(\int_J\mathcal V\,\dd t\le R^{1/2}(X+Z)\),
\[
 \nu^{-1/2}\|(P_{\ne}u_e)\omega_e\|_{L^2(J;*)}
 \le C\nu^{-1/2}\delta^{-1/4}R^{1/4} Z^{3/2}(X+Z)^{1/2}
 = C\nu^{-5/8}\rho^{1/4} Z^{3/2}(X+Z)^{1/2}.
\]
For the mean velocity write
\(f=\mathcal B(P_0\omega_e,\omega_e)
=-(u_{e,0}^1(t,y)-u_{e,0}^1(t,0))\partial_x \omega_e\).
The coefficient is independent of \(x\), so \(f_0=0\) and \(P_Jf\)
depends only on \(P_J\omega_e\). For \(q=P_Jq\in X_2(J)\), Parseval's identity
and weighted Cauchy--Schwarz in \(y,k,t\) give
\begin{equation}\label{early:mean-test}
 \begin{aligned}
 \int_J|\langle f,q\rangle_*|\,\dd t
 &\le\Big(2\pi\sum_{0<|k|\le\min\{K,R+N\}}\langle\delta k\rangle^2
           \|\mathcal W_k^{-1}f_k\|_{L^2_J L^2}^2\Big)^{1/2}\|q\|_{X_2(J)}\\
 &\le \nu^{-1/2}ZX\,\|q\|_{X_2(J)}.
 \end{aligned}
\end{equation}
Here \(\|\mathcal W_k q_k\|_{L^2_JL^2}\le E_k(q_k;J)\). By \eqref{prod:center},
the square root in the first line is at most
\(\nu^{-1/2}\|w_0^e\|_{L^\infty_J L^2}X\le\nu^{-1/2}ZX/\sqrt{2\pi}\).
The same bound applies on every subinterval of \(J\).

\emph{Step 2. Frequency decomposition of the reaction term.}
We claim that on each \(J\), uniformly in \(R,s,K,M\),
\begin{equation}\label{early:two}
 X+\|\mathcal V\|_{L^2(J)}\le CZ .
\end{equation}
Following Wei and Zhang \cite[Section~2.2, (5.1)]{WZ2026}, we retain both
velocity components of \(u_e\) at frequencies \(0<|\ell|\le R\) in
the reaction term \(u_e\cdot\nabla\omega_L\). Let \(\omega_{\mathrm{re},J}\) solve
\[
 (\partial_t+L_U)\omega_{\mathrm{re},J}=-P_{\le K}\big((P_{\le R}P_{\ne}u_e)\cdot\nabla \omega_L\big),
 \qquad \omega_{\mathrm{re},J}(R)=0 .
\]
In Lemma~\ref{mix:reaction} take the translated velocity restricted to
\(0<|\ell|\le\min\{R,K\}\), the untranslated profile and
\(\theta_{\ell,j}=-\mathbf{1}_{\{|\ell+j|\le K\}}e^{ij\Theta(t)}\).
Each retained mode is divergence free with zero normal trace.
Its phase \(e^{i\ell\Theta(t)}\) combines with \(e^{ij\Theta(t)}\) to give
\(e^{ik\Theta(t)}\), which is one at \(k=0\). All outputs lie in the range of \(P_J\).
Here \(Z_\ell(J)\) vanishes outside the input range, whereas \(\mathcal V\)
still includes all nonzero modes. By \eqref{norm:two},
\[
 2\pi\sum_{\ell}\langle\delta\ell\rangle^2 Z_\ell(J)^2
 =2\pi\sum_{0<|\ell|\le\min\{R,K\}}\langle\delta\ell\rangle^2|\ell|
     \|B_\ell^{-1/2}(P_J \omega_e)_\ell\|_{L^2_J L^2}^2\le X^2 .
\]
Since \(J\subset[0,2R]\), \eqref{mix:reaction-result} with \(\rho=R/S\) gives
\begin{equation}\label{early:low}
 \|\omega_{\mathrm{re},J}\|_{X_2(J)}\le CS\rho^{1/16}\|\omega_{\ne}^{(0)}\|_{H^3}X,\qquad P_J\omega_{\mathrm{re},J}=\omega_{\mathrm{re},J} .
\end{equation}
Since \(P_J\) commutes with \(\partial_t+L_U\), projecting \eqref{early:eq}
and subtracting the equation for \(\omega_{\mathrm{re},J}\) gives
\[
 (\partial_t+L_U)(P_J \omega_e-\omega_{\mathrm{re},J})
 =P_J\big[-\mathcal R-\nabla\cdot(u_L \omega_e)-((P_0+P_{>R})u_e)\cdot\nabla \omega_L+\mathcal B(\omega_e,\omega_e)\big].
\]
For fixed \(K,\nu\), Lemmas~\ref{en:solution} and~\ref{app:h3-commutator}
give \(X<\infty\). Apply Corollary~\ref{loc:evolving} to the difference and
\eqref{early:low} to the response. The datum \(P_J\omega_e(R)\) and the residual
contribute at most \(CZ\) by Parseval's identity, \eqref{early:known} and
Minkowski's integral inequality in \(\ell^2\). Since
\(\langle\delta(\ell+j)\rangle\le2\langle\delta\ell\rangle\) for
\(|j|\le N\), Young's convolution inequality gives
\(\|u_L\omega_e\|_*\le2\sum_j\|u_{L,j}\|_{L^\infty}\|\omega_e\|_*\).
Restricting the output to \(|k|\le R+N\le2R\) in the first term below
and applying Lemma~\ref{mix:tail} to both components gives
\begin{align*}
 \|P_J\partial_x(u_L^1 \omega_e)\|_{L^1(J;*)}
 &\le CR |J|^{1/2}\|u_L^1\|_{\ell^1 L^2_J L^\infty}Z\le CR\|\omega_{\ne}^{(0)}\|_{H^3}Z,\\
 \nu^{-1/2}\|u_L^2 \omega_e\|_{L^2(J;*)}
 &\le C\nu^{-1/2}\|u_L^2\|_{\ell^1 L^2_J L^\infty}Z
 \le C\nu^{-1/2}\|\omega_{\ne}^{(0)}\|_{H^3}R^{-1}Z\le C\epsilon_1 Z.
\end{align*}
Here \(\nu^{-1/2}R^{-1}\le S\) since \(R\ge T_0\). For the mean velocity,
\(\|u_{e,0}^1\|_{L^\infty}\le C\|w_0^e\|_{L^2}\) and
\(\sum_j |j|\|w_j^L\|_{L^\infty_J L^2}\le\sum_{j\ne0}|j|^{-1}M_j\)
give \(\|u_{e,0}^1\partial_x\omega_L\|_{L^1(J;*)}
\le CR\|\omega_{\ne}^{(0)}\|_{H^3}Z\) by \eqref{phase:mode-sum}.
When \(|\ell|>R\), projection restricts the output to
\(R-N<|\ell+j|\le\min\{K,R+N\}\), which may include frequencies below \(R\).
We estimate the product before projecting and claim
\begin{equation}\label{early:high}
 \|(P_{>R}u_e)\cdot\nabla \omega_L\|_{L^1(J;*)}\le CR\|\omega_{\ne}^{(0)}\|_{H^3}Z .
\end{equation}
Write \(w_j^L=e^{ij\Theta-ijtb}C_j\) with the original amplitude \(C_j=\widetilde g_j\widetilde w_j\).
Since \(|tb'|\le4R\) and \(|\widetilde g_j|\le1\), \eqref{mix:modal-profile} gives
\(|j|\|w_j^L\|_{L^2}+\|C_j'\|_{L^2}+R^{-1}\|jtb'w_j^L\|_{L^\infty}\le CM_j\).
For \(|\ell|>R\) we have, irrespective of the output frequency,
\begin{align*}
 \|ij u_{e,\ell}^1 w_j^L+u_{e,\ell}^2(w_j^L)'\|_{L^2}
 &\le \|u_{e,\ell}\|_{L^\infty}\big(|j|\|w_j^L\|_{L^2}+\|C_j'\|_{L^2}\big)
       +\|u_{e,\ell}^2\|_{L^2}\|jtb'w_j^L\|_{L^\infty}\\
 &\le CM_j\big(|\ell|^{-1/2}+R/|\ell|\big)\|w_\ell^e\|_{L^2} .
\end{align*}
Indeed, interpolation as in Lemma~\ref{quad:quadratic} gives
\(\|u_{e,\ell}\|_{L^\infty}\le C|\ell|^{-1/2}\|w_\ell^e\|_{L^2}\),
and \(R/|\ell|\le1\) in the term containing the phase derivative.
By \(\langle\delta k\rangle\le2\langle\delta\ell\rangle\) and Young's inequality,
\[
 \|(P_{>R}u_e)\cdot\nabla\omega_L\|_*
 \le C\Big(\sum_j M_j\Big)
 \Big(2\pi\sum_{|\ell|>R}\langle\delta\ell\rangle^2\|w_\ell^e(t)\|_{L^2}^2\Big)^{1/2}
 \le C\|\omega_{\ne}^{(0)}\|_{H^3}\|\omega_e(t)\|_* .
\]
Since \(|J|\le R\), integration gives \eqref{early:high} for all outputs
\(|k|\le K+N\). Both \(P_{\le K}\) and \(P_J\) contract \(\|\cdot\|_*\).

For \(\mathcal B(\omega_e,\omega_e)=-\nabla\cdot((P_{\ne}u_e)\omega_e)+f\),
Step~1, \eqref{eq:freq} and \eqref{lin:space-time-bound}--\eqref{lin:heat0}
bound the contribution by
\(C\nu^{-5/8}\rho^{1/4}Z^{3/2}(X+Z)^{1/2}+C\nu^{-1/2}ZX\).
Since \(R\le S\) and \(S\|\omega_{\ne}^{(0)}\|_{H^3}\le\epsilon_1\),
\[
 X\le CZ+C\big(\epsilon_1+\nu^{-5/8}Z\big)(X+Z).
\]
The bootstrap assumption gives
\(C(\epsilon_1+\nu^{-5/8}Z)\le C\epsilon_1(1+M\nu^{1/24}L^{3/2})\).
Choose \(C\epsilon_1\le1/4\) and \(M\nu^{1/24}L^{3/2}\le1\).
Absorbing \(X/2\) gives \(X\le CZ\), hence \eqref{early:two} since
\(\|\mathcal V\|_{L^2(J)}\le X+Z\). Step~1 now gives
\begin{equation}\label{early:balance}
 \nu^{-1/2}\|(P_{\ne}u_e)\omega_e\|_{L^2(J;*)}
 \le C\nu^{-5/8}\rho^{1/4}Z^2,\qquad
 \nu^{-1/2}ZX\le C\nu^{-1/2}Z^2 .
\end{equation}

\emph{Step 3. The energy estimate on each interval.}
Before \(T_0\), elliptic inversion gives
\(\|(\langle\delta\ell\rangle\|u_{e,\ell}\|_{L^\infty})_\ell\|_{\ell^2}\le CZ\).
By Young's convolution inequality, \eqref{phase:mode-sum} and \eqref{app:b2},
\[
 \int_0^{\min\{s,T_0\}}\|u_e\cdot\nabla \omega_L\|_*\,\dd t
 \le CZ\int_0^{T_0}\sum_j\big(|j|\|w_j^L\|_{L^2}+\|(w_j^L)'\|_{L^2}\big)\,\dd t
 \le C\|\omega_{\ne}^{(0)}\|_{H^3}T_0^2Z\le C\epsilon_1 Z .
\]
Let \(\mathcal P_s\) consist of \([0,\min\{s,T_0\}]\) and the dyadic intervals \(J\).
Set \(\omega_{\mathrm{re}}=0\) on the initial interval and
\(\omega_{\mathrm{re}}=\omega_{\mathrm{re},J}\) inside each \(J\).
Local norms use interior traces. On \([0,s]\) we take right traces for \(t<s\)
and the left trace at \(s\). If \(T_0<s\), both traces at \(T_0\) vanish. Set
\[
 \widetilde\omega_e=\omega_e-\omega_{\mathrm{re}},\qquad \widetilde\phi_e=\Delta^{-1}\widetilde\omega_e .
\]
On \(J\), \eqref{early:two}--\eqref{early:high} bound the response
by \(C\epsilon_1\rho^{1/16}Z\) and the high-frequency source by
\(C\epsilon_1\rho Z\). Summing over \(R\) gives
\begin{equation}\label{early:small}
 \sum_J \|\omega_{\mathrm{re},J}\|_{X_2(J)}+
 \sum_J\|(P_{>R}u_e)\cdot\nabla \omega_L\|_{L^1(J;*)}
 \le C\epsilon_1Z .
\end{equation}
The frequencies of \(u_L^1\omega_{\mathrm{re},J}\) satisfy \(|k|\le R+2N\le3R\).
Hence Lemma~\ref{mix:tail} gives
\begin{align*}
 &\|\partial_x(u_L^1 \omega_{\mathrm{re}})\|_{L^1(J;*)}+\nu^{-1/2}\|u_L^2 \omega_{\mathrm{re}}\|_{L^2(J;*)}\\
 &\qquad\le C\|\omega_{\ne}^{(0)}\|_{H^3}\big((R|J|)^{1/2}+\nu^{-1/2}R^{-1}\big)
          \sup_J\|\omega_{\mathrm{re},J}\|_*
 \le C\epsilon_1 \|\omega_{\mathrm{re},J}\|_{X_2(J)}.
\end{align*}
Here \(R,\nu^{-1/2}R^{-1}\le S\). Subtracting the equation for
\(\omega_{\mathrm{re},J}\) from \eqref{early:eq} gives, on \(J\),
\begin{align*}
 (\partial_t+L_U)\widetilde\omega_e+P_{\le K}(u_L\cdot\nabla \widetilde\omega_e)&=G,\\
 G&=-\mathcal R+P_{\le K}\big[\mathcal B(\omega_e,\omega_e)-u_L\cdot\nabla \omega_{\mathrm{re}}
        -((P_0+P_{>R})u_e)\cdot\nabla \omega_L\big]
\end{align*}
with \(G=-\mathcal R+P_{\le K}[\mathcal B(\omega_e,\omega_e)-u_e\cdot\nabla \omega_L]\) before \(T_0\).
For fixed \(K,\nu\), the estimate preceding \eqref{mix:pair} bounds the forcing
of \(\omega_{\mathrm{re},J}\) in \(L^2(J\times\Omega)\), so
\(\partial_t\omega_{\mathrm{re},J}\in L^2(J;H^{-1})\).
Lemmas~\ref{en:solution} and~\ref{app:h3-commutator} give the same
regularity for the time derivatives of \(\omega_{\mathrm{ob}},\omega_L\).
Translation adds only \(\dot\Theta\partial_x\). Finite Fourier support then gives
\(\widetilde\omega_e,\partial_x\widetilde\omega_e\in L^2(B;H_0^1)\cap H^1(B;H^{-1})\)
for each \(B\in\mathcal P_s\). By the Lions--Magenes identity the energy is
absolutely continuous on \(B\) with the interior traces at its endpoints.

Testing with \((1-\delta^2\partial_x^2)\widetilde\omega_e\) removes the projection.
Both \(U\partial_x\) and \(\partial_x\Delta^{-1}\) are skew-adjoint.
Transport by the real, divergence-free field \(u_L\), tangent to the boundary,
cancels for both \(\widetilde\omega_e\) and \(\partial_x\widetilde\omega_e\).
Using \(U''=-2+A''\) and \([\partial_x,u_L\cdot\nabla]\widetilde\omega_e=
\nabla\cdot((\partial_xu_L)\widetilde\omega_e)\), we integrate by parts
against \(\partial_x\widetilde\omega_e\), whose trace vanishes.
For a.e.\ \(t\in B\) we obtain
\begin{equation}\label{early:identity}
 \tfrac12\partial_t\|\widetilde\omega_e\|_*^2+\nu\|\nabla \widetilde\omega_e\|_*^2
 =\delta^2\operatorname{Re}\langle (\partial_x u_L)\widetilde\omega_e,\nabla\partial_x\widetilde\omega_e\rangle
   +\operatorname{Re}\langle G+A''\partial_x\widetilde\phi_e,\widetilde\omega_e\rangle_* .
\end{equation}

By the definition of \(Z\) and \eqref{early:small},
\[
 \sup_{0\le t\le s}\|\widetilde\omega_e(t)\|_*+
 \sqrt\nu\|\nabla \widetilde\omega_e\|_{L^2(0,s;*)}
 \le Z+C\sum_J \|\omega_{\mathrm{re},J}\|_{X_2(J)}\le CZ .
\]
Hence \eqref{tail:dx} gives
\(\|(\partial_x u_L)\widetilde\omega_e\|_{L^2(0,s;L^2)}
\le\|\partial_x u_L\|_{\ell^1 L^2(0,S;L^\infty)}
\sup_{t\le s}\|\widetilde\omega_e(t)\|_{L^2}\le C\|\omega_{\ne}^{(0)}\|_{H^3}Z\).
Young's inequality then yields, for \(0\le t\le s\),
\[
 \delta^2\left|\int_0^t\langle(\partial_x u_L)\widetilde\omega_e,\nabla\partial_x\widetilde\omega_e\rangle\,\dd t'\right|
 \le \tfrac{\nu}{4}\int_0^t\|\nabla \widetilde\omega_e\|_*^2\,\dd t'
      +C\nu^{-1}\delta^2 \|\omega_{\ne}^{(0)}\|_{H^3}^2Z^2 .
\]
By \eqref{main:data}, \(\nu^{-1}\delta^2\|\omega_{\ne}^{(0)}\|_{H^3}^2\le\epsilon_1^2\).
Since \(\|\partial_x\widetilde\phi_e\|_*\le\|\widetilde\omega_e\|_*\) by elliptic inversion
and \(\partial_x\) commutes with \(A''\), \eqref{lin:reference-bound} gives
\[
 \int_0^s|\langle A''\partial_x\widetilde\phi_e,\widetilde\omega_e\rangle_*|\,\dd t
 \le CS\|\omega_0^{(0)}\|_{H^2}\sup_{t\le s}\|\widetilde\omega_e(t)\|_*^2\le C\epsilon_1 Z^2 .
\]

In the pairing of \(G-\mathcal B(\omega_e,\omega_e)\) with \(\widetilde\omega_e\) we can omit \(P_{\le K}\).
We bound \(\partial_x(u_L^1\omega_{\mathrm{re}})\) in \(L^1(0,s;*)\) and use
\(\langle-\partial_y F,\widetilde\omega_e\rangle_*=
\langle F,\partial_y\widetilde\omega_e\rangle_*\) for each vertical flux.
Estimate \eqref{early:known} controls the residual.
The reaction term up to \(T_0\) and advection of \(\omega_L\) by the mean thereafter contribute at most
\(C\|\omega_{\ne}^{(0)}\|_{H^3}(T_0^2+\sum_J R)Z\le C\epsilon_1Z\)
in \(L^1(0,s;*)\). Together with \eqref{early:small} and the flux bounds
for \(u_L\omega_{\mathrm{re}}\), this gives
\[
 \left|\int_0^t\langle G-\mathcal B(\omega_e,\omega_e),\widetilde\omega_e\rangle_*\,\dd t'\right|
 \le CZ\big(\nu^{1/3}L^{3/2}\|\omega_{\ne}^{(0)}\|_{H^3}+\epsilon_1 Z\big).
\]

For the nonzero velocity modes we square \eqref{early:balance}, sum over \(J\)
and include the bound on the initial interval to obtain
\[
 \nu^{-1}\|(P_{\ne}u_e)\omega_e\|_{L^2(0,s;*)}^2
 \le C\nu^{-5/4}Z^4\left(1+\sum_{R=2^p T_0<s}(R/S)^{1/2}\right)
 \le C\nu^{-5/4}Z^4 .
\]
The pairing with \(\nabla\widetilde\omega_e\) on \([0,t]\) is thus bounded by
\(C\nu^{-5/8}Z^3\), since \(\sqrt\nu\|\nabla\widetilde\omega_e\|_{L^2(0,s;*)}\le CZ\).
In \(f\), the coefficient of \(\partial_x\omega_e\) is real and independent
of \(x\). Periodicity gives \(\operatorname{Re}\langle f,\omega_e\rangle_*=0\),
including the differentiated term. Hence
\(\operatorname{Re}\langle f,\widetilde\omega_e\rangle_*=0\) before \(T_0\).
For a.e.\ time in \(J'=J\cap[0,t]\), the Fourier support of \(\omega_{\mathrm{re},J}\) gives
\(\operatorname{Re}\langle f,\widetilde\omega_e\rangle_*=-\operatorname{Re}\langle P_J f,\omega_{\mathrm{re},J}\rangle_*\).
By \eqref{early:mean-test} and \eqref{early:balance},
\[
 \left|\operatorname{Re}\int_{J'}\langle f,\widetilde\omega_e\rangle_*\,\dd t'\right|
 \le \nu^{-1/2}ZX\,\|\omega_{\mathrm{re},J}\|_{X_2(J)}
 \le C\nu^{-1/2}Z^2 \|\omega_{\mathrm{re},J}\|_{X_2(J)}.
\]
Summing by \eqref{early:small} and using \(Z\le M\epsilon_1\nu^{2/3}L^{3/2}\), we conclude that
\[
 \left|\operatorname{Re}\int_0^t\langle\mathcal B(\omega_e,\omega_e),\widetilde\omega_e\rangle_*\,\dd t'\right|
 \le C\big(\nu^{-5/8}+\epsilon_1\nu^{-1/2}\big)Z^3
 \le CM\epsilon_1\nu^{1/24}L^{3/2}Z^2 .
\]

\emph{Step 4. Energy increments and continuity.}
Fix \(0<s\le S\) and write \([f]_\tau=f(\tau^+)-f(\tau^-)\).
By Step~8 of Lemma~\ref{mix:reaction}, the homogeneous corrections cancel the
interior jumps on each \(J\), also for \(k=0\) and with both cutoffs present.
Each response is continuous up to \(\sup J\). If \(\tau=\sup J<s\), the next response starts from zero. Thus
\(\widetilde\omega_e(\tau^+)=\omega_e(\tau)\) and
\(\widetilde\omega_e(\tau^-)=\omega_e(\tau)-\omega_{\mathrm{re},J}(\tau^-)\).
Summing the Lions--Magenes identities for \(\widetilde\omega_e,\delta\partial_x\widetilde\omega_e\)
over \(\mathcal P_s\), with right traces for \(t<s\) and the left trace at \(s\),
we obtain from \eqref{early:identity}
\begin{align*}
 &\tfrac12\|\widetilde\omega_e(t)\|_*^2
       +\nu\int_0^t\|\nabla\widetilde\omega_e\|_*^2\,\dd t'\\
 &=\tfrac12\|\omega_e(0)\|_*^2+
   \sum_{\substack{J:\ \tau=\sup J\le t\\ \tau<s}}
   \left(\operatorname{Re}\langle\omega_e(\tau),\omega_{\mathrm{re},J}(\tau^-)\rangle_*
          -\tfrac12\|\omega_{\mathrm{re},J}(\tau^-)\|_*^2\right)\\
 &\quad+\operatorname{Re}\int_0^t\left(\delta^2\langle(\partial_xu_L)\widetilde\omega_e,
                       \nabla\partial_x\widetilde\omega_e\rangle
      +\langle G+A''\partial_x\widetilde\phi_e,\widetilde\omega_e\rangle_*\right)\dd t'.
\end{align*}
By \eqref{norm:two} and \eqref{early:small}, the sum of the absolute values of the cross terms is at most
\(Z\sum_J\|\omega_{\mathrm{re},J}\|_{X_2(J)}\le C\epsilon_1Z^2\).
At \(s\) we retain the terminal left trace even when \(s=2R\).

To pass to the limit in both cutoffs, fix the projected solution and its translation.
In \(\omega_{\mathrm{re},J}\), replace \(w^b[h]\) by
\(w^b[(1-\chi_{\le r_*})h_\varepsilon]\) for \(0<|\ell|\le\min\{R,K,4\nu^{-1/5}\}\)
and \(1\le|j|\le N\), including the corresponding homogeneous corrections.
On each \(J\), let \(z\) be the truncated response minus \(\omega_{\mathrm{re},J}\).
Set \(z=0\) before \(T_0\).
Step~8 of Lemma~\ref{mix:reaction} gives \(P_Jz=z\), \(z(R^+)=0\) and
\(z\in L^2(J;H_0^1)\cap H^1(J;H^{-1})\). Taking traces from within
each interval, we apply the increment identity to \(v=\widetilde\omega_e-z\), which solves
\[
 (\partial_t+L_U)v+P_{\le K}(u_L\cdot\nabla v)
 =G-(\partial_t+L_U)z-P_{\le K}(u_L\cdot\nabla z).
\]
For fixed \(K,\nu,s\), Step~8 gives \((\partial_t+L_U)z\to0\) in
\(L^2(J\times\Omega)\) and \(z\to0\) in \(C(J;L^2)\cap L^2(J;H_0^1)\).
By \eqref{app:b1} and the \hyperlink{green-kernel}{Green function bound},
\(u_L\in L^\infty(J\times\Omega)\). Thus \(P_{\le K}(u_L\cdot\nabla z)\to0\)
in \(L^2(J\times\Omega)\), as does its \(x\)-derivative at fixed \(K\).
The equation and regularity of \(\widetilde\omega_e\) in Step~3 give
\(G\in L^2(J;H^{-1})\), so the integrated identity passes to the limit by duality.

For estimates uniform in \(K,\nu\) we use the energy norm of \(z\).
Step~8 with \((q,\mu)=(2,1)\), the input bound \(X/\sqrt{2\pi}\)
and \eqref{early:two} give
\[
 \|z\|_{X_2(J)}
 \le CS\rho^{1/16}(r_*^{1/384}+\sqrt\varepsilon)\|\omega_{\ne}^{(0)}\|_{H^3}X
 \le C\epsilon_1\rho^{1/16}(r_*^{1/384}+\sqrt\varepsilon)Z .
\]
By \eqref{early:two}--\eqref{early:low},
\(\|P_J\widetilde\omega_e\|_{X_2(J)}\le X+\|\omega_{\mathrm{re},J}\|_{X_2(J)}\le CZ\).
As \(P_Jz=z\), orthogonality and \eqref{norm:two} give on \(J\)
\[
 \tfrac12\big|\|v\|_*^2-\|\widetilde\omega_e\|_*^2\big|
 =\big|\operatorname{Re}\langle P_J\widetilde\omega_e-z/2,z\rangle_*\big|
 \le CZ\|z\|_{X_2(J)} .
\]
At \(\tau=\sup J<s\), \(z(\tau^+)=0\), so the energy difference jumps by the negative of its left trace.

By Parseval and \eqref{norm:two}, including the zero mode,
\(\sqrt\nu\|\nabla z\|_{L^2(J;*)}\le\|z\|_{X_2(J)}\). Hence
\[
 \nu\int_J\big|\|\nabla v\|_*^2-\|\nabla\widetilde\omega_e\|_*^2\big|\,\dd t
 \le \nu\big(2\|\nabla\widetilde\omega_e\|_{L^2(J;*)}+\|\nabla z\|_{L^2(J;*)}\big)
                \|\nabla z\|_{L^2(J;*)}\le CZ\|z\|_{X_2(J)} .
\]
Summing over \(J\) and using
\(\sum_J\rho^{1/16}\le(1-2^{-1/16})^{-1}\), we obtain
\begin{align*}
 &\tfrac12\sup_{0\le t\le s}\big|\|v(t)\|_*^2-\|\widetilde\omega_e(t)\|_*^2\big|
 +\tfrac12\sum_{0<\tau<s}\big|[\|v\|_*^2-\|\widetilde\omega_e\|_*^2]_\tau\big|\\
 &\qquad+\nu\int_0^s\big|\|\nabla v\|_*^2-\|\nabla\widetilde\omega_e\|_*^2\big|\,\dd t
 \le C\epsilon_1(r_*^{1/384}+\sqrt\varepsilon)Z^2 .
\end{align*}
For the source terms, Step~3 and the estimate for \(z\) give
\(\sup_J\|v\|_*+\sqrt\nu\|\nabla v\|_{L^2(J;*)}\le CZ\).
Since \(P_Jz=z\), the flux bound in Step~3 yields
\(\|\partial_x(u_L^1z)\|_{L^1(J;*)}
+\nu^{-1/2}\|u_L^2z\|_{L^2(J;*)}\le C\epsilon_1\|z\|_{X_2(J)}\).
In the pairing with \(z\), insert \(P_J\) before estimating \(\partial_x\)
and integrate by parts in \(y\) to obtain
\[
 \langle u_L\cdot\nabla\widetilde\omega_e,z\rangle_*
 =\langle P_J\partial_x(u_L^1\widetilde\omega_e),z\rangle_*
   -\langle u_L^2\widetilde\omega_e,\partial_y z\rangle_* .
\]
The first term involves only frequencies \(|k|\le R+N\), while
\(\sqrt\nu\|\partial_y z\|_{L^2(J;*)}\le\|z\|_{X_2(J)}\) in the second.
Applying Lemma~\ref{mix:tail} as in Step~2 and using
\(R+\nu^{-1/2}R^{-1}\le2S\), we obtain
\[
 \int_J\big(|\langle u_L\cdot\nabla z,v\rangle_*|
              +|\langle u_L\cdot\nabla\widetilde\omega_e,z\rangle_*|\big)\,\dd t
 \le C\epsilon_1 Z\|z\|_{X_2(J)} .
\]
Both test functions lie in the range of \(P_{\le K}\). The real part of the sum
of the two pairings is exactly the change in the commutator term
in \eqref{early:identity} when \(\widetilde\omega_e\) is replaced by \(v\).

In \(\langle G,z\rangle_*\), use \eqref{early:known} for the residual,
and \eqref{early:high}, the mean velocity estimate of Step~2 and the flux bound of
Step~3 for the mixed terms. Since \(P_Jz=z\), \eqref{early:balance}
and \eqref{early:mean-test} apply to the quadratic term. Thus
\[
 \int_J|\langle G,z\rangle_*|\,\dd t
 \le C\big(Z+\nu^{-5/8}Z^2+\nu^{-1/2}ZX\big)\|z\|_{X_2(J)}
 \le CZ\|z\|_{X_2(J)} .
\]
Here \(X\le CZ\) by \eqref{early:two} and
\(\nu^{-5/8}Z\le M\epsilon_1\nu^{1/24}L^{3/2}\) by the bootstrap assumption.

For the time derivative, apply the Lions--Magenes product rule to
\(z,\widetilde\omega_e\) and their weighted \(x\)-derivatives. All four functions belong to
\(L^2(J;H_0^1)\cap H^1(J;H^{-1})\) by finite Fourier support and the equations.
Substituting \(v=\widetilde\omega_e-z\) and using the equation for
\(\widetilde\omega_e\) on \([a,t]\subset J\), we obtain
\begin{align*}
 \int_a^t\operatorname{Re}\langle(\partial_{t'}+L_U)z,v\rangle_*\,\dd t'
 &=\Big[\operatorname{Re}\langle z,\widetilde\omega_e\rangle_*-\tfrac12\|z\|_*^2\Big]_a^t\\
 &\quad+\operatorname{Re}\int_a^t\big(\langle L_Uz,v\rangle_*+
                  \langle L_U\widetilde\omega_e,z\rangle_*\big)\,\dd t'\\
 &\quad+\operatorname{Re}\int_a^t\langle u_L\cdot\nabla\widetilde\omega_e-G,z\rangle_*\,\dd t'.
\end{align*}
The endpoint term is half the increment of \(\|\widetilde\omega_e\|_*^2-\|v\|_*^2\).
Its modulus is at most \(CZ\|z\|_{X_2(J)}\), uniformly in \(a,t\).
Since \(v+z=\widetilde\omega_e\), the two \(L_U\) terms sum to
\(\langle L_U\widetilde\omega_e,\widetilde\omega_e\rangle_*-\langle L_Uv,v\rangle_*\).
Taking real parts eliminates the skew-adjoint terms. The diffusion term
\(\nu(\|\nabla\widetilde\omega_e\|_*^2-\|\nabla v\|_*^2)\) was bounded above in
\(L^1(J)\). The \(L^1(J)\) norm of the remaining curvature terms is at most
\[
C|J|\,\|A''\|_{L^\infty(J\times I)} Z\sup_J\|z\|_*
 \le C\epsilon_1 Z\|z\|_{X_2(J)}
\]
by \(\|\partial_x\phi_q\|_*\le\|q\|_*\) and \eqref{lin:reference-bound}.
The integrated transport and source pairings are each bounded by
\(CZ\|z\|_{X_2(J)}\). Summing gives
\[
 \sum_J\sup_{[a,t]\subset J}
 \left|\int_a^t\operatorname{Re}\langle(\partial_{t'}+L_U)z,v\rangle_*\,\dd t'\right|
 \le CZ\sum_J\|z\|_{X_2(J)}
 \le C\epsilon_1(r_*^{1/384}+\sqrt\varepsilon)Z^2 .
\]
The absolute value here is taken after time integration. Thus the energy
identity converges uniformly in \(t\) as \(r_*,\varepsilon\) tend independently
to zero. The energy estimates in terms of \(Z\) are uniform in \(K,\nu,s\),
whereas strong convergence of the sources holds for fixed inputs.

Using \eqref{early:known} for the initial term and Step~3 for the integrals,
we discard the negative squares in the jump sum to obtain
\[
 \tfrac12\|\widetilde\omega_e(t)\|_*^2+\tfrac{3\nu}{4}
                  \int_0^t\|\nabla \widetilde\omega_e\|_*^2\,\dd t'
 \le C \nu^{1/3}L^{3/2}\|\omega_{\ne}^{(0)}\|_{H^3}Z+C\epsilon_1\big(1+M\nu^{1/24}L^{3/2}\big)Z^2 .
\]
Take the supremum over \(t\) for the energy and set \(t=s\) for the dissipation.
By \eqref{early:small}, the contribution of \(\omega_{\mathrm{re}}\) to \(Z\)
is at most \(C\epsilon_1 Z\). Since \(\omega_e=\widetilde\omega_e+\omega_{\mathrm{re}}\)
and \(\nu^{1/3}L^{3/2}\|\omega_{\ne}^{(0)}\|_{H^3}\le Z\),
\[
 Z^2\le C\nu^{1/3}L^{3/2}\|\omega_{\ne}^{(0)}\|_{H^3}Z+
 C\epsilon_1\big(1+M\nu^{1/24}L^{3/2}\big)Z^2 .
\]
Fix \(C\) in this inequality. By \eqref{early:known}, choose \(M\ge4C\) with
\(Z(0)<M\nu^{1/3}L^{3/2}\|\omega_{\ne}^{(0)}\|_{H^3}\).
Choose \(\epsilon_1,\nu_0\) so that Step~2 applies,
\(2C\epsilon_1\le1/4\) and \(M\nu^{1/24}L^{3/2}\le1\).
The partition varies with \(s\), but \(Z(s)\) is continuous and independent
of the partition. At the first equality in the bootstrap bound we would have
\(0<Z^2\le(C/M+2C\epsilon_1)Z^2\le Z^2/2\). This proves \eqref{early:goal}.
\end{proof}

\subsection{Estimates for \texorpdfstring{\(t\ge S\)}{t >= S}}\label{sec:closure}

By \eqref{lin:space-time-bound} and \eqref{lin:heat0}, the trace norm on the left below
controls the homogeneous solution in \(X_{6/5}^\sigma\) for \(0\le\sigma\le c\sqrt\nu\).
H\"older's inequality with \(5/6=1/3+1/2\) and the bound
\(\sum_k\langle\delta k\rangle^{-3/2}\le C\delta^{-1}\) give
\begin{equation}\label{close:trace}
 \Big\|\Big(\langle\delta k\rangle^{1/2}\|h_k\|_{L^2}\Big)_k\Big\|_{\ell^{6/5}}
 \le \frac{1}{\sqrt{2\pi}}\Big(\sum_k\langle\delta k\rangle^{-3/2}\Big)^{1/3}\|h\|_*
 \le C\nu^{-1/18}\|h\|_* .
\end{equation}

\begin{proposition}\label{late:bounds}
Fix \(t_1>T\) and take \(c_1>0\) sufficiently small. In the
translated coordinates of \eqref{early:eq}, let \((J,q,\sigma)\)
be either of the triples
\[
 ([S,T],\omega_e,0),\qquad ([T,t_1],\omega_{\mathrm{ob}},c_1\sqrt\nu).
\]
In both cases,
\begin{equation}\label{close:sum}
 \|q\|_{X_{6/5}^\sigma(J)}\le C\nu^{1/4}\|\omega_{\ne}^{(0)}\|_{H^3}.
\end{equation}
More precisely, the factor \(\nu^{1/4}\) can be replaced by
\(\nu^{5/18}L^{3/2}\) on \([S,T]\) and by \(\nu^{4/15}\) on \([T,t_1]\).
\end{proposition}

\begin{proof}
Extend the translation to \([0,t_1]\) by \(\dot\Theta=u_{\mathrm{ob},0}^1(t,0)\).
This agrees with the previous choice since \(w_0^L=0\).
We again form \(\mathcal R\) before translating and omit the superscript \(\Theta\).
Translation merely multiplies \(\theta_{\ell,j}\) in \eqref{mix:reaction-result}
by a phase, so no uniform bound on \(\dot\Theta\) is needed.
On \((S,T)\), \(q=\omega_e\) solves \eqref{early:eq}. On \((T,t_1)\),
\(q=\omega_{\mathrm{ob}}\) solves \((\partial_t+L_U)q=P_{\le K}\mathcal B(q,q)\).
The initial traces on these intervals are
\[
 \begin{aligned}
 q(S^+)&=\omega_e(S)=\widetilde\omega_e(S^-)+\omega_{\mathrm{re}}(S^-),\\
 q(T^+)&=\omega_{\mathrm{ob}}(T)=q(T^-)+\omega_L(T),\qquad q(T^-)=\omega_e(T).
 \end{aligned}
\]
The first identity uses continuity of \(\omega_e\), even if
\(\omega_{\mathrm{re}}(S^-)\ne0\). In the second, adding \(\omega_L(T)\)
preserves the mean \(P_0\omega^K(T)-W(T)\).

\emph{Step 1. The mixed terms.}
On \(J'=[S,t]\), \(S<t\le T\), let \(h=P_{\le K}h\in X_{6/5}(J')\).
Let \(w_h\) be the response to
\(-P_{\le K}(u_L\cdot\nabla h+u_h\cdot\nabla\omega_L)\) on \(J'\). We claim that
\begin{equation}\label{close:mixed}
 \|w_h\|_{X_{6/5}(J')}
 \le C\nu^{-1/3}\|\omega_{\ne}^{(0)}\|_{H^3}\|h\|_{X_{6/5}(J')}
 \le C\epsilon_1 \|h\|_{X_{6/5}(J')}.
\end{equation}
The mean solves \((\partial_t-\nu\partial_y^2)(w_h)_0=-\partial_yP_0(u_L^2h+u_h^2\omega_L)\).
For \(u_L\cdot\nabla h=\nabla\cdot(u_Lh)\), \eqref{eq:freq} and
\eqref{lin:space-time-bound}--\eqref{lin:heat0} bound the response in \(E_k\)
by \(C\nu^{-1/2}\|(u_Lh)_k\|_{L^2_{J'} L^2}\). Fix \(1\le|j|\le N\)
and set \(\ell=k-j\). The input and output restrictions give
\[
 \sum_{|k|\le K}\big(\langle\delta(k-j)\rangle^{1/2} E_{k-j}(h_{k-j};J')\big)^{6/5}
 =\sum_{\substack{|\ell|\le K\\|\ell+j|\le K}}
   \big(\langle\delta\ell\rangle^{1/2} E_\ell(h_\ell;J')\big)^{6/5}
 \le \|h\|_{X_{6/5}(J')}^{6/5}.
\]
This includes \(\ell=0\) and \(k=0\). Since \(\delta|j|\le1\),
\(\langle\delta k\rangle\le2\langle\delta\ell\rangle\).
Using \(\|h_\ell\|_{L^\infty_{J'} L^2}\le E_\ell(h_\ell;J')\),
Minkowski's inequality and Lemma~\ref{mix:tail}, we obtain
\begin{align*}
 \nu^{-1/2}\Big\|\Big(\langle\delta k\rangle^{1/2}\|(u_L h)_k\|_{L^2_{J'} L^2}\Big)_{|k|\le K}\Big\|_{\ell^{6/5}}
 &\le \sqrt2\,\nu^{-1/2}\sum_j\|u_{L,j}\|_{L^2_{J'} L^\infty}\|h\|_{X_{6/5}(J')}\\
 &\le C\nu^{-1/2}S^{-1/2}\|\omega_{\ne}^{(0)}\|_{H^3}\|h\|_{X_{6/5}(J')}.
\end{align*}
For \(0<|\ell|\le K\), Dirichlet inversion gives
\(u_{h,\ell}^2\in L^2(J';H_0^1)\), \(\partial_yu_{h,\ell}^2=-i\ell u_{h,\ell}^1\)
and \(Z_\ell(J')=|\ell|^{1/2}\|B_\ell^{-1/2}h_\ell\|_{L^2_{J'} L^2}\le E_\ell(h_\ell;J')\).
Set \(Z_\ell(J')=0\) otherwise. Apply \eqref{mix:reaction-result}
to \((P_{\ne}u_h)\cdot\nabla\omega_L\) with \(\rho=1\) and
\(\theta_{\ell,j}=-\mathbf{1}_{\{|\ell+j|\le K\}}e^{ij\Theta(t)}\).
Since \(h\) is already in the moving frame, only the profile needs translation.
The response is bounded by \(C\nu^{-1/3}\|\omega_{\ne}^{(0)}\|_{H^3}\|h\|_{X_{6/5}(J')}\),
including the terms with \(\ell=-j\).
For \(\ell=0\), we have \(k=j\) and \(\delta|j|\le\delta N\le1\).
By \(\ell^1\subset\ell^{6/5}\), the zero-flux
bound \(\|u_{h,0}^1\|_{L^\infty}\le C\|h_0\|_{L^2}\) and \eqref{app:b2},
\[
 \Big\|\Big(\langle\delta j\rangle^{1/2}
   \|iju_{h,0}^1 w_j^L\|_{L^1_{J'} L^2}\Big)_j\Big\|_{\ell^{6/5}}
 \le 2^{1/4}\|u_{h,0}^1\|_{L^\infty(J'\times I)}
      \|\partial_x\omega_L\|_{\ell^1 L^1_{J'} L^2}
 \le C\nu^{-1/3}\|\omega_{\ne}^{(0)}\|_{H^3}\|h\|_{X_{6/5}(J')}.
\]
Since \(\nu^{-1/2}S^{-1/2}=\nu^{-1/3}\), the \(L^1_tL^2\) source estimate
in \eqref{lin:space-time-bound} completes the first inequality in \eqref{close:mixed}.
Here only the initial mean must be small, as in Section~\ref{sec:products}.
The second inequality uses \(\|\omega_{\ne}^{(0)}\|_{H^3}\le\epsilon_1\nu^{1/3}\)
from \eqref{main:data}.

\emph{Step 2. The error on \([S,T]\).}
For each interval \(J\) in the proposition set \(s=\inf J\) and
\[
 Y(t)=\|q\|_{X_{6/5}^\sigma([s,t])}\quad(s<t\le\sup J),\qquad
 Y(s^+)=\Big\|\Big(\langle\delta k\rangle^{1/2}
        \|q_k(s^+)\|_{L^2}\Big)_{k\in\mathbb Z}\Big\|_{\ell^{6/5}} .
\]
For fixed \(K,\nu,t_1\), Lemmas~\ref{en:solution} and~\ref{app:h3-commutator}
give \(q_k\in C(J;L^2)\cap L^2(J;H_0^1)\), also after translation.
In \(E_k^\sigma\) the running maximum is continuous and the integral
terms vanish as \(t\downarrow s\). Only finitely many modes occur, so \(Y\)
is continuous on each closed interval separately. In particular, \(Y(T^-)\)
is the norm on \([S,T]\), whereas \(Y(T^+)\) is the trace norm of
\(\omega_{\mathrm{ob}}(T)\).

On \(J'=[S,t]\), the homogeneous part of \eqref{early:eq} has \(X_{6/5}(J')\)
norm at most \(CY(S^+)\). By \eqref{early:goal} and \eqref{close:trace},
\begin{align*}
 Y(S^+)&\le C\nu^{-1/18}\|\omega_e(S)\|_*
       \le C\nu^{5/18}L^{3/2}\|\omega_{\ne}^{(0)}\|_{H^3},\\
 \nu^{-7/12}Y(S^+)&\le C\epsilon_1\nu^{1/36}L^{3/2},
\end{align*}
since \(1/3-1/18=5/18\) and \(5/18+1/3-7/12=1/36\).
Translation preserves the source norms and the zero trace of \(F_k^+\).
For the zero mode \(P_0(u_L\cdot\nabla\omega_L)\) of \(\mathcal R\)
we use the \(L^1_tL^2\) estimate in \eqref{lin:heat0}.
On the Fourier support of \(\mathcal R\) we have \(|k|\le2N\le K\),
so \(\langle\delta k\rangle^{1/2}\le5^{1/4}\).
Thus \eqref{lin:space-time-bound}--\eqref{lin:heat0} bound the response
to \(-\mathcal R\) in \(X_{6/5}\) by
\begin{align*}
 &C\sum_{k\ne0}\left(\nu^{-1/2}\|F_k^2\|_{L^2_{J'} L^2}
   +\|F_k^0\|_{L^1_{J'} L^2}
   +|k|^{-1/2}\|(\partial_y,k)F_k^+\|_{L^2_{J'} L^2}\right)
    +C\|u_L\cdot\nabla\omega_L\|_{\ell^1 L^1_{J'} L^2}\\
 &\hspace{12mm}\le C\|\omega_{\ne}^{(0)}\|_{H^3}\big(\nu^{7/25}+\|\omega_{\ne}^{(0)}\|_{H^3} L^{3/2}\big).
\end{align*}
Here we used \(\ell^1\subset\ell^{6/5}\), \eqref{app:residual} and
Lemma~\ref{prod:p-self-all}. In particular, \eqref{app:h3-commutator-bound} gives
\(C\nu^{64/225}\|\omega_{\ne}^{(0)}\|_{H^3}\) for the commutator, with \(64/225>7/25\).

Since \(P_{\le K}\) commutes with \(L_U\) and contracts \(X_{6/5}\),
\eqref{close:mixed} and \eqref{quad:mix} give, for an absolute \(C_0\ge1\),
\begin{align*}
 Y(t)&\le C_0\big(Y(S^+)+\nu^{7/25}\|\omega_{\ne}^{(0)}\|_{H^3}
     + L^{3/2}\|\omega_{\ne}^{(0)}\|_{H^3}^2\big)\\
 &\quad+C_0\big(\nu^{-1/3}\|\omega_{\ne}^{(0)}\|_{H^3}
               +\nu^{-7/12}Y(t)\big)Y(t).
\end{align*}
By continuity the inequality holds at \(S^+\). Fix \(C\ge C_0\) such that
\(C_0Y(S^+)\le C\nu^{5/18}L^{3/2}\|\omega_{\ne}^{(0)}\|_{H^3}\)
uniformly in \(K,\nu,t_1,\epsilon_1\). By \eqref{main:data},
\begin{equation}\label{close:bilinear}
 \begin{aligned}
 \big(1-C\epsilon_1-C\nu^{-7/12}Y(t)\big)Y(t)
 &\le C\|\omega_{\ne}^{(0)}\|_{H^3}
 \big(\nu^{5/18}L^{3/2}+\nu^{7/25}+\|\omega_{\ne}^{(0)}\|_{H^3}L^{3/2}\big)\\
 &\le 3C\nu^{5/18}L^{3/2}\|\omega_{\ne}^{(0)}\|_{H^3}.
 \end{aligned}
\end{equation}
The last line uses \(7/25-5/18=1/450\) and
\(\|\omega_{\ne}^{(0)}\|_{H^3}\le\epsilon_1\nu^{1/3}\le\nu^{5/18}\).
With \(C\) fixed, choose \(\epsilon_1\) so small that
\[
 C\epsilon_1\Big(1+4C\sup_{0<r\le1}r^{1/36}(1+|\log r|)^{3/2}\Big)<\tfrac14 .
\]
At \(S^+\) the trace estimate gives
\(C\epsilon_1+C\nu^{-7/12}Y(S^+)\le
 C\epsilon_1(1+C\nu^{1/36}L^{3/2})<1/4\).
If \(C\epsilon_1+C\nu^{-7/12}Y(t)\) first reached \(1/4\)
at \(t\in(S,T]\), \eqref{close:bilinear} would give
\[
 \tfrac34 Y(t)\le 3C\nu^{5/18}L^{3/2}\|\omega_{\ne}^{(0)}\|_{H^3},
 \qquad
 \tfrac14=C\epsilon_1+C\nu^{-7/12}Y(t)
 \le C\epsilon_1\big(1+4C\nu^{1/36}L^{3/2}\big)<\tfrac14 ,
\]
a contradiction. Hence throughout \([S,T]\),
\(C_0(\nu^{-1/3}\|\omega_{\ne}^{(0)}\|_{H^3}+\nu^{-7/12}Y(t))
\le C\epsilon_1+C\nu^{-7/12}Y(t)<1/4\).
To retain the separate contributions of the initial trace and the two
source terms, we apply this coefficient bound to the inequality with
\(C_0\) preceding \eqref{close:bilinear}. Absorbing its last term gives
\begin{align*}
 Y(t)&\le \tfrac{4C_0}{3}\big(Y(S^+)+\nu^{7/25}\|\omega_{\ne}^{(0)}\|_{H^3}
               +L^{3/2}\|\omega_{\ne}^{(0)}\|_{H^3}^2\big)\\
 &\le 4C\nu^{5/18}L^{3/2}\|\omega_{\ne}^{(0)}\|_{H^3}.
\end{align*}

\emph{Step 3. The perturbation relative to \(U\) on \([T,t_1]\).}
At \(T\) we pass from \(\omega_e\) to \(\omega_{\mathrm{ob}}\).
The exponential weight equals one at \(T\), and both summands in
\(q(T^+)\) carry the same phase \(e^{ik\Theta(T)}\) in mode \(k\).
Since \(w_k^L=0\) outside \(1\le |k|\le N\),
\begin{align*}
 Y(T^+)^{6/5}
 &=\|P_0\omega^K(T)-W(T)\|_{L^2(I)}^{6/5}
     +\sum_{N<|k|\le K}\langle\delta k\rangle^{3/5}\|w_k^e(T)\|_{L^2}^{6/5}\\
 &\quad +\sum_{1\le |k|\le N}\langle\delta k\rangle^{3/5}
             \|w_k^e(T)+w_k^L(T)\|_{L^2}^{6/5}.
\end{align*}
Since \(w_0^L=0\), the first term is \(\|w_0^e(T)\|_{L^2(I)}^{6/5}\).
Continuity gives \(\|w_k^e(T)\|_{L^2}\le E_k(w_k^e;[S,T])\) for every \(k\).
The weight and summation exponent at \(T^+\) are the same as on \([S,T]\).
Minkowski's inequality therefore gives
\[
 Y(T^+)\le Y(T^-)+
 \Big\|\Big(\langle\delta k\rangle^{1/2}\|w_k^L(T)\|_{L^2}\Big)_{1\le|k|\le N}\Big\|_{\ell^{6/5}} .
\]
Thus \(Y(T^-)\) controls the entire error trace, including the mean,
without a second application of \eqref{close:trace}.
For the profile at \(T\), \(\delta N\le1\), \(\ell^1\subset\ell^{6/5}\) and
\eqref{app:h3-terminal-bound} give
\[
 \Big\|\Big(\langle\delta k\rangle^{1/2}\|w_k^L(T)\|_{L^2}\Big)_k\Big\|_{\ell^{6/5}}
 \le 2^{1/4}\sum_{1\le|k|\le N}\|w_k^L(T)\|_{L^2}
 \le C\nu^{4/15}\|\omega_{\ne}^{(0)}\|_{H^3}.
\]
Combining these estimates with \eqref{main:data}, we obtain
\begin{align*}
 Y(T^+)&\le C\big(\nu^{5/18}L^{3/2}+\nu^{4/15}\big)\|\omega_{\ne}^{(0)}\|_{H^3}
       \le C'\nu^{4/15}\|\omega_{\ne}^{(0)}\|_{H^3},\\
 \nu^{-7/12}Y(T^+)&\le C\epsilon_1\big(\nu^{1/36}L^{3/2}+\nu^{1/60}\big)
       \le C'\epsilon_1\nu^{1/60}.
\end{align*}
The exponent for the error is \(5/18+1/3-7/12=1/36\) and that for the
profile is \(4/15+1/3-7/12=1/60\). Since
\(\nu^{1/36}L^{3/2}=\nu^{1/60}(\nu^{1/90}L^{3/2})\le C\nu^{1/60}\),
the gain \(\nu^{1/60}\) holds for the full datum \(q(T^+)=(\omega^K)^\Theta(T)-W(T)\).

For every nonzero mode, \(|k|\ge1\) gives
\(d_k^2=\sqrt{\nu |k|}+\nu k^2\ge\sqrt\nu\).
Thus a single weight \(\sigma=c_1\sqrt\nu\) is admissible in
Corollary~\ref{loc:evolving} and \eqref{quad:mix} for \(c_1>0\) sufficiently small.
The zero mode is estimated by \eqref{lin:heat0} without a time weight.
For \(T<t\le t_1\) we obtain
\[
 Y(t)\le C Y(T^+)+C\nu^{-7/12}Y(t)^2
       \le C_1\nu^{4/15}\|\omega_{\ne}^{(0)}\|_{H^3}+C\nu^{-7/12}Y(t)^2
\]
where \(C\ge1\) and \(C_1\ge\max\{1,CC'\}\) are independent of
\(K,\nu,t_1,\epsilon_1\).
Decrease \(\epsilon_1\) so that \(CC_1\epsilon_1\le1/8\). Then
\(C\nu^{-7/12}Y(T^+)\le CC'\epsilon_1\nu^{1/60}\le1/8\).
If \(C\nu^{-7/12}Y(t)\) first reached \(1/4\) at \(t\in(T,t_1]\),
the quadratic inequality would imply
\(1/4\le\tfrac43 CC_1\epsilon_1\nu^{1/60}\le1/6\).
Thus \(Y(t)\le\tfrac43 C_1\nu^{4/15}\|\omega_{\ne}^{(0)}\|_{H^3}\)
on \([T,t_1]\), uniformly in \(K,t_1\).
This proves \eqref{close:sum}. At \(S\) the mean was controlled by
\eqref{early:goal}, and at \(T\) by the \(E_0\) term in \(Y(T^-)\).
Neither step uses the quadratic bound for the mean proved below.
\end{proof}

\subsection{Decay of the nonzero modes and the correction to the mean}\label{sec:mean}

\begin{proof}[Proof of Proposition~\ref{prop:difference}]
Fix \(t_1>T\) and return to the original coordinates. The inverse translation
multiplies mode \(k\) by \(e^{-ik\Theta(t)}\), leaving the norms in
Propositions~\ref{early:energy} and~\ref{late:bounds} unchanged.

\emph{Step 1. Pointwise control of the nonzero modes.}
For \(q\in X_{6/5}^\sigma(J)\), continuity of each mode, Parseval's identity
and \(\ell^{6/5}\subset\ell^2\) give, for every \(t\in J=[s,s']\),
\[
 \|P_{\ne}q(t)\|_{L^2(\Omega)}
 \le\sqrt{2\pi}\,e^{-\sigma(t-s)}\|q\|_{X_{6/5}^\sigma(J)} .
\]
Apply \eqref{early:goal} to \(\omega_e\) on \([0,S]\).
On the next two intervals, insert the respective bounds
\(\nu^{5/18}L^{3/2}\) and \(\nu^{4/15}\) of Proposition~\ref{late:bounds} to obtain
\begin{align*}
 \sup_{0\le t\le T}\|P_{\ne}\omega_e(t)\|_{L^2}
 &\le C\|\omega_{\ne}^{(0)}\|_{H^3}(\nu^{1/3}+\nu^{5/18})L^{3/2}\le C\nu^{4/15}\|\omega_{\ne}^{(0)}\|_{H^3},\\
 \|P_{\ne}\omega_{\mathrm{ob}}(t)\|_{L^2}
 &\le C\nu^{4/15}\|\omega_{\ne}^{(0)}\|_{H^3}e^{-c_1\sqrt\nu(t-T)},\qquad T\le t\le t_1 .
\end{align*}
Here \(\nu^{5/18-4/15}L^{3/2}=\nu^{1/90}L^{3/2}\le C\).

\emph{Step 2. Summation over the nonzero modes.}
For the error on \([0,S]\) we use \(|k|^{1/2}\|u_{e,k}\|_{L^2}\le\|w_k^e\|_{L^2}\) and
\(\sum_k\langle\delta k\rangle^{-2}\le C\nu^{-1/6}\).
Applying Cauchy--Schwarz in \(k\) both pointwise and to the \(L^2_t\) norms, we deduce from \eqref{early:goal}
\[
 \sup_{t\le S}\sum_{k\ne0}\|w_k^e(t)\|_{L^2}+
 S^{-1/2}\sum_{k\ne0}|k|^{1/2}\|u_{e,k}\|_{L^2(0,S;L^2)}
 \le C\nu^{-1/12}\sup_{t\le S}\|\omega_e(t)\|_*
 \le C\nu^{1/4}L^{3/2}\|\omega_{\ne}^{(0)}\|_{H^3}.
\]
Thus the velocity sum without \(S^{-1/2}\) is \(O(\nu^{1/12}L^{3/2}\|\omega_{\ne}^{(0)}\|_{H^3})\).
For \((J,q,\sigma)=([S,T],\omega_e,0)\) or
\(([T,t_1],\omega_{\mathrm{ob}},c_1\sqrt\nu)\),
put \(\eta(t)=e^{\sigma(t-\inf J)}\). By
\(\|u_{q,k}\|_{L^2}=\|B_k^{-1/2}q_k\|_{L^2}\), H\"older's inequality
and the two bounds in Proposition~\ref{late:bounds},
\begin{align*}
 \eta(t)\sum_{k\ne0}\|q_k(t)\|_{L^2}
 +\sum_{k\ne0}|k|^{1/2}\|\eta u_{q,k}\|_{L^2_J L^2}
 &\le\sum_{k\ne0}E_k^\sigma(q_k;J)\\
 &\le\Big(\sum_k\langle\delta k\rangle^{-3}\Big)^{1/6}
 \|q\|_{X_{6/5}^\sigma(J)}\\
 &\le C\nu^{-1/36}(\nu^{5/18}L^{3/2}+\nu^{4/15})\|\omega_{\ne}^{(0)}\|_{H^3}
 \le C\nu^{4/15-1/36}\|\omega_{\ne}^{(0)}\|_{H^3}.
\end{align*}
Combining \([0,S]\) and \([S,T]\) proves the assertion for \(\omega_e\).
The factor \(\delta^{-1/6}=\nu^{-1/36}\) arises only in passing to \(\ell^1\).

\emph{Step 3. The four contributions to the mean correction up to \(S\).}
Averaging the projected equation and using \(P_0P_{\le K}=P_0\) and
\(P_0u_{\mathrm{ob}}^2=0\), we find
\begin{equation}\label{mean:exact}
 \partial_t w_0^{\mathrm{ob}}-\nu (w_0^{\mathrm{ob}})''=-\partial_y P_0(u_{\mathrm{ob}}^2 P_{\ne}\omega_{\mathrm{ob}}),\qquad
 w_0^{\mathrm{ob}}(0)=0,\qquad w_0^{\mathrm{ob}}=P_0\omega^K-W .
\end{equation}
Here \(w_0^{\mathrm{ob}}(t,\pm1)=0\) for a.e.\ \(t\).
Since \(u_{q,0}^2=0\),
\(P_0(u_q^2h)=\sum_{\ell\ne0}u_{q,\ell}^2h_{-\ell}\).
Translation leaves each product invariant. Cauchy--Schwarz in \(\ell\) and Parseval's identity give
\begin{equation}\label{mean:opposite}
 \|P_0(u_q^2 h)\|_{L^2(J;L^2(I))}
 \le\frac1{\sqrt{2\pi}}\Big(\sum_{\ell\ne0}\|u_{q,\ell}^2\|_{L^2(J;L^\infty(I))}^2\Big)^{1/2}
      \|P_{\ne}h\|_{L^\infty(J;L^2(\Omega))}.
\end{equation}
For \(0\le t\le T\) we decompose the flux as
\[
 P_0(u_{\mathrm{ob}}^2P_{\ne}\omega_{\mathrm{ob}})=P_0(u_L^2 \omega_L)+P_0(u_e^2 \omega_e)
                     +P_0(u_e^2 \omega_L)+P_0(u_L^2 \omega_e).
\]
Since \(\partial_yP_0(u_q^2h)=P_0(u_q\cdot\nabla h)\), we can use
\eqref{lin:heat0} with either the \(L^1_tL^2\) norm of the derivative
or \(\nu^{-1/2}\) times the \(L^2_tL^2\) norm of the flux.
Each response starts from zero on its interval and then evolves
by the contractive Dirichlet heat semigroup.

For \(P_0(u_L^2 \omega_L)\), Lemma~\ref{prod:p-self-all} bounds the
\(L^1_t L^2\) norm of the derivative by \(CL^{3/2}\|\omega_{\ne}^{(0)}\|_{H^3}^2\).
For \(P_0(u_e^2\omega_e)\), use \(\mathcal V(t)\le Z(S)\) before \(T_0\)
and \eqref{early:two} on all subsequent dyadic intervals up to \(S\).
By \eqref{mix:modal-velocity} and \(S/T_0=T_0\),
\[
 \sum_{\ell\ne0}\|u_{e,\ell}^2\|_{L^2(0,S;L^\infty)}^2
 \le C\int_0^S\mathcal V(t)^2\,\dd t
 \le C\big(T_0+1+\log(S/T_0)\big) Z(S)^2\le CT_0 Z(S)^2 .
\]
Thus \eqref{mean:opposite} and \eqref{early:goal} give
\[
 \nu^{-1/2}\|P_0(u_e^2\omega_e)\|_{L^2(0,S;L^2)}
 \le C\nu^{-1/2}\sqrt{T_0}\,Z(S)^2
 \le C\nu^{1/12}L^3\|\omega_{\ne}^{(0)}\|_{H^3}^2 .
\]

For \(P_0(u_e^2\omega_L)\), Step~3 of Proposition~\ref{early:energy} gives
\[
 \|P_0(u_e\cdot\nabla\omega_L)\|_{L^1(0,T_0;L^2)}
 \le CT_0^2\|\omega_{\ne}^{(0)}\|_{H^3}Z(S)
 \le CL^{3/2}\|\omega_{\ne}^{(0)}\|_{H^3}^2
\]
by \(T_0^2=S\) and \eqref{early:goal}. On each subsequent
\(J=[R,2R]\cap[T_0,S]\), only pairs with \(\ell=-j\) and \(0<|\ell|\le N\le R\)
contribute. The response to \(-\partial_yP_0(u_e^2\omega_L)\) on \(J\)
is therefore \(P_0\omega_{\mathrm{re},J}\). By \eqref{early:two}--\eqref{early:low},
\[
 \sum_J\|P_0\omega_{\mathrm{re},J}\|_{L^\infty_J L^2}
 \le CL^{3/2}\|\omega_{\ne}^{(0)}\|_{H^3}^2\sum_{R=2^p T_0<S}(R/S)^{1/16}
 \le \frac{CL^{3/2}\|\omega_{\ne}^{(0)}\|_{H^3}^2}{1-2^{-1/16}}.
\]

For \(P_0(u_L^2\omega_e)\), split the source at a time
\(s\in[1,T_0]\). On \([s,S]\), \eqref{mean:opposite},
\eqref{eq:normal-tail} and \eqref{early:goal} give
\[
 \nu^{-1/2}\|P_0(u_L^2 \omega_e)\|_{L^2(s,S;L^2)}
 \le C\nu^{-1/2}\|u_L^2\|_{\ell^1 L^2(s,S;L^\infty)}\sup_{t\le S}\|\omega_e(t)\|_{L^2}
 \le C\nu^{-1/6}s^{-1}L^{3/2}\|\omega_{\ne}^{(0)}\|_{H^3}^2 .
\]
To estimate \(P_0(u_L\cdot\nabla\omega_e)\) directly up to \(s\), we need
\begin{equation}\label{early:gradient}
 \|\nabla \omega_{\mathrm{ob}}(t)\|_{L^2}\le C\|\omega_{\ne}^{(0)}\|_{H^3}(1+t),\qquad 0\le t\le T_0 .
\end{equation}
By \eqref{early:goal} and \(\delta=\nu^{1/6}\),
\(\|\omega_e\|_{L^2}+\|\partial_x\omega_e\|_{L^2}\le C\nu^{1/6}L^{3/2}\|\omega_{\ne}^{(0)}\|_{H^3}\).
Unitarity and \eqref{phase:mode-sum} give
\(\sum_k|k|\,\|w_k^L\|_{L^2}\le\sum_{k\ne0}|k|^{-1}M_k\le C\|\omega_{\ne}^{(0)}\|_{H^3}\).
Thus \(\|\omega_{\mathrm{ob}}\|_{L^2}+\|\partial_x\omega_{\mathrm{ob}}\|_{L^2}\le C\|\omega_{\ne}^{(0)}\|_{H^3}\)
independently of \eqref{early:gradient}.

We first bound the coefficient in Gr\"onwall's inequality.
For \(k\ne0\), the \hyperlink{green-kernel}{Green function bound} gives
\[
 |u_{q,k}(y)|\le\int_I e^{-|k|\,|y-r|}|q_k(r)|\,\dd r
 \le\min\{2|k|^{-1}\|q_k\|_{L^\infty},\ |k|^{-1/2}\|q_k\|_{L^2}\}.
\]
The jump of \(\partial_yG_k\) contributes \(q_k\) to the weak
derivative of \(u_{q,k}^1\). Thus for \(q_k\in L^\infty(I)\),
\[
 (u_{q,k}^1)'=q_k+iku_{q,k}^2,\qquad (u_{q,k}^2)'=-iku_{q,k}^1,\qquad
 \|\partial_yu_{q,k}\|_{L^\infty}+|k|\,\|u_{q,k}\|_{L^\infty}\le C\|q_k\|_{L^\infty} .
\]
As \((u_{q,0}^1)'=q_0\) and \(u_{q,0}^2=0\), summing gives
\(\|\nabla u_q\|_{L^\infty}\le C\sum_k\|q_k\|_{L^\infty}\) uniformly in \(K\).
For \(\omega_L\), \eqref{app:sharp-W} gives
\(\|\nabla u_L(t)\|_{L^\infty}\le C\sum_{k\ne0}|k|^{-1}M_k\le C\|\omega_{\ne}^{(0)}\|_{H^3}\).
By Lemmas~\ref{en:solution} and \ref{app:bounds},
\(w_k^e(t)\in H_0^1(I)\) for a.e.\ \(t\). Using
\(\|w_k^e\|_{L^\infty}^2\le2\|w_k^e\|_{L^2}\|(w_k^e)'\|_{L^2}\)
and applying Cauchy--Schwarz twice, we obtain
\[
 \|\nabla u_e\|_{L^\infty}^2
 \le C\Big(\sum_k\langle\delta k\rangle^{-2}\Big)
          \sum_k\langle\delta k\rangle^2\|w_k^e\|_{L^2}\|(w_k^e)'\|_{L^2}
 \le C\delta^{-1}\|\omega_e\|_*\|\partial_y \omega_e\|_* .
\]
The sum includes \(k=0\). H\"older's inequality with exponents \(4,4/3\) and \eqref{early:goal} give
\begin{align*}
 \int_0^S\|\nabla u_e\|_{L^\infty}\,\dd t
 &\le C\delta^{-1/2}S^{3/4}
       \sup_{t\le S}\|\omega_e(t)\|_*^{1/2}\|\partial_y \omega_e\|_{L^2(0,S;*)}^{1/2}\\
 &\le C\nu^{-1/4}L^{3/2}\|\omega_{\ne}^{(0)}\|_{H^3}\le C\epsilon_1\nu^{1/12}L^{3/2}.
\end{align*}
Here \(\delta^{-1/2}S^{3/4}\nu^{-1/4}=\nu^{-7/12}\).
Since \(S\|\omega_{\ne}^{(0)}\|_{H^3}\le\epsilon_1\) and translation preserves these norms,
\[
 \int_0^S\|\nabla u_{\mathrm{ob}}\|_{L^\infty}\,\dd t
 \le C\epsilon_1\big(1+\nu^{1/12}L^{3/2}\big)\le C\epsilon_1 .
\]

To justify testing by \(-\Delta\omega_{\mathrm{ob}}\) on \([0,T_0]\), fix \(K,\nu\).
The kernel bound and zero flux give
\(\|u_{\mathrm{ob}}\|_{L^\infty}\le C\sum_k\|w_k^{\mathrm{ob}}\|_{L^2}\le
C(\|\omega_{\mathrm{ob}}\|_{L^2}+\|\partial_x \omega_{\mathrm{ob}}\|_{L^2})\le C\|\omega_{\ne}^{(0)}\|_{H^3}\).
Since \(\nabla\omega_{\mathrm{ob}}\in L^2_tL^2\) by Lemma~\ref{en:solution} and
\eqref{lin:reference-bound},
\[
 (\partial_t-\nu\Delta)\omega_{\mathrm{ob}}
 =-U\partial_x\omega_{\mathrm{ob}}+U''\partial_x\phi
 -P_{\le K}(u_{\mathrm{ob}}\cdot\nabla\omega_{\mathrm{ob}})\in L^2_tL^2.
\]
Compatibility gives \(\omega_{\mathrm{ob}}(0)=P_{\le K}\omega_{\ne}^{(0)}\in H_0^1\).
For a finite Dirichlet spectral projection \(q\) of \(\omega_{\mathrm{ob}}\),
let \(g\) be the same projection of the right-hand side. Testing by \(-\Delta q\) gives
\[
 \|\nabla q(t)\|_{L^2}^2+\nu\int_0^t\|\Delta q\|_{L^2}^2\,\dd s
 \le\|\nabla q(0)\|_{L^2}^2+\nu^{-1}\|g\|_{L^2(0,T_0;L^2)}^2 .
\]
For projections onto spectral tails the right-hand side tends to zero.
Since \(\partial_t q=\nu\Delta q+g\), it follows that
\[
 \omega_{\mathrm{ob}}\in C([0,T_0];H_0^1)
 \cap L^2(0,T_0;H^2)\cap H^1(0,T_0;L^2).
\]
The gradient identity therefore passes to the limit.

For a.e.\ \(t\), \(\omega_{\mathrm{ob}}\in H^2\cap H_0^1\) and \(u_{\mathrm{ob}}\in H^3\hookrightarrow W^{1,\infty}\).
The traces of \(\partial_x\omega_{\mathrm{ob}},u_{\mathrm{ob}}^2,\partial_x\phi\)
vanish. Hence \(U\partial_x\omega_{\mathrm{ob}}+u_{\mathrm{ob}}\cdot\nabla\omega_{\mathrm{ob}}\)
belongs to \(H_0^1\), as does \(A''\partial_x\phi\) by \(A''\in H^1(I)\)
and the product bound below. The constant part of \(U''\) contributes nothing since
\(\operatorname{Re}\langle\partial_x\phi,\Delta \omega_{\mathrm{ob}}\rangle
=\operatorname{Re}\langle\partial_x\omega_{\mathrm{ob}},\omega_{\mathrm{ob}}\rangle=0\) by two integrations by parts
using \(\partial_x\phi=\omega_{\mathrm{ob}}=0\) at the boundary.
Since \(-\Delta\omega_{\mathrm{ob}}\) lies in the projected space,
we may omit the projection. For \((\partial_1,\partial_2)=(\partial_x,\partial_y)\)
and \(i=1,2\),
\[
 [\partial_i,U\partial_x+u_{\mathrm{ob}}\cdot\nabla]\omega_{\mathrm{ob}}
 =\mathbf{1}_{\{i=2\}}U'\partial_x\omega_{\mathrm{ob}}
   +(\partial_i u_{\mathrm{ob}})\cdot\nabla\omega_{\mathrm{ob}} .
\]
Incompressibility and tangency make the real part of the transport
pairing with each \(\partial_i\omega_{\mathrm{ob}}\) vanish. Thus
\begin{align*}
 \tfrac12\partial_t\|\nabla \omega_{\mathrm{ob}}\|_{L^2}^2+\nu\|\Delta \omega_{\mathrm{ob}}\|_{L^2}^2
 &=-\operatorname{Re}\langle U'\partial_x \omega_{\mathrm{ob}},\partial_y \omega_{\mathrm{ob}}\rangle
    +\operatorname{Re}\langle\nabla(A''\partial_x\phi),\nabla \omega_{\mathrm{ob}}\rangle\\
 &\quad-\operatorname{Re}\sum_{i,j=1}^2\langle(\partial_i u_{\mathrm{ob}}^j)\partial_j \omega_{\mathrm{ob}},\partial_i \omega_{\mathrm{ob}}\rangle\\
 &\le C\|\omega_{\ne}^{(0)}\|_{H^3}\|\nabla \omega_{\mathrm{ob}}\|_{L^2}+C\|\nabla u_{\mathrm{ob}}\|_{L^\infty}\|\nabla \omega_{\mathrm{ob}}\|_{L^2}^2 .
\end{align*}
For the shear term we used \(\|U'\|_{L^\infty}\le2+C\epsilon_1\nu^{1/3}\) and
\(\|\partial_x\omega_{\mathrm{ob}}\|_{L^2}\le C\|\omega_{\ne}^{(0)}\|_{H^3}\). For the curvature term put
\(g=\partial_x\phi\). Elliptic regularity gives
\(\|g\|_{H^1}\le C\|\omega_{\mathrm{ob}}\|_{L^2}\), so
\(H^1(I;L_x^2)\hookrightarrow L^\infty(I;L_x^2)\) and
\eqref{lin:reference-bound} imply
\[
 \|\nabla(A''g)\|_{L^2}
 \le\|\partial_y^3 A\|_{L_y^2}\|g\|_{L_y^\infty L_x^2}
         +\|A''\|_{L^\infty}\|\nabla g\|_{L^2}
 \le C\epsilon_1\nu^{1/3}\|\omega_{\mathrm{ob}}\|_{L^2}\le C\epsilon_1\nu^{1/3}\|\omega_{\ne}^{(0)}\|_{H^3} .
\]
For \(\eta>0\), divide the differential inequality by
\((\|\nabla\omega_{\mathrm{ob}}\|_{L^2}^2+\eta^2)^{1/2}\) and apply
Gr\"onwall's inequality to this absolutely continuous function.
Letting \(\eta\downarrow0\) and using contractivity of \(P_{\le K}\)
in \(H^1\), we obtain for \(0\le t\le T_0\)
\[
 \|\nabla\omega_{\mathrm{ob}}(t)\|_{L^2}
 \le (1+Ct)\|\omega_{\ne}^{(0)}\|_{H^3}
 \exp\!\left(C\int_0^t\|\nabla u_{\mathrm{ob}}\|_{L^\infty}\,\dd s\right)
 \le C(1+t)\|\omega_{\ne}^{(0)}\|_{H^3},
\]
which is \eqref{early:gradient}.

Subtracting \(\omega_L\) and using \eqref{app:b2}, we find
\(\|\partial_y\omega_e(t)\|_{L^2}\le C(1+t)\|\omega_{\ne}^{(0)}\|_{H^3}\)
up to \(T_0\). On \([1,S]\), Step~1 of Lemma~\ref{mix:tail} gives
\(\|u_{L,k}^2(t)\|_{L^\infty}\le CM_k t^{-3/2}\).
Summing by \eqref{app:sum} and using \eqref{app:b1} on \([0,1]\), we obtain
\[
 \int_0^s\|u_L^2\partial_y\omega_e\|_{L^2}\,\dd t
 \le C\|\omega_{\ne}^{(0)}\|_{H^3}^2
     \left(1+\int_1^s(1+t)t^{-3/2}\,\dd t\right)
 \le C\sqrt s\,\|\omega_{\ne}^{(0)}\|_{H^3}^2 .
\]
By \eqref{app:b1} and \eqref{early:goal},
\[
 \int_0^s\|u_L^1\partial_x\omega_e\|_{L^2}\,\dd t
 \le \sqrt s\,\|u_L^1\|_{\ell^1 L^2(0,s;L^\infty)}\sup_{t\le s}\|\partial_x\omega_e\|_{L^2}
 \le C\sqrt s\,\nu^{1/6}L^{3/2}\|\omega_{\ne}^{(0)}\|_{H^3}^2 .
\]
Since \(\nu^{1/12}L^3\le CL^{3/2}\) and \(\nu^{1/6}L^{3/2}\le C\), summing the four responses gives
\[
 \sup_{t\le S}\|w_0^{\mathrm{ob}}(t)\|_{L^2}
 \le C\big(L^{3/2}+\sqrt s+\nu^{-1/6}s^{-1}L^{3/2}\big)
       \|\omega_{\ne}^{(0)}\|_{H^3}^2 .
\]
Taking \(s=\nu^{-1/9}\in[1,T_0]\) gives
\(\sqrt s=\nu^{-1/6}s^{-1}=\nu^{-1/18}\), so the coefficient is at most
\(C\nu^{-1/18}L^{3/2}\). Only the source is split at \(s\). The first
response continues from its left trace and the second starts from zero.

\emph{Step 4. Decay of the mean correction after \(S\).}
On \(J=[S,T]\), take \(h=\omega_e^\Theta\) in \eqref{close:mixed}.
Here \(u_h=u_e^\Theta\), and the profiles in that estimate are
\(u_L^\Theta,\omega_L^\Theta\). For each pair \((\ell,-\ell)\) the
translation factors multiply to one. Since \(P_0P_{\le K}=P_0\),
\[
 (\partial_t-\nu\partial_y^2)(w_h)_0
 =-\partial_yP_0(u_L^2\omega_e+u_e^2\omega_L),\qquad (w_h)_0(S)=0 .
\]
Retaining the factor \(\|\omega_{\ne}^{(0)}\|_{H^3}\) in \eqref{close:mixed}
and using the estimate on \([S,T]\) from Proposition~\ref{late:bounds},
we obtain
\begin{align*}
 \|(w_h)_0\|_{L^\infty_J L^2}
 &\le \|w_h\|_{X_{6/5}(J)}
 \le C\nu^{-1/3}\|\omega_{\ne}^{(0)}\|_{H^3}\|\omega_e\|_{X_{6/5}(J)}\\
 &\le C\nu^{-1/18}L^{3/2}\|\omega_{\ne}^{(0)}\|_{H^3}^2,
\end{align*}
where \(5/18-1/3=-1/18\).
For the quadratic flux on \(J\), \eqref{eq:velocity-products} and
\(\ell^{6/5}\subset\ell^2\) give
\[
 \sup_J\|P_{\ne}\omega_e\|_{L^2}+
 \Big(\sum_{\ell\ne0}\|u_{e,\ell}^2\|_{L^2_J L^\infty}^2\Big)^{1/2}
 \le C\Big(\sum_k E_k(w_k^e;J)^2\Big)^{1/2}\le C \|\omega_e\|_{X_{6/5}(J)}.
\]
By \eqref{mean:opposite}, \eqref{lin:heat0} and Proposition~\ref{late:bounds},
the corresponding heat response is bounded in \(L^\infty_J L^2\) by
\[
 C\nu^{-1/2}\|\omega_e\|_{X_{6/5}(J)}^2
 \le C\nu^{1/18}L^3\|\omega_{\ne}^{(0)}\|_{H^3}^2
 \le C\|\omega_{\ne}^{(0)}\|_{H^3}^2 .
\]
Lemma~\ref{prod:p-self-all} and \eqref{lin:heat0} bound the response to
\(-P_0(u_L\cdot\nabla\omega_L)\) by \(CL^{3/2}\|\omega_{\ne}^{(0)}\|_{H^3}^2\).
Adding the heat evolution of \(w_0^{\mathrm{ob}}(S)\) gives
\(\sup_{t\le T}\|w_0^{\mathrm{ob}}(t)\|_{L^2}\le C\nu^{-1/18}L^{3/2}\|\omega_{\ne}^{(0)}\|_{H^3}^2\).

The norm in \eqref{close:sum} leaves the zero mode unweighted in time.
To use the Dirichlet spectral gap for \(t\ge T\), set
\(w=e^{c_2\nu(t-T)}w_0^{\mathrm{ob}}\) and
\(\mathcal F=e^{c_2\nu(t-T)}P_0(u_{\mathrm{ob}}^2P_{\ne}\omega_{\mathrm{ob}})\).
Choose \(0<c_2\le c_1\) with \(4c_2/\pi^2\le1/4\).
On \(J=[T,t_1]\), \(\mathcal F\in L^2_tL^2\) by \eqref{mean:opposite}
and \eqref{eq:velocity-products}. Hence
\(\partial_t w=\nu w''+c_2\nu w-\partial_y\mathcal F\in L^2_tH^{-1}\).
Testing by \(w\) and using \(\|w\|_{L^2}\le(2/\pi)\|w'\|_{L^2}\)
and Young's inequality gives
\[
 \tfrac12\partial_t\|w\|_{L^2}^2+\tfrac\nu2\|w'\|_{L^2}^2
 \le \nu^{-1}\|\mathcal F\|_{L^2}^2 .
\]
In \eqref{mean:opposite} place the exponential weight on \(u_{\mathrm{ob},\ell}^2\).
Since \(c_2\nu\le\sigma=c_1\sqrt\nu\), applying \eqref{eq:velocity-products}
to the weighted modes and using Proposition~\ref{late:bounds} gives
\begin{align*}
 \|\mathcal F\|_{L^2_J L^2}
 &\le\frac1{\sqrt{2\pi}}\Big(\sum_{\ell\ne0}\|e^{\sigma(t-T)}u_{\mathrm{ob},\ell}^2\|_{L^2_J L^\infty}^2\Big)^{1/2}
        \|P_{\ne}\omega_{\mathrm{ob}}\|_{L^\infty(J;L^2(\Omega))}\\
&\le C \|\omega_{\mathrm{ob}}\|_{X_{6/5}^\sigma(J)}^2\le C\nu^{8/15}\|\omega_{\ne}^{(0)}\|_{H^3}^2 .
\end{align*}
Integrating the energy inequality yields
\[
 \|w(t_1)\|_{L^2}^2+\nu\int_T^{t_1}\|w'\|_{L^2}^2\,\dd t
 \le\|w_0^{\mathrm{ob}}(T)\|_{L^2}^2+2\nu^{-1}\|\mathcal F\|_{L^2_J L^2}^2
\le C\|\omega_{\ne}^{(0)}\|_{H^3}^4(\nu^{-1/9}L^3+\nu^{1/15}).
\]
Since \(t_1>T\) is arbitrary and \(\nu T=\nu^{14/25}\le1\), taking square
roots and including the estimate up to \(T\) gives
\[
 \sup_{t\ge0}e^{c_2\nu t}\|P_0\omega^K(t)-W(t)\|_{L^2(I)}
 \le C\nu^{-1/18}L^{3/2}\|\omega_{\ne}^{(0)}\|_{H^3}^2 .
\]
Since \(\nu^{1/36}L^{3/2}\) is bounded, this implies the mean
estimate of Proposition~\ref{prop:difference} with \(c=c_2\).

Fix the linear constants and decay rates, then \(M\) in
Proposition~\ref{early:energy} and the constants in Proposition~\ref{late:bounds}.
Choose \(\epsilon_1\le\min\{1,c_0\}\) for the early energy estimate and
the continuity arguments at \(S,T\). Finally decrease \(\nu_0\) to ensure the
cutoff bounds and \(M\nu^{1/24}L^{3/2}\le1\). All choices are independent
of \(K,t_1\). This proves Proposition~\ref{prop:difference}.
\end{proof}

\begin{remark}[Evolution of the mean vorticity]\label{rem:mean}
Let \(W(t)=e^{\nu t\partial_{yy,\mathrm{D}}}\omega_0^{(0)}\).
Under the assumptions of Theorem~\ref{thm:main}, the streamwise mean satisfies
\begin{equation}\label{nl:mean}
 \|\omega_0(t)-W(t)\|_{L^2(I)}
 \le C\nu^{-1/12}e^{-c\nu t}\|\omega_{\ne}^{(0)}\|_{H^3(\Omega)}^2,
 \qquad t\ge0 .
\end{equation}
Since \(P_0u^2=0\), averaging \eqref{eq:vort} in \(x\) gives the
Dirichlet heat equation for \(\omega_0-W\) with zero initial data and
source \(-\partial_yP_0(u^2\omega_{\ne})\).
The heat evolution \(W\) is independent of \(K\) because \(P_0P_{\le K}=P_0\).
Fix \(\nu,t\) and take \(t_1>\max\{T,t\}\).
By Lemma~\ref{en:solution} and boundedness of \(P_0:L^2(\Omega)\to L^2(I)\),
\(P_0\omega^K(t)-W(t)\rightharpoonup\omega_0(t)-W(t)\) in \(L^2(I)\).
Weak lower semicontinuity and Proposition~\ref{prop:difference} give
\[
 \|\omega_0(t)-W(t)\|_{L^2(I)}
 \le\liminf_{K\to\infty}\|P_0\omega^K(t)-W(t)\|_{L^2(I)}
 \le C\nu^{-1/12}e^{-c\nu t}\|\omega_{\ne}^{(0)}\|_{H^3}^2 .
\]
By \eqref{main:data}, the right-hand side of \eqref{nl:mean} is at most
\(C\epsilon_1\nu^{1/4}e^{-c\nu t}\|\omega_{\ne}^{(0)}\|_{H^3}\).
\end{remark}

\subsection*{Acknowledgement}
\begingroup
\hyphenpenalty=10000
We thank S. Ding and Z. Lin for their work on the stability of plane
Poiseuille flow in a finite channel. We are also indebted to D. Wei
and Z. Zhang for their work on Couette flow and to Q. Chen, H. Jia,
D. Wei and Z. Zhang for their analysis of Kolmogorov flow.

Yatao Li and Minghua Yang acknowledge support from the National Natural
Science Foundation of China under Grant Nos.~12561034 and~12661017,
respectively.\par
\endgroup

\subsection*{AI Usage Declaration}
Work on this problem began two years ago.
The authors developed the main ideas and wrote the first draft.
They used ChatGPT (OpenAI) during revision to help check calculations
and technical arguments, edit the prose and format the references.
The authors independently checked the revisions and reviewed the
entire manuscript. They take full responsibility for its mathematical
arguments, results and conclusions.

\bigskip
\noindent\begin{minipage}{\linewidth}
\small\raggedright
Department of Mathematics, Jiangxi University of Finance and Economics,
Nanchang 330032, P.~R.~China\par\smallskip
\begin{tabular}{@{}ll@{}}
\hypertarget{author-li}{\textbf{Yatao Li}}\textsuperscript{*} (corresponding author) &
\href{mailto:liyatao@jxufe.edu.cn}{\nolinkurl{liyatao@jxufe.edu.cn}}\\
\hypertarget{author-luo}{\textbf{Dan Luo}} &
\href{mailto:17807062143@163.com}{\nolinkurl{17807062143@163.com}}\\
\hypertarget{author-yang}{\textbf{Minghua Yang}} &
\href{mailto:minghuayang@jxufe.edu.cn}{\nolinkurl{minghuayang@jxufe.edu.cn}}
\end{tabular}
\end{minipage}
\end{document}